\documentclass[11pt]{amsart} 

\usepackage[vmargin=3cm, hmargin=3cm]{geometry}
\usepackage[foot]{amsaddr}

\usepackage{mathpazo}

\usepackage{multirow}
\usepackage{longtable}

\usepackage[mathcal]{eucal}

\DeclareFontFamily{OT1}{pzc}{}
\DeclareFontShape{OT1}{pzc}{m}{it}{<-> s * [1.10] pzcmi7t}{}
\DeclareMathAlphabet{\mathpzc}{OT1}{pzc}{m}{it}

\usepackage{afterpage}
\usepackage{makecell}
\usepackage{changepage}
\usepackage{wrapfig}
\usepackage{enumitem}
\usepackage{hyperref}
\usepackage{mathrsfs}  
\usepackage{latexsym}
\usepackage{bbm} 
\usepackage{tikz}

\usepackage{yhmath}
\usepackage{fancyhdr}
\usepackage{amsmath, amsfonts, amssymb, amsthm, tensor}
\usepackage[all]{xy}
\usepackage{verbatim}
\usepackage{graphicx}
\usepackage{tikz-cd}
\usetikzlibrary{decorations.pathreplacing,calligraphy}
\usepackage[T1]{fontenc}
\usepackage[utf8]{inputenc}
\usepackage{multicol}
\usepackage{hhline}
\usepackage{color}
\usepackage{adjustbox}
\usepackage{forest}
\usetikzlibrary{decorations.pathreplacing,calc}
\usetikzlibrary{arrows.meta,bending,quotes}
\usetikzlibrary{arrows}

\usepackage{mathtools}

\def\co{\colon\thinspace}

\mathchardef\mhyphen="2D

\numberwithin{equation}{section}

\theoremstyle{plain}
\newtheorem{introtheorem}{Theorem}

\newtheorem{teorema}{Theorem}[section]  
\newtheorem{lem}[teorema]{Lemma} 
\newtheorem{prop}[teorema]{Proposition}
\newtheorem{cor}[teorema]{Corollary}

\theoremstyle{definition}
\newtheorem{defin}[teorema]{Definition}

\theoremstyle{remark} 
\newtheorem{ex}[teorema]{Example}
\newtheorem{oss}[teorema]{Remark}

\newcommand{\R}{\mathbb{R}}

\newcommand{\Z}{\mathbb{Z}}
\newcommand{\Q}{\mathbb{Q}}
\newcommand{\T}{\mathbb{T}}

\newcommand{\trop}{\textup{trop}}

\newcommand{\B}{\mathbb{B}}

\newcommand{\Spec}{\mathrm{Spec}\:}

\newcommand{\Supp}{\mathrm{Supp}}

\newcommand{\ZR}{\mathpzc{ZR}}

\usepackage{todonotes}

\newcommand{\nocontentsline}[3]{}
\newcommand\stoptoc{%
   \let\origcontentsline\addcontentsline
   \let\addcontentsline\nocontentsline
}
\newcommand\resumetoc{%
   \let\addcontentsline\origcontentsline
}
\usepackage{nicematrix}
\providecommand{\stoptoc}{\addtocontents{toc}{\protect\setcounter{tocdepth}{-1}}}
\providecommand{\resumetoc}{\addtocontents{toc}{\protect\setcounter{tocdepth}{1}}}

\title{The geometry of tropical monoid algebras via Bézout domains}

\author{Stefano Mereta}
\email{stefano.mereta@cunef.edu}
\address{Departamento de Matem\'aticas, CUNEF Universidad, C. de Almansa, 101, 28040, Madrid, Spain}


\begin{document}
	\begin{abstract}
    We study the geometry of tropical monoid algebras via the commutative algebra of Bézout domains. Using the unit ball construction associated to a universal Bézout monomial valuation, we realize the prime congruence spectrum of a tropical Laurent polynomial semiring, endowed with the inverse topology, as the prime spectrum of a Bézout domain. We establish a correspondence between proper radical congruences and overrings of this domain, showing that passing to the quotient by the radical of a congruence corresponds to a localization, which is principal precisely when the congruence admits a finite tropical basis. Taking quotients by prime ideals corresponds instead to passing to initial congruences in the associated residual setting. For congruences admitting a finite tropical basis, we show that the Krull dimension of the resulting Bézout domain coincides with the dimension of the extended tropical variety. We also characterize its Noetherianity and obtain ring-theoretic interpretations of local dimension and purity of tropical varieties. Finally, for an arbitrary toric monoid, we realize each stratum of the prime congruence spectrum as the spectrum of a Bézout domain and reconstruct the topology of the entire space in terms of these domains and a family of incidence ideals.
\end{abstract}
\maketitle

\tableofcontents

\section*{Introduction}

The main advantage of tropical geometry is translating problems of algebro-geometric nature to a piecewise linear setting by means of a valuation, allowing for the use of methods from combinatorics and polyhedral geometry. A comprehensive reference for tropical geometry is \cite{macsturm}. While this approach has proved fruitful in many areas of algebraic geometry, in recent years considerable effort has been devoted to the development of an intrinsic algebraic theory of tropical varieties, independently of their realization as tropicalizations of classical varieties. As the natural algebraic objects in tropical geometry are semirings rather than rings, many notions and techniques of classical commutative algebra do not have a straightforward analogue in this setting.

Several approaches to the development of such a theory have been proposed. The most relevant for the direction we take in this work is the one initiated in \cite{GG16}, where the authors introduced a scheme-theoretic approach to tropicalization based on congruences on idempotent semirings. This approach was further developed by Maclagan and Rinc\'on in \cite{maccycles}, and led to the introduction of tropical ideals in \cite{tropicalideals}, which provide a suitable class of ideals in tropical polynomial semirings exhibiting many of the desirable properties of ideals in polynomial rings.

In this work we develop a complementary approach: rather than developing analogues of notions from commutative algebra in the setting of idempotent semirings, we construct ordinary commutative rings whose prime spectra encode the geometry of tropical monoid algebras. In a sense, this reverses the usual perspective of tropicalization: while the latter allows one to study algebraic objects using combinatorial methods, here we investigate tropical objects using methods from classical commutative algebra.

The objects through which we establish this connection are prime congruences on idempotent semirings. These were introduced and studied by Jo\'o and Mincheva in \cite{JooMincheva}, where the authors established a classification of prime congruences on tropical polynomial semirings in terms of matrices with coefficients in $\R$, extending the scope of the description of monomial orderings due to Robbiano (see \cite{robbiano}). In \cite{Minchevadimension}, the same authors investigated the notion of Krull dimension for idempotent semirings associated with prime congruences.

In the context of their work on tropical adic spaces \cite{FM22}, Friedenberg and Mincheva established a correspondence between prime congruences and valuated term preorders, and provided a geometric interpretation of the latter in terms of flags of polyhedra in \cite{FM23}. More recently, in \cite{geometricbend}, they obtained a geometric classification of prime congruences containing a given congruence admitting a finite tropical basis. These results will play an important role in the present work. Other recent developments concerning the geometry of prime congruence spectra include the construction of tropical toric schemes by Tanaka \cite{tanaka} and the study of congruence spectra equipped with a structure sheaf by Song \cite{SongReconstruction26}.

\stoptoc
\subsection*{Main results}
Let us briefly describe the construction underlying our approach. Let $(K,v_K)$ be a nontrivially valued field with value group $\Gamma_K\subseteq\R$, and let $\widetilde\Gamma_K:=\Gamma_K\cup\{\infty\} \subseteq \T$ be the associated semifield.
\resumetoc
Given a lattice $\Lambda$, we consider the map
\[
    K[\Lambda]\rightarrow \widetilde\Gamma_K[\Lambda]
    \twoheadrightarrow \widetilde\Gamma_K[\Lambda]/\sqrt{\Delta},
\]
where the first map is tropicalization with respect to $v_K$ and $\Delta$ denotes the diagonal congruence. This composition is a surjective valuation into the multiplicatively cancellative semiring $\widetilde\Gamma_K[\Lambda]/\sqrt{\Delta}$, and extends to a valuation on the (semi)fields of fractions:
\[
    v\colon K(\Lambda)\longrightarrow
    \operatorname{Frac}
    \bigl(\widetilde\Gamma_K[\Lambda]/\sqrt{\Delta}\bigr)
    =:S_\Lambda
\]
whose target is not in general totally ordered. We define the unit ball of $v$ to be the following ring
\[
    A_\Lambda^\circ
    :=\{h\in K(\Lambda)\mid v(h)\geq 1_{S_\Lambda}\}.
\]

The idea of constructing rings as unit balls of valuations such as the one above has already been exploited in the context of tropical differential algebra in \cite{BFGN}, and is closely related to the Jaffard--Ohm correspondence between Bézout domains and lattice-ordered abelian groups (see \cite{rumpyi}). The ring $A_\Lambda^\circ$ is a Bézout domain, i.e.\ an integral domain in which every finitely generated ideal is principal. Our construction is also related to the universal tropicalization of Giansiracusa and Giansiracusa \cite{GG22}. More precisely, we show that the valuation $v$ is universal among valuations compatible with $v_K$ which are monomial with respect to $\Lambda$. Its target can therefore be obtained from the semiring of the universal valuation by imposing monomiality relations.

Our starting point is the following result (Theorem \ref{theorem:correspondence-ideals-orders} and Proposition \ref{prop:homeomorphism-spec-ZR}).

\begin{introtheorem}\label{intro:main-correspondence} There are natural homeomorphisms
\[
    \Spec_{\mathfrak c}
    (\widetilde\Gamma_K[\Lambda])
    \simeq
    \ZR(\widetilde\Gamma_K,\Lambda)
    \simeq
    \Spec(A_\Lambda^\circ),
\]
where the prime congruence spectrum on the left is endowed with the inverse topology and $\ZR(\widetilde\Gamma_K,\Lambda)$ denotes the space of valuated preorders on the nonzero terms of $\widetilde\Gamma_K[\Lambda]$. Moreover, for every valuated preorder $\preceq$, denoting by $\mathfrak p_\preceq$ the corresponding prime ideal of $A_\Lambda^\circ$, we have
\[
    (A_\Lambda^\circ)_{\mathfrak p_\preceq}
    =\mathcal R_\preceq,
\]
where $\mathcal R_\preceq$ is the valuation ring of the monomial valuation on $K(\Lambda)$ induced by $\preceq$.
\end{introtheorem}

Since the prime congruence spectrum of an idempotent semiring is a spectral space (as proven in \cite{junraytolliver}), its realization as the prime spectrum of some commutative ring is already guaranteed by Hochster's characterization of spectral spaces (see \cite{Hochster}). The relevant feature of Theorem~\ref{intro:main-correspondence} is thus not the existence of such a realization, but its explicit nature and the properties of the ring realizing it. In particular, $A_\Lambda^\circ$ is a B\'ezout domain, thus a Pr\"ufer domain, allowing us to use the theory of valuation rings to study prime congruence spectra.

The construction of $A_\Lambda^\circ$ can be adapted to study the space of prime congruences containing an arbitrary proper congruence $E$ on $\widetilde\Gamma_K[\Lambda]$. Using the results of \cite{JooMincheva,geometricbend}, we can consider the fraction semifield
\[
    S_E:=
    \operatorname{Frac}
    \bigl(\widetilde\Gamma_K[\Lambda]/\sqrt E\bigr)
\]
and the valuation $v_E\colon K(\Lambda)\to S_E$ obtained by composing $v$ with the natural map $S_\Lambda\to S_E$. Its unit ball, denoted by $A_E^\circ$, is again a B\'ezout domain and is an overring of $A_\Lambda^\circ$. The valuation $v_E$ can be interpreted as a simultaneous valuation with respect to the family of monomial valuations associated to the prime congruences containing $E$.

In order to investigate quotients of these rings by prime ideals, we introduce a notion of initial congruence with respect to an arbitrary valuated preorder. Given a congruence $E$ contained in the prime congruence associated to $\preceq$, its initial $\operatorname{in}_\preceq(E)$ is a congruence on $\widetilde\Gamma_{K_\preceq}[\Lambda_\preceq]$ for a residual lattice $\Lambda_\preceq\subseteq\Lambda$ and a valued field $K_\preceq$ we introduce in the following.

One of the main results of this paper is that these constructions admit particularly simple interpretations in terms of standard operations on rings (Propositions \ref{prop:general-localization} and \ref{prop:principal-localization}, and Theorems \ref{th:congruences-overrings} and \ref{th:prime-quotient-in-congruence-ring}).

\begin{introtheorem}\label{intro:localization-quotient}
The assignment $E\mapsto A_E^\circ$ induces an inclusion-preserving bijection between proper radical congruences on $\widetilde\Gamma_K[\Lambda]$ and overrings of $A_\Lambda^\circ$ in $K(\Lambda)$. Moreover, for every proper congruence $E$:
\begin{enumerate}
    \item $A_E^\circ$ is a localization of $A_\Lambda^\circ$ and under the homeomorphism of Theorem~\ref{intro:main-correspondence}, $\Spec(A_E^\circ)$ identifies with the space of prime congruences containing $E$. This localization is principal if and only if $E$ admits a finite tropical basis in the sense of \cite{geometricbend}, or equivalently, if and only if the corresponding subset of $\Spec(A_\Lambda^\circ)$ is open.

    \item For every valuated preorder $\preceq$ whose associated prime congruence contains $E$, there is an isomorphism
    \[
        A_E^\circ/\mathfrak p_\preceq A_E^\circ
        \simeq
        A^\circ_{\preceq,\textup{in}_\preceq(E)},
    \]
    where the ring on the right-hand side is the residual unit ball. Moreover, if $E$ admits a finite tropical basis, so does its initial $\textup{in}_\preceq(E)$.
\end{enumerate}
\end{introtheorem}

Summarizing, passing to the quotient of a tropical Laurent polynomial semiring by the radical of a congruence corresponds to localizing the associated B\'ezout domain, while taking the initial congruence corresponds to taking a quotient by a prime ideal.

The residual construction also yields a refinement of the well-known correspondence between initial degenerations and stars of tropical varieties at a point $\omega$ (see, for example, \cite[Lemma 3.3.6]{macsturm} and \cite[Proposition 2.10]{balanced}) in Corollary \ref{cor:star}. This construction is sensitive to the arithmetic of the coordinates of $\omega$ relative to the value group $\Gamma_K$.

Using this dictionary between tropical and ring-theoretic constructions, we link the geometry of a tropical variety with algebraic properties and invariants of the associated B\'ezout domain. Firstly, for congruences admitting a finite tropical basis, we obtain a ring-theoretic counterpart of results of \cite{Minchevadimension,JM26,songnaka}, showing that
\[
    \dim(A_E^\circ)=\dim(\widetilde V(E)),
\]
where $\widetilde V(E)$ is the extended tropical variety of $E$ as introduced in \cite{geometricbend}. In particular, when $V(E)$ is nonempty,
\[
    \dim(A_E^\circ)
    =
    \max\{\dim(V(E))+1,\dim(V(E_\B))\},
\]
where $E_\B$ is the congruence induced by $E$ on $\B[\Lambda]$. Furthermore, $\dim(V(E))$ and $\dim(V(E_\B))$ admit a natural interpretation as the dimensions of the special and generic fibers, respectively, of the morphism
\[
    \Spec(A_E^\circ) \rightarrow \Spec(\mathcal R_K),
\]
where $\mathcal R_K$ is the valuation ring of $(K,v_K)$. More generally, for an arbitrary proper congruence $E$, the generic fiber is described in terms of the unit ball associated to $E_\B$ over the field $K$ endowed with the trivial valuation (Proposition \ref{prop:generic-fiber}). Finally, combining the dimension formula with Theorem~\ref{intro:localization-quotient}, in Proposition \ref{prop:krull-dim-star} we obtain a formula relating the local dimension of $V(E)$ at a point to the Krull dimension of a quotient of $A_E^\circ$. As a consequence, we obtain a ring-theoretic criterion for the pure dimensionality of the tropical variety $V(E)$ in Corollary \ref{cor:purity}.

Another property of $A_E^\circ$ which can be characterized in geometric terms is its Noetherianity. In this case both the geometry of the extended tropical variety $\widetilde V(E)$ and the arithmetic of the underlying valued field play a role. Moreover, Noetherianity itself forces the existence of a finite tropical basis.

\begin{introtheorem}\label{intro:noetherianity}
Let $E$ be a proper congruence on $\widetilde\Gamma_K[\Lambda]$. The following conditions are equivalent:
\begin{enumerate}
    \item $A_E^\circ$ is Noetherian;
    \item $A_E^\circ$ is a principal ideal domain with finitely many maximal ideals;
    \item $E$ admits a finite tropical basis, $\dim(\widetilde V(E))\leq 1$ and either $v_K$ is discrete or $V(E)=\emptyset$.
\end{enumerate}
    In particular, when $E=\operatorname{Bend}(I)$ for a proper tropical ideal $I$, the ring $A_E^\circ$ is Noetherian if and only if $v_K$ is discrete and $\textup{dim}(V(I))=0$.
\end{introtheorem}

In the last section, we focus on the case of a general toric monoid $M$. The prime congruence spectrum of $\widetilde\Gamma_K[M]$ admits a stratification indexed by the faces of $M$ and Theorem~\ref{intro:main-correspondence} allows us to identify the stratum $X_F$ corresponding to a face $F$ with the spectrum of the Bézout domain $A_F^\circ:=A_{F^{\mathrm{gp}}}^\circ$. When $M$ is nonzero, we show that the prime congruence spectrum, endowed with the inverse topology, cannot be realized as the spectrum of a single integral domain. Despite this obstruction, we show that the topology of the entire space can still be described in purely ring-theoretic terms: for every inclusion of faces $G\subseteq F$ we introduce incidence ideals $J_{F,G}$ of $A_F^\circ$ which encode the incidence relations between the strata. With this ingredient we prove the following result (Theorem \ref{th:global-reconstruction}).

\begin{introtheorem}\label{intro:reconstruction}
Let $M$ be a toric monoid. There is an inclusion-reversing bijection between the closed subsets of $\Spec_{\mathfrak c}(\widetilde\Gamma_K[M])$ endowed with the inverse topology and families of radical ideals
\[
    (I_F)_{F\in\mathcal F(M)},
    \qquad I_F\subseteq A_F^\circ,
\]
such that $I_F\subseteq\sqrt{J_{F,G}+I_GA_F^\circ}$ for every inclusion of faces $G\subseteq F$.
\end{introtheorem}

\stoptoc
\section*{Acknowledgements}
I would like to thank Cristhian Garay for valuable contributions at the beginning of this project, Kalina Mincheva and Netanel Friedenberg for useful conversations about their work, Michele Pernice for many insightful conversations and Wolfgang Rump, Samarpita Ray, Giovanni Luca Marchetti, Guillaume Rond, and Marcus Tressl from whom I received valuable hints at various stages of this project.
During my time at KTH I was partially supported by the Wallenberg AI, Autonomous Systems and Software Program (WASP) funded by the Knut and Alice Wallenberg Foundation.

\section*{Notation}

Let us set some notation and definitions. All monoids, groups, rings and semirings are assumed to be commutative. Unless otherwise specified, all monoids are assumed to be cancellative and finitely generated, and all semirings to be idempotent. We denote by $[n]$ the set $\{1, \dots , n\}$, by $\T=\R\cup\{\infty\}$ the tropical semifield with min convention, and by $\B=\{0,\infty\}$ its Boolean subsemifield. For an idempotent semiring $S$ we use the order $a\leq b$ if $a+b=a$. Throughout this work, by a \emph{valuation}, we will mean the following: let $(R,+, \cdot)$ be a ring and $(S, \oplus, \odot)$ be an idempotent semiring, a valuation is a map $v \co R \rightarrow S$ satisfying the following conditions:
    \begin{enumerate}
    \item	$v(0)  = 0_S$,
    \item	$v(1) = v(-1) = 1_S$,
    \item	$v(ab) = v(a) \odot v(b)$,
    \item	$v(a+b) \oplus v(a) \oplus v(b) = v(a+b) \oplus v(a) = v(a+b) \oplus v(b) = v(a) \oplus v(b)$.
\end{enumerate}

Unless specified otherwise, let $(K,v_K)$ be a
nontrivially valued field with a rank one valuation. When explicitly indicated, we also allow trivially valued fields.
We denote by $\mathcal R_K$ its valuation ring,
by $\mathfrak m_K$ its maximal ideal, by $\kappa$
its residue field, and by $\Gamma_K \subseteq \R$
its value group. For other valued fields we use the analogous notation. We also denote as $s_K \co \Gamma_K \rightarrow  K^\times$ a set-theoretic section of $v_K$. 

Moreover, by a lattice we mean a finitely
generated free abelian group. We will generally denote
lattices by $\Lambda$ and monoids by $M$. Given a lattice $\Lambda$ of rank $m$, we set
$\Lambda_\R:=\Lambda\otimes_\Z\R$ and
$N:=\textup{Hom}_\Z(\Lambda,\Z)$. We write
$N_\R:=N\otimes_\Z\R=\textup{Hom}_\Z(\Lambda,\R)$ and
$N_\Q:=N\otimes_\Z\Q=\textup{Hom}_\Z(\Lambda,\Q)$.
For any abelian group $G$, we write $\textup{rk}_\Z(G):=\dim_\Q(G\otimes_\Z\Q)$. We use the natural pairing $\langle \omega,u\rangle:=\omega(u)$
for $\omega\in N_\R$ and $u\in\Lambda_\R$, extending $\omega$
$\R$-linearly.
Choosing a basis for $\Lambda$, we obtain identifications
$\Lambda \simeq \Z^m$ and $N_\R \simeq \R^m$.

\resumetoc

\section{Valuated preorders and prime congruence spectra}
\label{sec:1}
\stoptoc
In this section we introduce the space of valuated preorders
on a lattice and recall its correspondence with the prime
congruence spectrum of a tropical Laurent polynomial semiring.
We also recall some topological properties of prime congruence
spectra that will be useful in the following.

\subsection*{Valuated preorders and Zariski-Riemann spaces}

We recall some notions concerning preorders on abelian groups
(see \cite{decauprond}).

\begin{defin}
    A \emph{preorder} on an abelian group $(G,+)$ is a total,
    reflexive and transitive relation $\preceq$ on $G$ which is
    invariant under translation, i.e.
    \[
        x \preceq y \iff x+z \preceq y+z
        \qquad \text{for all } x,y,z \in G.
    \]
    If both $x \preceq y$ and $y \preceq x$ hold, we write
    $x \asymp y$. If $x \preceq y$ but $y \npreceq x$,
    we write $x \prec y$.

    Given two preorders $\preceq_1$ and $\preceq_2$ on $G$,
    we say that $\preceq_1$ \emph{refines} $\preceq_2$ if
    \[
        x \preceq_1 y \implies x \preceq_2 y
        \qquad \text{for all } x,y \in G.
    \]
    In this case we write $\preceq_1 \subseteq \preceq_2$.
\end{defin}

For an ordered subgroup $\Gamma$ of $\R$ we denote by
$\widetilde{\Gamma}:=\Gamma\cup\{\infty\}$ the associated
subsemifield of $\T$.

\begin{defin}
    Let $\Lambda$ be a lattice. A \emph{valuated preorder} on
    $\Gamma \times \Lambda$ is a preorder $\preceq$ on
    $\Gamma \times \Lambda$ which is compatible with the order
    on $\Gamma$, i.e.
    \[
        a \leq b \implies (a,0_\Lambda) \preceq (b,0_\Lambda)
        \qquad \text{for all } a,b \in \Gamma.
    \]
\end{defin}

Notice that when $\Gamma=\{0\}$, a valuated preorder
on $\Gamma\times \Lambda$ is simply a preorder on $\Lambda$.

Given a monoid $M$, let
$\mathcal T(\widetilde{\Gamma}[M])$ denote the multiplicative
monoid of terms of $\widetilde{\Gamma}[M]$, i.e.
\[
    \mathcal T(\widetilde{\Gamma}[M])
    :=\{at^u \mid a\in\Gamma,\ u\in M\}\cup\{\infty\}.
\]
Here $t^u$ denotes $0t^u$ when the coefficient is omitted. For a lattice $\Lambda$, the group of invertible terms is
\[
    \mathcal T(\widetilde{\Gamma}[\Lambda])^\times
    =\{at^u \mid a\in\Gamma,\ u\in \Lambda\}
    \simeq \Gamma\times \Lambda.
\]
Under this identification, we regard a valuated preorder
$\preceq$ on $\Gamma\times \Lambda$ as a preorder on
$\mathcal T(\widetilde{\Gamma}[\Lambda])^\times$ and extend it
to $\mathcal T(\widetilde{\Gamma}[\Lambda])$ by setting
\[
    at^u \prec \infty
    \qquad \text{for all }
    at^u\in\mathcal T(\widetilde{\Gamma}[\Lambda])^\times.
\]

\begin{defin}
    Let $\Lambda$ be a lattice. The \emph{Zariski-Riemann space}
    $\ZR(\widetilde{\Gamma},\Lambda)$ is the set of valuated
    preorders on $\Gamma\times \Lambda$.

    For any $a,b\in\Gamma$ and $u,v\in \Lambda$, set
    \[
        \mathcal O(at^u,bt^v)
        :=\{\preceq\ \in\ZR(\widetilde{\Gamma},\Lambda)
        \mid at^u\preceq bt^v\}.
    \]
    The Zariski topology on $\ZR(\widetilde{\Gamma},\Lambda)$
    is the topology generated by the subbasis
    \[
        \{\mathcal O(at^u,bt^v)
        \mid a,b\in\Gamma,\ u,v\in \Lambda\}.
    \]
    Furthermore, $\ZR(\widetilde{\Gamma},\Lambda)$ is partially
    ordered by containment of preorders.
\end{defin}

\begin{oss}\label{oss:subbasis-ZR-lattice}
    As $\Lambda$ is a group, we have
    \[
        at^u\preceq bt^v
        \iff 0t^0\preceq (b-a)t^{v-u}.
    \]
    Thus, setting
    $\mathcal O(at^u):=\mathcal O(0t^0,at^u)$, the family
    \[
        \{\mathcal O(at^u)\mid a\in\Gamma,\ u\in \Lambda\}
    \]
    is also a subbasis for the topology on
    $\ZR(\widetilde{\Gamma},\Lambda)$.
\end{oss}

\begin{oss}
    Let $\textup{OGrp}_{\R}$ denote the category of ordered
    subgroups of $\R$ with order-preserving group
    homomorphisms, $\textup{Lat}$ the category of lattices
    with group homomorphisms, and $\textup{Top}$ the category
    of topological spaces. The assignment
    \[
        (\Gamma,\Lambda)\longmapsto\ZR(\widetilde{\Gamma},\Lambda)
    \]
    defines a bifunctor
    \[
        \ZR(-,-)\co
        \textup{OGrp}_{\R}^{\textup{op}}
        \times\textup{Lat}^{\textup{op}}
        \longrightarrow\textup{Top}.
    \]
    Indeed, given morphisms $f\co\Gamma\rightarrow\Gamma'$
    and $g\co \Lambda\rightarrow \Lambda'$, every valuated preorder
    $\preceq$ on $\Gamma'\times \Lambda'$ induces a valuated
    preorder $\preceq_{f,g}$ on $\Gamma\times \Lambda$ by setting
    \[
        at^u\preceq_{f,g}bt^v
        \iff f(a)t^{g(u)}\preceq f(b)t^{g(v)}.
    \]
    This assignment respects identities and compositions,
    and the induced map
    \[
        \ZR(f,g)\co\ZR(\widetilde{\Gamma}',\Lambda')
        \longrightarrow\ZR(\widetilde{\Gamma},\Lambda)
    \]
    is continuous since
    \[
        \ZR(f,g)^{-1}(\mathcal O(at^u,bt^v))
        =\mathcal O(f(a)t^{g(u)},f(b)t^{g(v)}).
    \]

    In particular, every inclusion of lattices $\Lambda'\subseteq \Lambda$
    induces a continuous restriction map
    \[
        \ZR(\widetilde{\Gamma},\Lambda)
        \longrightarrow\ZR(\widetilde{\Gamma},\Lambda').
    \]
\end{oss}

\subsection*{Prime congruences and their topologies}

We recall some definitions and results concerning prime
congruences on idempotent semirings, following
\cite{JooMincheva,FM22}.
From now on we fix $\Gamma=\Gamma_K$.

\begin{defin}
    Let $S$ be a semiring.
    A proper congruence $\mathcal C\subseteq S\times S$
    is \emph{prime} if the quotient $S/\mathcal C$
    is totally ordered and multiplicatively cancellative.

    We denote by
    $\pi_{\mathcal C}\co S\twoheadrightarrow S/\mathcal C$
    the quotient map and by $\Spec_{\mathfrak c}(S)$
    the set of prime congruences of $S$, partially ordered
    with respect to containment.
\end{defin}

\begin{defin}
    Let $\mathcal C$ be a congruence on a semiring $S$.
    The \emph{ideal kernel} of $\mathcal C$ is the ideal
    \[
        \ker(\mathcal C)
        :=\{a\in S\mid (a,0_S)\in\mathcal C\}.
    \]
\end{defin}

\begin{oss}\label{oss:ideal-kernel}
    For every lattice $\Lambda$, any proper congruence
    $\mathcal C$ on $\widetilde\Gamma_K[\Lambda]$ has trivial
    ideal kernel (see \cite[Proposition 4.1]{JooMincheva}).
    Indeed, if a nonzero polynomial is equivalent to
    $\infty$ modulo $\mathcal C$, then so is each of its
    terms. Since every nonzero term is invertible,
    this contradicts the properness of $\mathcal C$.

    Consequently, the congruence identifying all nonzero polynomials is the unique maximal proper congruence on $\widetilde\Gamma_K[\Lambda]$. It is prime, with quotient isomorphic to $\B$ and we denote it by $\mathcal C_{\max}$.
\end{oss}

\begin{defin}[\cite{JooMincheva}]
    Let $E$ be a congruence on a 
    semiring $S$. The \emph{radical} of $E$, denoted by
    $\sqrt E$, is the intersection of all prime
    congruences containing $E$.
\end{defin}

We denote by $\Delta$ the diagonal congruence on the semiring under consideration.

\begin{defin}\label{def:hullkernel-and-inverse}
    Let $S$ be a semiring.
    For every $f,g\in S$, set
    \begin{align*}
        \mathcal D(f,g)
        &:=\{\mathcal C\in\Spec_{\mathfrak c}(S)
        \mid (f,g)\notin\mathcal C\},\\
        \mathcal U(f,g)
        &:=\{\mathcal C\in\Spec_{\mathfrak c}(S)
        \mid (f,g)\in\mathcal C\}.
    \end{align*}

    The \emph{hull-kernel topology} on
    $\Spec_{\mathfrak c}(S)$ is the topology generated
    by the subbasis consisting of the sets
    $\mathcal D(f,g)$.

    The \emph{inverse topology} on
    $\Spec_{\mathfrak c}(S)$ is the topology generated
    by the subbasis consisting of the sets
    $\mathcal U(f,g)$.
\end{defin}

By \cite[Proposition 3.45 and Corollary 3.46]
{junraytolliver}, the prime congruence spectrum endowed
with the hull-kernel topology is a spectral space, and
the sets $\mathcal D(f,g)$ are quasi-compact open subsets.
Consequently, the inverse topology is its Hochster dual
(see \cite[Proposition 8]{Hochster}). In particular,
the prime congruence spectrum endowed with the inverse
topology is also spectral, and the sets $\mathcal U(f,g)$
are quasi-compact open subsets.

\begin{defin}
    Let $X$ be a spectral space. The
    \emph{constructible topology} on $X$ is the topology
    generated by the quasi-compact open subsets of $X$
    and their complements.
\end{defin}

The constructible topology of a spectral space
is compact, Hausdorff and totally disconnected
(see \cite[Lemma 5.23.2]{stacks-project}), and is finer than the original
topology. Moreover, a spectral space and its Hochster
dual have the same constructible topology.

In the following we will make use of the following characterization of closed
subsets: a subset $Z$ of a spectral space $X$ is closed
if and only if it is closed in the constructible topology
and $\overline{\{x\}}\subseteq Z$ for every $x\in Z$
(see \cite[Lemma 5.23.6]{stacks-project}).

\begin{oss}
    Let $M$ be a monoid and
    $\mathcal C$ a prime congruence on
    $\widetilde\Gamma_K[M]$. Since the quotient by
    $\mathcal C$ is totally ordered, every nonzero
    polynomial is equivalent modulo $\mathcal C$ to
    one of its terms.

    Consequently, a prime congruence is determined by
    the weak comparisons it induces on $\mathcal T(\widetilde\Gamma_K[M])$. More precisely, for two prime congruences
    $\mathcal C,\mathcal C'$ we have
    $\mathcal C\subseteq\mathcal C'$ if and only if
    \[
        \pi_{\mathcal C}(\alpha)
        \leq\pi_{\mathcal C}(\beta)
        \implies
        \pi_{\mathcal C'}(\alpha)
        \leq\pi_{\mathcal C'}(\beta)
    \]
    for all
    $\alpha,\beta\in\mathcal T(\widetilde\Gamma_K[M])$.

    Furthermore, it follows that the families of sets
    $\mathcal D(\alpha+\beta,\beta)$ and $\mathcal U(\alpha+\beta,\beta)$ where $\alpha$ and $\beta$ vary over all terms, form subbases for the hull-kernel
    and inverse topologies, respectively. Indeed,
    a weak (respectively strict) comparison between
    two polynomials holds if and only if some term
    of the first polynomial is weakly (respectively
    strictly) smaller than every term of the second.
    Comparisons involving the zero polynomial are
    obtained by regarding $\infty$ as its only term.
\end{oss}

From now on, unless otherwise specified, we will always
consider $\Spec_{\mathfrak c}(S)$ endowed with the
inverse topology. Notice that in this case
\[
    \mathcal C'\in\overline{\{\mathcal C\}}
    \iff \mathcal C'\subseteq\mathcal C.
\]

\subsection*{The correspondence between valuated preorders
and prime congruences}

We now let $\Lambda$ be a lattice.

\begin{defin}\label{def:congruence-to-preorder}
    Given a prime congruence
    $\mathcal C\in\Spec_{\mathfrak c}
    (\widetilde\Gamma_K[\Lambda])$, define the relation
    $\preceq_{\mathcal C}$ on
    $\mathcal T(\widetilde\Gamma_K[\Lambda])$ by
    \[
        at^u\preceq_{\mathcal C}bt^v
        \iff
        \pi_{\mathcal C}(at^u)
        \leq\pi_{\mathcal C}(bt^v).
    \]
    We denote this assignment by $\preceq_{(-)}$.
\end{defin}

Given a valuated preorder
$\preceq\ \in \ZR(\widetilde\Gamma_K,\Lambda)$, set
\[
    \kappa_\preceq :=
    \left(
    \mathcal T(\widetilde\Gamma_K[\Lambda])^\times/\asymp
    \right)\cup\{\infty\}.
\]
The relation $\preceq$ induces a total order on
$\kappa_\preceq$ given by
\[
    [at^u]\leq[bt^v] \iff at^u\preceq bt^v,
\]
with $\infty$ as its greatest element. We write $0$ for the class of $0t^0$ in $\kappa_\preceq^\times$, using additive notation for this group when convenient.
Endowed with addition given by the minimum with
respect to this order and multiplication induced by
the group operation on
$\mathcal T(\widetilde\Gamma_K[\Lambda])^\times/\asymp$, with $a\cdot \infty = \infty$ for all $a$, $\kappa_\preceq$ is a
totally ordered semifield.

Define
the surjective semiring homomorphism
\[
    \pi_\preceq\co
    \widetilde\Gamma_K[\Lambda]\twoheadrightarrow
    \kappa_\preceq
\]
by setting
\[
    \pi_\preceq(f)
    :=\min\{[f_ut^u]\mid u\in\Supp(f)\}
\]
for every nonzero polynomial
$f=\sum_u f_ut^u$, and $\pi_\preceq(\infty)=\infty$.

\begin{defin}\label{def:order-reversing-bijection}
    In the setting above, we define $\mathcal C_\preceq$
    to be the congruence kernel of $\pi_\preceq$, i.e.
    \[
        f\sim_{\mathcal C_\preceq}g
        \iff \pi_\preceq(f)=\pi_\preceq(g).
    \]
    We denote this assignment by $\mathcal C_{(-)}$.
\end{defin}

As $\kappa_\preceq$ is a totally ordered semifield,
$\mathcal C_\preceq$ is a prime congruence and
\[
    \kappa_\preceq
    \simeq\widetilde\Gamma_K[\Lambda]/\mathcal C_\preceq.
\]
Under this canonical identification, $\pi_\preceq$ agrees with
the quotient map $\pi_{\mathcal C_\preceq}$.

\begin{prop}\label{prop:bijection-cong-preorder}
    The assignments $\preceq_{(-)}$ and $\mathcal C_{(-)}$
    define mutually inverse, containment-preserving
    bijections between $\ZR(\widetilde\Gamma_K,\Lambda)$
    and $\Spec_{\mathfrak c}(\widetilde\Gamma_K[\Lambda])$.
\end{prop}

\begin{proof}
    The well-definedness of the assignments follows
    from \cite[Proposition 8.11]{FM22}.
    By construction we have
    $\preceq_{\mathcal C_\preceq}=\preceq$.
    Conversely, $\mathcal C$ and
    $\mathcal C_{\preceq_{\mathcal C}}$
    induce the same comparisons on terms, hence they
    coincide.

    To conclude, by the characterization of containment
    of prime congruences in terms of weak comparisons
    between terms, we have
    \[
        \preceq_1\subseteq\preceq_2
        \iff
        \mathcal C_{\preceq_1}
        \subseteq\mathcal C_{\preceq_2}.
    \]
\end{proof}

\begin{teorema}\label{theorem:homeomorphism-ZR-cong}
    The bijection of Proposition
    \ref{prop:bijection-cong-preorder} is a homeomorphism
    \[
        \ZR(\widetilde\Gamma_K,\Lambda)
        \simeq
        \Spec_{\mathfrak c}(\widetilde\Gamma_K[\Lambda]).
    \]
\end{teorema}

\begin{proof}
    For every pair of nonzero terms
    $\alpha,\beta\in
    \mathcal T(\widetilde\Gamma_K[\Lambda])^\times$,
    we have
    \begin{align*}
        \preceq_{(-)}^{-1}(\mathcal O(\alpha,\beta))
        &=\{\mathcal C\in \Spec_\mathfrak{c}(\widetilde\Gamma_K[\Lambda])\mid
        \pi_{\mathcal C}(\alpha)
        \leq\pi_{\mathcal C}(\beta)\}\\
        &=\mathcal U(\alpha+\beta,\alpha).
    \end{align*}
    Since $\preceq_{(-)}$ is a bijection and these
    sets form subbases for the respective topologies,
    it follows that $\preceq_{(-)}$ is a homeomorphism.
    Here comparisons involving $\infty$ give either
    the empty set or the entire prime congruence spectrum,
    since every prime congruence on
    $\widetilde\Gamma_K[\Lambda]$ has trivial ideal kernel.
\end{proof}

\begin{oss}
    When $\Gamma_K=\{0\}$, the space
    $\ZR(\B,\Lambda)$ is the space of preorders on $\Lambda$.
    The description of the associated prime congruences
    has its roots in the classical description of
    monomial orderings by real matrices given by
    Robbiano in \cite{robbiano}, and was developed in
    the context of polynomial and Laurent polynomial
    semirings over subsemirings of $\T$ by Jo\'o and Mincheva
    (see \cite[Proposition 4.3 and Theorem 4.6]
    {JooMincheva}).
\end{oss}

We conclude this section by introducing some objects and
invariants attached to a valuated preorder that will
be used throughout the paper.

\begin{defin}
    Let $\preceq\ \in\ZR(\widetilde\Gamma_K,\Lambda)$ be a valuated preorder. Define
    \[
        \lambda_\preceq \co
        \mathcal T(\widetilde\Gamma_K[\Lambda])^\times
        \rightarrow\kappa_\preceq^\times
    \]
    to be the group homomorphism obtained by restricting
    $\pi_\preceq$ to the group of invertible terms.
    We denote by $H_\preceq$ its kernel, i.e.
    \[
        H_\preceq
        =\{at^u\mid at^u\asymp 0t^0\}.
    \]
\end{defin}

\begin{defin}\label{def:k-and-d}
    Let $\preceq\ \in\ZR(\widetilde\Gamma_K,\Lambda)$.
    We denote by $k_\preceq$ the archimedean rank of
    the totally ordered abelian group
    $\kappa_\preceq^\times$. Furthermore, we set $d_\preceq
        :=\textup{rk}_\Z(\kappa_\preceq^\times/
        \lambda_\preceq(\Gamma_K))$.
    Here $\Gamma_K$ is identified with the subgroup of
    constant invertible terms of
    $\widetilde\Gamma_K[\Lambda]$.

    For a prime congruence
    $\mathcal C\in\Spec_{\mathfrak c}
    (\widetilde\Gamma_K[\Lambda])$, we set
    \[
        \kappa_{\mathcal C}
        :=\kappa_{\preceq_{\mathcal C}},\qquad
        k_{\mathcal C}
        :=k_{\preceq_{\mathcal C}},\qquad
        d_{\mathcal C}
        :=d_{\preceq_{\mathcal C}}.
    \]
\end{defin}

\begin{oss}
    Let $m:=\textup{rk}_\Z(\Lambda)$. By the description of prime
    congruences in terms of defining matrices
    (see \cite[Example 2.9 and Lemma 2.14]{FM22}),
    the group $\kappa_\preceq^\times$ admits an
    order-preserving embedding into
    $\R^{m+1}$ endowed with the lexicographic order.
    In particular, $k_\preceq\leq m+1$.

    Equivalently, $k_\preceq$ is the smallest
    nonnegative integer $k$ for which there exists
    an embedding of totally ordered semifields
    \[
        \iota_\preceq\co
        \kappa_\preceq\hookrightarrow\T^{(k)},
    \]
    by Hahn's embedding theorem
    (see \cite[Theorem A.5]{FM22}).
    Here $\T^{(k)}$ is the rank $k$ tropical semifield with its lexicographic order, with the convention $\T^{(0)}=\B$. Lastly, when $\Gamma_K=\{0\}$, we have $k_\preceq\leq m$.
\end{oss}

\resumetoc

\section{The unit ball construction and the main correspondence}\label{sec:3}

In this section we introduce the ring $A_\Lambda^\circ$ as the unit ball of a Bézout valuation and construct a homeomorphism between $\ZR(\widetilde\Gamma_K, \Lambda)$ and $\Spec(A_\Lambda^\circ)$. We also prove that the bijection between prime ideals of $A_\Lambda^\circ$ and prime $k$-ideals of the semiring unit ball $S_\Lambda^\circ$ of \cite[Theorem 2.12]{BFGN} is a homeomorphism.

\begin{defin}
   Given a semiring $S$, a $k$-ideal $I \subseteq S$ is an ideal such that for any $x \in I$, $ y \in S$ if $x+y \in I$ then $y \in I$. We will denote the set of prime $k$-ideals of $S$ as $\Spec_{k}(S)$ and we will refer to it as the $k$-spectrum of $S$. 
   In the following $\Spec_{k}(S)$ will be considered as a topological space by endowing it with the Zariski topology for which a base of open sets is given by the family $\{\hat{\mathcal D}(y)\}_{y \in S}$ with $\hat{\mathcal D}(y) := \{\mathfrak 
   p \in \Spec_{k}(S) \mid y \notin \mathfrak p\}$. 
\end{defin}
\begin{defin}
    Let $v \co R \rightarrow S$ be a valuation and let $\le$ be the partial order induced on $S$ by its sum. The \emph{unit ball} of the valuation $v$ is the subring $R^\circ = \{r \in R \mid v(r) \ge 1_S\}$ of $R$. Analogously, we will call the subsemiring $S^\circ = \{s \in S \mid s \ge 1_S\}$ of $S$ the unit ball of $S$.
\end{defin}
\begin{defin}
    An integral domain $R$ is \emph{Bézout} if every finitely generated ideal of $R$ is principal. A valuation $v \co R \rightarrow S$ is \emph{Bézout} if for every $a,b \in R$ there exist $x,y \in R^\circ$ such that $v(xa+yb) = v(a) \oplus v(b)$.
\end{defin}
Even if the semiring $S$ is not totally ordered, \cite[Proposition 1]{rumpyi} still holds:
\begin{prop}\label{prop:unit-ball-is-Bezout}
    Let $K$ be a field and $v \co K \rightarrow S$ be a Bézout valuation, then $K^\circ$ is a Bézout domain.
\end{prop}
\begin{proof}
    Let $a,b\in K^\circ$ be nonzero. Since $v$ is Bézout, there exist $x,y\in K^\circ$ such that $c:=xa+yb$ satisfies $v(c)=v(a)\oplus v(b)$. Thus $v(c)\leq v(a),v(b)$, and consequently $a/c,b/c\in K^\circ$. It follows that $(a,b)=(c)$, which concludes the proof.
\end{proof}
From now until Section \ref{sec:8}, unless otherwise specified, we fix a lattice $\Lambda$ of rank $m$ (allowing $m=0$) and we set $K(\Lambda):=\textup{Frac}(K[\Lambda])$. We start by recalling the following fact.
\begin{lem}\label{lem:radical-cancel}
    Let $E$ be a proper congruence on $\widetilde\Gamma_K[\Lambda]$. Then $E$ is radical if and only if $\widetilde\Gamma_K[\Lambda]/E$ is multiplicatively cancellative. In particular, $\sqrt E$ is proper and $\widetilde\Gamma_K[\Lambda]/\sqrt E$ is multiplicatively cancellative.
\end{lem}
\begin{proof}
    By Remark \ref{oss:ideal-kernel}, every proper congruence on $\widetilde\Gamma_K[\Lambda]$ is contained in $\mathcal C_{\textup{max}}$. Thus $\sqrt E$ is proper. Since every proper congruence on $\widetilde\Gamma_K[\Lambda]$ has trivial ideal kernel, so does every prime congruence on $\widetilde\Gamma_K[\Lambda]/E$. It follows from \cite[Proposition 5.18]{geometricbend} that $\widetilde\Gamma_K[\Lambda]/\sqrt E$ is multiplicatively cancellative. The converse implication follows from \cite[Proposition 3.10]{JooMincheva}.
\end{proof}
\begin{oss}
    By \cite[Corollary 4.3]{geometricbend}, applied to the diagonal congruence, two polynomials are equivalent modulo $\sqrt{\Delta}$ if and only if their evaluations coincide at all $(r,\omega)\in\R_{\geq 0}\times N_\R$. By homogeneity and continuity, it suffices to consider evaluations at $(1,\omega)$.

    Since these evaluations determine the lower Newton polyhedra of tropical polynomials, the semiring $\widetilde\Gamma_K[\Lambda]/\sqrt{\Delta}$ identifies with the semiring of polyhedra of the form
    \[
        \textup{Conv}_{\R\times\Lambda_\R}(Z)
        +\R_{\geq 0}\cdot(1,0)
    \]
    for finite subsets $Z\subseteq\Gamma_K\times\Lambda$, with addition given by the convex hull of the union and multiplication by Minkowski sum.
\end{oss}

Consider the composition
\[
    v\co K[\Lambda]\longrightarrow
    \widetilde\Gamma_K[\Lambda]
    \twoheadrightarrow
    \widetilde\Gamma_K[\Lambda]/\sqrt{\Delta},
\]
sending a polynomial to the image of its tropicalization with respect to $v_K$.

By the preceding remark, the evaluations at $(1,\omega)$ for $\omega\in N_\R$ distinguish the elements of the target of $v$. Since their compositions with $v$ are the weighted Gauss valuations
\[
    f=\sum_u a_ut^u\longmapsto
    \min_{u\in\Supp(f)}
    \{v_K(a_u)+\omega(u)\},
\]
it follows that $v$ is a valuation. Its surjectivity follows from that of tropicalization.

By Lemma \ref{lem:radical-cancel}, the semiring $\widetilde\Gamma_K[\Lambda]/\sqrt{\Delta}$ is multiplicatively cancellative, thus we can consider its semifield of fractions
\[
    S_\Lambda:=
    \textup{Frac}
    (\widetilde\Gamma_K[\Lambda]/\sqrt{\Delta}).
\]
Since $v$ maps nonzero polynomials to nonzero elements, it extends uniquely to a surjective valuation
\[
    v\co K(\Lambda)\longrightarrow S_\Lambda,
\]
denoted again by $v$.
\begin{defin}
The unit ball of $K(\Lambda)$ with respect to $v$ is 
\begin{align*}
    A_\Lambda^\circ := K(\Lambda)^\circ &=\{f/g \in K(\Lambda) \mid v(f/g) \ge 1_{S_\Lambda}\} \\
    & = \{f/g \in K(\Lambda) \mid v(f) \ge v(g)\}
\end{align*}
and similarly
\begin{align*}
    S_\Lambda^\circ:&= \{a/b \in S_\Lambda \mid a/b \ge 1_{S_\Lambda}\} \\ 
    & 
    = \{a/b \in S_\Lambda \mid a \ge b\}
\end{align*}
where $a\ge b$ if and only if $a+b=b$ in $S_\Lambda$. The same construction can be applied to any valued field of rank at most one, including trivially valued fields.
\end{defin}
\begin{oss}
    Under the polyhedral description above, the condition for an element $a/b$ to belong to $S_\Lambda^\circ$ is that $a\subseteq b$ as polyhedra.
\end{oss}
\begin{lem}\label{lem:universal-valuation-bezout}
    The valuation $v\co K(\Lambda)\rightarrow S_\Lambda$ is Bézout. In particular, from Proposition \ref{prop:unit-ball-is-Bezout}, $A_\Lambda^\circ$ is a Bézout domain.
\end{lem}
\begin{proof}
    Let $f=\sum_u a_ut^u$ and $g=\sum_u b_ut^u$ be nonzero elements of $K[\Lambda]$. For every exponent $u\in\Supp(f)\cup\Supp(g)$, choose $c_u\in\{a_u,b_u\}$ such that
    \[
        v_K(c_u)=\min\{v_K(a_u),v_K(b_u)\},
    \]
    making an arbitrary choice in case of equality. Set $h:=\sum_u c_ut^u$. By construction,
    \[
        \trop(h)=\trop(f)+\trop(g),
    \]
    hence $v(h)=v(f)+v(g)$.

    Moreover, by construction we can write $h=f_1+g_1$, where $f_1$ consists of the terms selected from $f$ and $g_1$ of those selected from $g$. As $f_1$ and $g_1$ are obtained by removing terms from $f$ and $g$, respectively, we have
    \[
        v(f_1)\geq v(f),\qquad
        v(g_1)\geq v(g).
    \]
    It follows that
    \[
        x:=\frac{f_1}{f}\in A_\Lambda^\circ,
        \qquad
        y:=\frac{g_1}{g}\in A_\Lambda^\circ.
    \]
    Thus
    \[
        v(xf+yg)=v(h)=v(f)+v(g).
    \]

    For arbitrary nonzero elements $F,G\in K(\Lambda)$, taking a common denominator we can assume we can write $F=f/d$ and $G=g/d$ with $f,g,d\in K[\Lambda]$ and $d\neq 0$. Choosing $x,y\in A_\Lambda^\circ$ as above, we obtain
    \begin{align*}
        v(xF+yG)
        &=\frac{v(xf+yg)}{v(d)}\\
        &=\frac{v(f)+v(g)}{v(d)}\\
        &=v(F)+v(G).
    \end{align*}
    The cases in which $F$ or $G$ is $0$ are immediate. Thus $v$ is a Bézout valuation and, by Proposition \ref{prop:unit-ball-is-Bezout}, $A_\Lambda^\circ$ is a Bézout domain.
\end{proof}
We have $\mathcal R_K\subseteq A_\Lambda^\circ$, since the restriction of $v$ to $K$ is induced by $v_K$ on constant terms. Moreover, $\textup{Frac}(A_\Lambda^\circ)=K(\Lambda)$. Indeed, for $h\in K(\Lambda)^\times$, by surjectivity of $v$ there exists an element $g$ with $v(g)=(1_{S_\Lambda}+v(h))^{-1}$. As $1_{S_\Lambda}+v(h) \le 1_{S_\Lambda}$ it follows that $g,gh\in A_\Lambda^\circ$, so $h=(gh)/g$.

\begin{prop}\label{prop:universal-monomial-valuation}
    Let $T$ be an idempotent $\widetilde\Gamma_K$-algebra with structure morphism $\iota$ and let $w\co K(\Lambda)\rightarrow T$ be a valuation compatible with $v_K$, i.e.\ $w|_K=\iota\circ v_K$. Assume that $w$ is monomial with respect to $\Lambda$, i.e.\ that
    \[
        w\left(\sum_u a_ut^u\right)
        =\sum_u w(a_ut^u)
    \]
    holds for every Laurent polynomial in $K[\Lambda]$. Then there exists a unique homomorphism of $\widetilde\Gamma_K$-algebras $\varphi\co S_\Lambda\rightarrow T$ such that $w=\varphi\circ v$.
\end{prop}
\begin{proof}
    Consider the homomorphism of semirings
    \[
        \psi\co\widetilde\Gamma_K[\Lambda]
        \longrightarrow T
    \]
    defined by
    \[
        \psi\left(\sum_u\gamma_ut^u\right)
        :=\sum_u\iota(\gamma_u)w(t^u).
    \]
    By compatibility with $v_K$ and monomiality of $w$, we have
    \[
        w(f)=\psi(\trop(f))
    \]
    for every $f\in K[\Lambda]$. Since tropicalization is surjective, every nonzero polynomial in $\widetilde\Gamma_K[\Lambda]$ is mapped by $\psi$ to an invertible element of $T$. Consequently, the quotient by the congruence kernel of $\psi$ is multiplicatively cancellative.

    By Lemma \ref{lem:radical-cancel}, the congruence kernel of $\psi$ is radical and therefore contains $\sqrt{\Delta}$. Thus $\psi$ factors through $\widetilde\Gamma_K[\Lambda]/\sqrt{\Delta}$ and, since every nonzero element of the latter is mapped to an invertible element of $T$, it extends to a homomorphism
    \[
        \varphi\co S_\Lambda\longrightarrow T.
    \]
    By construction $w=\varphi\circ v$, and uniqueness follows from the surjectivity of $v$.
\end{proof}
\begin{oss}
    Proposition \ref{prop:universal-monomial-valuation} relates our construction to the universal tropicalization of Giansiracusa and Giansiracusa. Let
    \[
        \nu_{\mathrm{univ}}\co K(\Lambda)\longrightarrow U
    \]
    be the universal valuation compatible with $v_K$ constructed in \cite[Corollary 3.5.4]{GG22}, and let $E_{\mathrm{mon}}$ be the congruence on $U$ generated by the relations
    \[
        \nu_{\mathrm{univ}}\left(\sum_u a_ut^u\right)
        \sim\sum_u\nu_{\mathrm{univ}}(a_ut^u)
    \]
    for all Laurent polynomials in $K[\Lambda]$. By the universal property of $\nu_{\mathrm{univ}}$, the quotient $U/E_{\mathrm{mon}}$ represents the functor of valuations compatible with $v_K$ that are monomial with respect to $\Lambda$. Hence Proposition \ref{prop:universal-monomial-valuation} yields a canonical isomorphism
    \[
        U/E_{\mathrm{mon}}\simeq S_\Lambda.
    \]
    Thus our valuation is obtained from the universal valuation by imposing monomiality with respect to the chosen lattice.
\end{oss}
The restriction $v^\circ\co A_\Lambda^\circ \rightarrow S_\Lambda^\circ$ of the valuation $v$ is surjective. By \cite[Theorem 2.12]{BFGN}, there is a bijection between the prime ideals of $A_\Lambda^\circ$ and the prime $k$-ideals of $S_\Lambda^\circ$. Although this correspondence is not needed for our main results, we show for completeness that it is a homeomorphism.

\begin{prop}\label{prop:correspondence-is-homeo}
    The bijection of \cite[Theorem 2.12]{BFGN} is a homeomorphism
    \[
        \Spec(A_\Lambda^\circ)
        \simeq \Spec_k(S_\Lambda^\circ).
    \]
\end{prop}
\begin{proof}
    By \cite[Theorem 2.12]{BFGN}, the assignments $\mathfrak p\mapsto v^\circ(\mathfrak p)$ and $\mathfrak q\mapsto(v^\circ)^{-1}(\mathfrak q)$ are mutually inverse bijections. Denoting the former by $\varphi$, for every $a\in A_\Lambda^\circ$ we have
    \begin{align*}
        \mathfrak p\in\mathcal D(a)
        &\iff a\notin\mathfrak p\\
        &\iff v^\circ(a)\notin v^\circ(\mathfrak p)\\
        &\iff \varphi(\mathfrak p)
        \in\hat{\mathcal D}(v^\circ(a)).
    \end{align*}
    Hence
    \[
        \varphi(\mathcal D(a))
        =\hat{\mathcal D}(v^\circ(a)).
    \]
    Since $v^\circ$ is surjective, $\varphi$ identifies the bases of open subsets of the two spaces and is therefore a homeomorphism.
\end{proof}
  Given $\preceq\in\ZR(\widetilde\Gamma_K,\Lambda)$, the map $\pi_\preceq\co\widetilde\Gamma_K[\Lambda]\twoheadrightarrow\kappa_\preceq$ factors through $\widetilde\Gamma_K[\Lambda]/\sqrt\Delta$, since $\sqrt\Delta\subseteq\mathcal C_\preceq$, and extends to the fraction semifield $S_\Lambda$, since its ideal kernel is trivial. We denote the extended map again by $\pi_\preceq$.

\begin{defin}
    Given a valuated preorder $\preceq \in \ZR(\widetilde\Gamma_K, \Lambda)$ we denote as $v_\preceq$ the valuation $ \pi_\preceq \circ v \co K(\Lambda) \rightarrow \kappa_\preceq$. 
\end{defin}
\begin{oss}
    Notice that given a nonzero polynomial $f=\sum_u a_ut^u\in K[\Lambda]$, the following holds
    \[
        v_\preceq(f) = \min_{u\in\Supp(f)}\{\pi_\preceq(v_K(a_u)t^u)\} = \min_{u\in\Supp(f)}\{v_\preceq(a_ut^u)\}.
    \]
    Thus the valuation $v_\preceq$ is monomial.
\end{oss}
\begin{defin}
    Given a valuated preorder $\preceq \in  \ZR(\widetilde\Gamma_K, \Lambda)$, let $\mathcal R_\preceq := \{f/g \in K(\Lambda) \mid v_\preceq(f) \ge v_\preceq(g)\}$ be the unit ball of the valuation $v_\preceq$. It is a valuation ring whose maximal ideal is $\mathfrak m_\preceq :=  \{f/g \in K(\Lambda) \mid v_\preceq(f) > v_\preceq(g)\}$.
\end{defin}
\begin{oss}\label{oss:containment-intersection}
      By definition and as $\pi_\preceq$ is a homomorphism of semirings, it follows that $A_\Lambda^\circ$ is contained in $\mathcal R_\preceq$ for all $\preceq \in \ZR(\widetilde\Gamma_K,\Lambda)$.
\end{oss}
\begin{teorema}\label{theorem:correspondence-ideals-orders}
   The map $\varphi \co \ZR(\widetilde\Gamma_K,\Lambda) \rightarrow \Spec(A_\Lambda^\circ)$ defined by $\varphi(\preceq) = \mathfrak p _\preceq := \mathfrak m_\preceq \cap A_\Lambda^\circ$ is an order-reversing bijection. Furthermore, for every valuated preorder $\preceq$ we have $(A_\Lambda^\circ)_{\mathfrak{p}_\preceq} = \mathcal R_\preceq$.
\end{teorema}
\begin{proof}
   Fix $\preceq \in \ZR(\widetilde\Gamma_K,\Lambda)$, then from Remark \ref{oss:containment-intersection} it follows that $(A_\Lambda^\circ)_{\mathfrak{p}_\preceq} \subseteq \mathcal R_\preceq$. Since $A_\Lambda^\circ$ is Bézout, thus Prüfer, every local ring $A_\Lambda^\circ \subseteq \mathcal R \subseteq \textup{Frac}(A_\Lambda^\circ)$ is a localization of $A_\Lambda^\circ$ at a prime ideal. Hence $\mathcal R_\preceq = (A_\Lambda^\circ)_\mathfrak{q}$ for some $\mathfrak q \in \Spec(A_\Lambda^\circ)$. Therefore $\mathfrak q \mathcal R_\preceq = \mathfrak m_\preceq$ which implies $\mathfrak p_\preceq = \mathfrak q$ and $(A_\Lambda^\circ)_{\mathfrak{p}_\preceq} = \mathcal R_\preceq$. This also proves that $\varphi$ is injective, as distinct valuated preorders define distinct valuation rings.

   Let now $\mathfrak p \in \Spec(A_\Lambda^\circ)$ be a prime ideal. As $A_\Lambda^\circ$ is Bézout, $(A_\Lambda^\circ)_\mathfrak{p}$ is a valuation ring. Denote by $\nu$ an associated valuation. Define the relation $\preceq_\mathfrak{p}$ on $\mathcal T (\widetilde\Gamma_K[\Lambda])$ as
   \[
        at^u \preceq_\mathfrak{p} bt^v \iff \nu(s_K(a)t^u) \le \nu(s_K(b)t^v).
   \]
    Since $\mathcal R_K\subseteq A_\Lambda^\circ$, the restriction of $\nu$ to $K$ coarsens $v_K$. In particular, $\nu$ is trivial on $\mathcal R_K^\times$, and the preorder $\preceq_\mathfrak p$ respects the order on $\Gamma_K$, thus $\preceq_\mathfrak{p} \in \ZR(\widetilde\Gamma_K,\Lambda)$.

    Let $f = \sum_{u} a_u t^u \in K[\Lambda]$ be a nonzero polynomial, then by definition of $A_\Lambda^\circ$ we have $a_ut^u/f \in A_\Lambda^\circ \subseteq (A_\Lambda^\circ)_\mathfrak{p}$ for any $u \in \Supp(f)$. Therefore $\nu(f) \le \min_{u \in \Supp(f)} \{\nu(a_ut^u)\}$.
    Since the opposite inequality holds by definition of valuation, we have 
    \[
        \nu(f) = \min_{u \in \Supp(f)} \{\nu(a_ut^u)\}.
    \]
    Thus, by construction of $\preceq_\mathfrak{p}$, the valuations $\nu$ and $v_{\preceq_{\mathfrak p}}$ are equivalent, from which it follows that $\mathfrak p = \mathfrak p_{\preceq_\mathfrak{p}}$. Thus $\varphi$ is bijective.

        Finally, by the correspondence between valuated
    preorders and their associated valuation rings,
    we have
    \[
        \preceq_1\subseteq\preceq_2
        \iff
        \mathcal R_{\preceq_1}\subseteq
        \mathcal R_{\preceq_2}.
    \]
    Since
    $\mathcal R_{\preceq_i}
    =(A_\Lambda^\circ)_{\mathfrak p_{\preceq_i}}$
    for $i=1,2$, it follows that
    \[
        \preceq_1\subseteq\preceq_2
        \iff
        \mathfrak p_{\preceq_1}\supseteq
        \mathfrak p_{\preceq_2}.
    \]
    Thus $\varphi$ is order-reversing.
\end{proof}
For $\mathfrak p\in\Spec(A_\Lambda^\circ)$ we denote by
$\preceq_\mathfrak p$ the corresponding valuated preorder and set
$\mathcal C_\mathfrak p:=\mathcal C_{\preceq_\mathfrak p}$,
$\pi_\mathfrak p:=\pi_{\preceq_\mathfrak p}$ and
$v_\mathfrak p:=v_{\preceq_\mathfrak p}$. 

\begin{cor}\label{cor:unit-ball-intersection-val-rings}
    For every $\mathfrak p\in\Spec(A_\Lambda^\circ)$ the following identifications hold
    \[
       A_\Lambda^\circ = \bigcap_{\preceq \in \ZR(\widetilde\Gamma_K, \Lambda)} \mathcal R_\preceq, \quad \quad \quad \quad \textup{Frac}(A_\Lambda^\circ /\mathfrak p) \simeq \mathcal R_{\preceq_\mathfrak{p}} / \mathfrak m _{\preceq_\mathfrak{p}}. 
    \]
\end{cor}
\begin{proof}
    As $A_\Lambda^\circ$ is a domain, it is the intersection of all its localizations at prime ideals. Thus from Theorem \ref{theorem:correspondence-ideals-orders} the first statement follows. The second statement follows from Theorem \ref{theorem:correspondence-ideals-orders} and the canonical isomorphism
    \[
        \textup{Frac}(A_\Lambda^\circ/\mathfrak p)
        \simeq
        \frac{(A_\Lambda^\circ)_\mathfrak p}{\mathfrak p(A_\Lambda^\circ)_\mathfrak p}.
    \]
\end{proof}

\begin{prop}\label{prop:homeomorphism-spec-ZR}
    The bijection $\varphi$ of Theorem \ref{theorem:correspondence-ideals-orders} is a homeomorphism $\ZR(\widetilde\Gamma_K, \Lambda) \simeq \Spec(A_\Lambda^\circ)$.
\end{prop}
\begin{proof}
    Since $\Lambda$ is a group, as noted in Remark \ref{oss:subbasis-ZR-lattice} the set of opens $\{\mathcal O(at^u) \mid at^u \in \mathcal T(\widetilde\Gamma_K[\Lambda])^\times \}$ is a subbasis for the topology. Let $at^u \in \mathcal T(\widetilde\Gamma_K[\Lambda])^\times$. By Theorem \ref{theorem:correspondence-ideals-orders} we have 
    \begin{align*}
       \preceq \in \mathcal O(at^u) & \iff  0t^0 \preceq at^u \\
       & \iff s_K(a)t^u \in \mathcal R_\preceq \\
       & \iff s_K(a)t^u \in (A_\Lambda^\circ)_{\mathfrak p_\preceq}
    \end{align*}
    Since $A_\Lambda^\circ$ is Bézout, we can write $s_K(a)t^u$ as $f/g$ for coprime elements $f,g \in A_\Lambda^\circ$. Therefore $\preceq \in \mathcal O(at^u)$ if and only if $g \notin \mathfrak p_\preceq$ from which it follows that $\varphi(\mathcal O(at^u) ) = \mathcal D(g)$. Thus $\varphi$ is open.

    Conversely, given $f/g \in A_\Lambda^\circ$ nonzero, $f/g \notin \mathfrak p_\preceq$ if and only if $v_\preceq(f) = v_\preceq(g)$ which, by definition of $A_\Lambda^\circ$ is equivalent to $v_\preceq(f) \le v_\preceq(g)$. Writing $f = \sum_u a_ut^u$ and $g = \sum_v b_vt^v$, by monomiality of $v_\preceq$ we obtain:
    \[
        \varphi^{-1}(\mathcal D (f/g))=
        \bigcup_{u\in \Supp(f)}
        \bigcap_{v\in \Supp(g)}
        \mathcal O\left(
        (v_K(b_v)-v_K(a_u))t^{v-u}
        \right).
    \]
    Thus $\varphi$ is continuous, hence a homeomorphism.
\end{proof}

\section{The commutative algebra of \texorpdfstring{$A_\Lambda^\circ$}{Lg}}\label{sec:4}

In this section we use the homeomorphism of Theorem \ref{theorem:correspondence-ideals-orders} and Proposition \ref{prop:homeomorphism-spec-ZR} to translate tropical constructions into ring-theoretic operations. We start by studying some properties of $A_\Lambda^\circ$ and relate them to known invariants of prime congruences over $\widetilde\Gamma_K[\Lambda]$. 

We start by noticing the following fact. 

\begin{lem}\label{lem:not-noetherian}
    For $K$ nontrivially valued and for every lattice $\Lambda$ of rank $m \ge 1$, the ring $A_\Lambda^\circ$ is not Noetherian.
\end{lem}
\begin{proof}
    Choose a basis of $\Lambda$, identifying it with $\Z^m$. Let $\gamma \in \Gamma_K$ be strictly positive and consider the valuated preorder $\preceq$ associated to the vector $\omega := (1,  \gamma\sqrt{2}, 0, \dots , 0) \in \R^{m+1}$, i.e.\ 
    \[
        at^u \preceq bt^v \iff \langle (a,u), \omega \rangle \le \langle (b,v), \omega \rangle.
    \]
    We have $\kappa_{\preceq}^\times = v_\preceq(K(\Lambda)^\times) \simeq \Gamma_K + \gamma\sqrt 2 \Z \subseteq \R$. As this group contains the non-discrete group $\gamma(\Z+\sqrt 2 \Z)$, it is not discrete. Thus the valuation ring $\mathcal R_\preceq$ is not Noetherian. By Theorem \ref{theorem:correspondence-ideals-orders} we have $\mathcal R_\preceq =(A_\Lambda^\circ)_{\mathfrak p _\preceq}$, thus $A_\Lambda^\circ$ is also not Noetherian.
\end{proof}
\begin{oss}
    In the case of trivial valuation, as shown in \cite[Example 2.21 and Proposition 2.22]{BFGN}, Noetherianity holds precisely for $m\leq 1$.
\end{oss}

We prove the following proposition in an intrinsic way, without the use of defining matrices for congruences, but most of its content is already present, explicitly or implicitly, in \cite[Section 4]{JooMincheva} and \cite{Minchevadimension}.

\begin{prop}\label{prop:commutative-algebra}
Let $(K,v_K)$ be a valued field with valuation of rank at most one and let $\Lambda$ be a lattice of rank $m$. Let $\preceq \in \ZR(\widetilde\Gamma_K,\Lambda)$ be a valuated preorder and $\mathfrak p_\preceq \subseteq A_\Lambda^\circ$ be the associated prime ideal. The following equalities hold:
        \begin{enumerate}
            \item [(1)]$\textup{dim}(A_\Lambda^\circ) = \textup{dim}(\widetilde\Gamma_K[\Lambda]) = 
                \begin{cases}
                    m & \widetilde\Gamma_K = \B \\
                    m+1 & \text{otherwise} 
                \end{cases}$;
            \item [(2)]$\textup{ht}(\mathfrak p _\preceq)  = \textup{dim}((A_\Lambda^\circ)_{\mathfrak p _ \preceq}) = k_\preceq$.
    \end{enumerate}
\end{prop}
\begin{proof}
\begin{enumerate}
\item 
[(1)]This statement follows from the order reversing homeomorphism between $\Spec(A_\Lambda^\circ)$ and $\Spec_\mathfrak{c}(\widetilde\Gamma_K[\Lambda])$ given by Theorem \ref{theorem:homeomorphism-ZR-cong}, Proposition \ref{prop:homeomorphism-spec-ZR}, and from \cite[Theorem 3.16]{Minchevadimension}. 

\item [(2)] It follows from the homeomorphism between $\ZR(\widetilde\Gamma_K , \Lambda)$ and $\Spec(A_\Lambda^\circ)$ that prime ideals below $\mathfrak p _\preceq$ correspond to coarsenings of $\preceq$. These in turn correspond to convex subgroups of $\kappa_\preceq^\times$. Thus chains of primes 
\[
    \mathfrak{p}_0 \subsetneq \dots \subsetneq \mathfrak{p}_\preceq
\]
correspond to chains of convex subgroups of $\kappa_\preceq^\times$. As the archimedean rank of $\kappa_\preceq^\times$ is $k_\preceq$, we have that $\textup{ht}(\mathfrak p _\preceq) = k_\preceq$.

\end{enumerate}
\end{proof}
\begin{oss}
    By Theorem \ref{theorem:correspondence-ideals-orders} and Proposition \ref{prop:homeomorphism-spec-ZR}, localization at a prime ideal $\mathfrak p$ of $A_\Lambda^\circ$ corresponds, at the level of spectra, to quotienting $\widetilde\Gamma_K[\Lambda]$ by the prime congruence $\mathcal C_{\mathfrak p}$. It is then natural to ask which operation on $\widetilde\Gamma_K[\Lambda]$ corresponds to taking the quotient of $A_\Lambda^\circ$ by $\mathfrak p$.
    
    In \cite{tanaka}, the author introduces localization of an idempotent semiring at a multiplicatively closed subset. However, since every prime congruence on $\widetilde\Gamma_K[\Lambda]$ has trivial ideal kernel, localization at the complement of the ideal kernel of $\mathcal C_{\mathfrak p}$ is independent of the choice of $\mathfrak p$. Hence this operation cannot, in general, recover the space
    \[
        \{\mathcal D\in
        \Spec_{\mathfrak c}(\widetilde\Gamma_K[\Lambda])
        \mid \mathcal D\subseteq\mathcal C_{\mathfrak p}\}
    \]
    corresponding to $\Spec(A_\Lambda^\circ/\mathfrak p)$. In the following, we address this question by introducing a residual construction associated to a valuated preorder.
\end{oss}

\begin{defin}
    Let $\preceq \in \ZR(\widetilde\Gamma_K, \Lambda)$ be a valuated preorder. For every $\gamma \in \kappa_\preceq^\times$ define the following additive groups
    \begin{align*}
        F_{\ge \gamma} &:= \{f/g \in K(\Lambda) \mid v_\preceq(f/g) \ge \gamma\}, \\
        F_{> \gamma} &:= \{f/g \in K(\Lambda) \mid v_\preceq(f/g) > \gamma\}.
    \end{align*}
    The graded field associated to this filtration is 
    \[
        \textup{gr}_\preceq(K(\Lambda)) := \bigoplus_{\gamma \in \kappa_\preceq^\times}F_{\ge \gamma} / F_{> \gamma}.
    \]
    We denote as $\textup{gr}_\preceq(K(\Lambda))_\gamma := F_{\ge \gamma} / F_{> \gamma}$ the degree $\gamma$ homogeneous component of $\textup{gr}_\preceq(K(\Lambda))$.
    
    For a nonzero element $f/g \in K(\Lambda)$, set $\gamma := v_\preceq(f/g)$. The initial $\textup{in}_\preceq(f/g)$ of $f/g$ is the class of $f/g$ in $\textup{gr}_\preceq(K(\Lambda))_\gamma$.
\end{defin}
\begin{oss}
    As $v_\preceq$ is multiplicative, for nonzero $f,g\in K(\Lambda)$ we have 
    \[
        \textup{in}_\preceq(f/g) = \textup{in}_\preceq(f)/ \textup{in}_\preceq(g).
    \]
\end{oss}
\begin{defin}
    Let $\preceq\in\ZR(\widetilde\Gamma_K,\Lambda)$ be a valuated preorder.
    Via the identification
    $\mathcal T(\widetilde\Gamma_K[\Lambda])^\times\simeq\Gamma_K\times\Lambda$,
    let $\textup{pr}_\Lambda$ be the projection onto the second factor.
    We define the residual lattice of $\preceq$ as
    \[
        \Lambda_\preceq:=\textup{pr}_\Lambda(H_\preceq)\subseteq\Lambda.
    \]
\end{defin}
\begin{defin}
    Let $\preceq\in\ZR(\widetilde\Gamma_K,\Lambda)$ be a valuated preorder.
    Since $\Gamma_K$ has rank at most one, $v_\preceq|_K$ is either
    trivial or equivalent to $v_K$. Define the valued field
    \[
        (K_\preceq,v):=
        \begin{cases}
            (\kappa,v_{\text{triv}}) & \text{if } v_\preceq|_K\text{ is nontrivial},\\
            (K,v_K) & \text{if } v_\preceq|_K\text{ is trivial}.
        \end{cases}
    \]
    Denote as $\widetilde\Gamma_{K_\preceq}$ its associated tropical semifield.
    Let $\sigma\co\widetilde\Gamma_K\rightarrow\B$ be the canonical
    morphism and set
    \[
        \sigma_\preceq\co\widetilde\Gamma_K\longrightarrow\widetilde\Gamma_{K_\preceq},
        \qquad
        \sigma_\preceq:=
        \begin{cases}
            \sigma & \text{if } v_\preceq|_K\text{ is nontrivial},\\
            \textup{id}_{\widetilde\Gamma_K} & \text{if } v_\preceq|_K\text{ is trivial}.
        \end{cases}
    \]
    When $K$ is nontrivially valued, we refer to these two cases by
    $K_\preceq=\kappa$ and $K_\preceq=K$, respectively. When $K$ is
    trivially valued, the second case always applies and $\kappa=K$
    canonically.
\end{defin}
Given a prime congruence $\mathcal C$ on $\widetilde\Gamma_K[\Lambda]$, if needed, for each of the objects introduced in the two definitions above we use the subscript $\mathcal C$ to indicate the corresponding object for the valuated preorder $\preceq_\mathcal{C}$.
\begin{lem}\label{lem:iso-terms-residue}
    The map $H_\preceq \rightarrow \mathcal T(\widetilde\Gamma_{K_\preceq}[\Lambda_\preceq])^\times$ defined by $at^u \mapsto \sigma_\preceq(a)t^u$ is an isomorphism of groups.
\end{lem}
\begin{proof}
If $v_\preceq|_K$ is trivial, then $\sigma_\preceq$ is the identity of $\widetilde\Gamma_K$ and $H_\preceq=\Gamma_K\times\Lambda_\preceq$ under the identification with terms, so the statement follows. 

If $v_\preceq|_K$ is nontrivial, by definition of $\Lambda_\preceq$ for every $u \in \Lambda_\preceq$ there exists $\gamma_u \in \Gamma_K$ such that $\pi_\preceq(\gamma_u t^u)=0$. But $\gamma_u$ is unique with this property: assume there exists $\gamma_u' \neq \gamma_u$ such that $\pi_\preceq(\gamma_u't^u) = 0$, then $\gamma_ut^u \asymp \gamma_u't^u$ which implies $(\gamma_u-\gamma_u')t^0 \asymp 0t^0$. As in this case $\pi_\preceq$ restricted to $\Gamma_K$ is injective, $\gamma_u = \gamma'_u$. This concludes the proof.
\end{proof}
\begin{prop} \label{prop:residue-iso}
    Let $\preceq \in \ZR(\widetilde\Gamma_K, \Lambda)$ be a valuated preorder. The following isomorphism of fields holds
    \[
        \mathcal R_\preceq / \mathfrak m _\preceq \simeq K_\preceq(\Lambda_\preceq).
    \]
\end{prop}
\begin{proof}
    Fix a valuated preorder $\preceq \in \ZR(\widetilde\Gamma_K, \Lambda)$. For every $u \in \Lambda_\preceq$ we can choose an element $c_u \in K^\times$ such that $v_\preceq(c_ut^u)=0$, furthermore we can do it in such a way that $c_{u+v}=c_uc_v$. Indeed
    \begin{itemize}
        \item if $v_\preceq|_K$ is nontrivial, choose a basis $u_1, \dots , u_s$ for $\Lambda_\preceq$ and lifts $c_{u_i} \in K^\times$ of the elements $\gamma_{u_i}$ of the proof of Lemma \ref{lem:iso-terms-residue}. Let $u :=\sum_i n_i u_i$, then we can extend the choice multiplicatively by setting
        \[
            c_u = \prod_{i=1}^s c_{u_i}^{n_i}.
        \]
        Furthermore, the uniqueness of $\gamma_u$ implies $\gamma_{u+v}=\gamma_u+\gamma_v$.

        \item if $v_\preceq|_K$ is trivial, set $c_u:=1$ for all $u \in \Lambda_\preceq$.
    \end{itemize}

    Restricting the quotient map $\mathcal R _\preceq \twoheadrightarrow \mathcal R _\preceq / \mathfrak m _\preceq$ to $K \cap \mathcal R _\preceq$ induces an embedding of $K_\preceq$ into $\mathcal R _\preceq / \mathfrak m _\preceq$.
    By definition, $\textup{gr}_\preceq(K(\Lambda))_0 = \mathcal R _\preceq / \mathfrak m _\preceq$. We define the ring homomorphism 
    \[
        \Phi_\preceq \co K_\preceq[\Lambda_\preceq] \rightarrow \mathcal R _\preceq / \mathfrak m _\preceq
    \] 
    by $\Phi_\preceq(\sum_{u} a_ut^u) = \sum_{u} a_u \textup{in}_\preceq (c_ut^u)$.

     We proceed now to prove its injectivity and surjectivity. For a nonzero polynomial $f = \sum_{u\in\Supp(f)} a_ut^u \in K_\preceq[\Lambda_\preceq]$ let $\tilde a_u$ be a lift of $a_u$ to $\mathcal R_K^\times$ if $v_\preceq|_K$ is nontrivial and $\tilde{a}_u := a_u$ if $v_\preceq|_K$ is trivial. Set $\tilde{f} :=  \sum_{u} \tilde{a}_u c_ut^u \in K[\Lambda]$. Then 
     \[
        v_\preceq (\tilde{f}  )  = \min_u \{v_\preceq (\tilde{a}_uc_ut^u) \} = \min_u \{v_\preceq (\tilde{a}_u) + v_\preceq(c_ut^u)\} = 0
     \]
     and it follows that $\Phi_\preceq(f) \neq 0 \in \mathcal R _\preceq / \mathfrak m _\preceq$. This proves the injectivity of $\Phi_\preceq$. Since $\mathcal R _\preceq / \mathfrak m _\preceq$ is a field, $\Phi_\preceq$ extends uniquely to an embedding $K_\preceq(\Lambda_\preceq) \hookrightarrow \mathcal R _\preceq / \mathfrak m _\preceq$ that we denote again as $\Phi_\preceq$.

    As for the surjectivity of $\Phi_\preceq$, every nonzero element of $\mathcal R _\preceq / \mathfrak m _\preceq = \textup{gr}_\preceq(K(\Lambda))_0$ can be written as $\textup{in}_\preceq(f/g)$ for elements $f,g \in K[\Lambda]$ with $v_\preceq(f)=v_\preceq(g)$. Let $\tau$ be a term of $g$  such that $v_\preceq(\tau) = v_\preceq(g)$ thus 
    \[
        \textup{in}_\preceq  (f/g) = \frac{\textup{in}_\preceq ( f/\tau)} {\textup{in}_\preceq( g/\tau)}.
    \]
    Denoting by $[h]_0$ the class of an element $h\in\mathcal R_\preceq$ in $\textup{gr}_\preceq(K(\Lambda))_0$, it follows that  if $f = \sum_u a_u t^u$ then
    \[
        \textup{in}_\preceq (f/\tau) = \left [\sum_{u} \frac{a_ut^u}{\tau} \right ]_0 = \sum_{u} \left [\frac{a_ut^u}{\tau} \right ]_0 = \sum_{u \, : \, v_\preceq(a_ut^u) = v_\preceq(f)} \textup{in}_\preceq(a_ut^u / \tau) 
    \]
    and analogously for $\textup{in}_\preceq ( g/\tau)$. To conclude, for any $u \in \Supp(f)$ such that $ v_\preceq(a_ut^u) = v_\preceq(f)$ denote $a_ut^u/\tau$ as $bt^v$. Then $v \in \Lambda_\preceq$ and $v_\preceq(b/c_v)=0$, thus $\overline{b/c_v}$ belongs to $K_\preceq$. Finally
    \[
        \textup{in}_\preceq(a_ut^u / \tau) = \overline{ b / c_v }\textup{in}_\preceq(c_vt^v) = \Phi_\preceq \left (\overline{ b / c_v } t^v \right )
    \]
    and, by the same computation for $g/\tau$, we conclude that $\textup{in}_\preceq(f/g)$ belongs to the image of $\Phi_\preceq$, proving surjectivity.
\end{proof}
\begin{oss}
    When $v_\preceq|_K$ is nontrivial, the isomorphism $\Phi_\preceq$ depends on the choice of the multiplicative lifts $c_u$. Given another such choice $c'_u$, the map
    \[
        \chi\co\Lambda_\preceq\longrightarrow\kappa^\times,
        \qquad
        u\longmapsto\overline{c'_u/c_u}
    \]
    is a group homomorphism, and the corresponding isomorphisms differ by the automorphism of $K_\preceq(\Lambda_\preceq)$ induced by $t^u\mapsto\chi(u)t^u$. Since $\kappa$ is trivially valued, this automorphism preserves the valuation $v_\preceq^\textup{res}$ and hence the ring $A_\preceq^\circ$ that we will introduce later. In particular, the image of $A_\preceq^\circ$ under $\Phi_\preceq$ is independent of these choices.
\end{oss}
\begin{defin}
    Let $\preceq \in \ZR(\widetilde\Gamma_K, \Lambda)$ be a valuated preorder. Define 
    \[
        S_\preceq := \textup{Frac}(\widetilde\Gamma_{K_\preceq}[\Lambda_\preceq] / \sqrt{\Delta})
    \]
    and let $v_\preceq^{\textup{res}}$ be the valuation
    \[
        K_\preceq(\Lambda_\preceq) \rightarrow S_\preceq
    \]
    defined analogously to $v$ (see Section \ref{sec:3}). Finally, set    
    \[
        A_\preceq^\circ:=\{f/g \in K_\preceq(\Lambda_\preceq) \mid v_\preceq^{\textup{res}}(f) \ge v_\preceq^{\textup{res}}(g)\}
    \]
    to be the unit ball of $v_\preceq^{\textup{res}}$. 
\end{defin}
\begin{defin}
    Let $\preceq \in \ZR(\widetilde\Gamma_K, \Lambda)$ be a valuated preorder. Given a refinement $\preceq'\subseteq\preceq$, via the isomorphism of Lemma \ref{lem:iso-terms-residue}, restriction to $H_\preceq$ defines a valuated preorder on $\mathcal T(\widetilde\Gamma_{K_\preceq}[\Lambda_\preceq])^\times$. We denote this residual valuated preorder by $\preceq'_{\textup{res}}$ and its associated prime congruence by $\mathcal C^\textup{res}_{\preceq'}$. The prime congruence $\mathcal C_{\preceq'}^\textup{res}$
    is the pullback of $\mathcal C_{\preceq'}$ along
    the semiring embedding
    \[
        \widetilde\Gamma_{K_\preceq}[\Lambda_\preceq]
        \hookrightarrow
        \widetilde\Gamma_K[\Lambda]
    \]
    induced by the inverse of the group isomorphism
    of Lemma \ref{lem:iso-terms-residue}. 

    Set $\kappa_{\preceq'_{\textup{res}}} := \widetilde\Gamma_{K_\preceq}[\Lambda_\preceq]/\mathcal C^\textup{res}_{\preceq'}$ and let $\pi^\textup{res}_{\preceq'} \co \widetilde\Gamma_{K_\preceq}[\Lambda_\preceq] \twoheadrightarrow \kappa_{\preceq'_{\textup{res}}}$ be the quotient map. Denote again as $\pi^\textup{res}_{\preceq'}$ its extension to $S_\preceq$.
    Finally, let us denote as $\mathcal R^\textup{res}_{\preceq'} \subseteq K_\preceq(\Lambda_\preceq)$ the valuation ring of the valuation $w_{\preceq'} := \pi^\textup{res}_{\preceq'} \circ v_\preceq^\textup{res}$.
\end{defin}
\begin{oss}
        Notice that every residual valuated preorder $\sqsubseteq$ arises uniquely in the way described above. Indeed, $\sqsubseteq$ extends to a refinement of $\preceq$ by retaining the strict comparisons of $\preceq$ and comparing tied terms via their comparison in $H_\preceq$. 
\end{oss}
    
\begin{prop}\label{prop:residue-iso-unit-ball}
    Let $\preceq \in \ZR(\widetilde\Gamma_K, \Lambda)$ be a valuated preorder. The isomorphism of Proposition \ref{prop:residue-iso} induces an isomorphism 
    \[
        A_\Lambda^\circ/\mathfrak{p}_\preceq \simeq A_\preceq^\circ
    \]
\end{prop}
\begin{proof}
    Let us denote simply as $\mathfrak p$ the prime ideal $\mathfrak p _\preceq$ and for any prime ideal $\mathfrak q \supseteq \mathfrak p$ let us denote as $\preceq'$ the corresponding valuated preorder refining $\preceq$. Since $A_\Lambda^\circ/\mathfrak{p}$ is a domain, 
    \begin{equation}\label{eq:local-quotient}
        A_\Lambda^\circ/\mathfrak{p}  =\bigcap_{\mathfrak q \supseteq \mathfrak p} (A_\Lambda^\circ/\mathfrak{p})_{\mathfrak q/\mathfrak p} = 
        \bigcap_{\mathfrak q \supseteq \mathfrak p} \frac{(A_\Lambda^\circ)_\mathfrak{q}}{\mathfrak p(A_\Lambda^\circ)_\mathfrak{q}}.
    \end{equation}
    From Theorem \ref{theorem:correspondence-ideals-orders} it follows that $(A_\Lambda^\circ)_\mathfrak{q} = \mathcal R_{\preceq '}$. We claim that $\mathfrak p \mathcal R_{\preceq '} = \mathfrak m _\preceq$. As $\preceq'$ refines $\preceq$, $v_\preceq(h) >0$ implies $v_{\preceq'}(h) >0$ and $v_{\preceq'}(h) \ge 0$ implies $v_\preceq(h) \ge 0$ for any $h \in K(\Lambda)$. Thus 
    \[
        \mathfrak m _\preceq \subseteq \mathfrak m _{\preceq'}  \subseteq \mathcal R_{\preceq'} \subseteq \mathcal R_{\preceq} .
    \]
    From Theorem \ref{theorem:correspondence-ideals-orders} we obtain:
    \[
        \mathfrak {p}(A_\Lambda^\circ)_\mathfrak{q} = \mathfrak {p} \mathcal R_{\preceq '}  = \mathfrak {p}(A_\Lambda^\circ)_\mathfrak{p} \cap \mathcal R_{\preceq '} = \mathfrak m_\preceq \cap \mathcal R_{\preceq '} = \mathfrak m_\preceq.
    \]
    Thus equation \ref{eq:local-quotient} becomes
    \begin{equation}\label{eq:localization-is-valuation-ring2}
        A_\Lambda^\circ/\mathfrak{p} = \bigcap_{\preceq' \subseteq \preceq} \mathcal R_{\preceq '} /\mathfrak m_\preceq.
    \end{equation}

    Similarly to Corollary \ref{cor:unit-ball-intersection-val-rings}, we have that 
    \begin{equation}\label{eq:refinement-intersection}
         A_\preceq^\circ = \bigcap_{\sqsubseteq \in \ZR(\widetilde\Gamma_{K_\preceq}, \Lambda_\preceq)} \mathcal R_{\sqsubseteq} = \bigcap_{\preceq' \subseteq \preceq} \mathcal R^\textup{res}_{\preceq'}
    \end{equation}
    
    To conclude, we want to prove that the  isomorphism $\Phi_\preceq$ of Proposition \ref{prop:residue-iso} maps $\mathcal R^\textup{res}_{\preceq'}$ to $\mathcal R_{\preceq '} /\mathfrak m_\preceq$. Let $f,g \in K_\preceq[\Lambda_\preceq]$ nonzero and $\tilde f, \tilde g \in \mathcal R_\preceq$ as in the proof of Proposition \ref{prop:residue-iso}. By definition, 
    \[
        \Phi_\preceq(f/g) = \overline{\tilde f / \tilde g} \in \mathcal R_\preceq / \mathfrak m _\preceq.
    \]
    Identify $(\kappa_{\preceq'_{\textup{res}}})^\times$ with the kernel of the natural map $\kappa_{\preceq'}^\times\to\kappa_\preceq^\times$. By construction of $\mathcal C^\textup{res}_{\preceq'}$ and because both $w_{\preceq'}$ and  $v_{\preceq'}$ are monomial, we have
    \[
        w_{\preceq'}(f) = v_{\preceq'}(\tilde f) \quad \quad \quad w_{\preceq'}(g) = v_{\preceq'}(\tilde g).
    \] 
    It follows that 
    \begin{align*}
        f/g \in \mathcal R^\textup{res}_{\preceq'} & \iff w_{\preceq'}(f) \ge w_{\preceq'}(g) \\
        & \iff v_{\preceq'}(\tilde f)  \ge v_{\preceq'}(\tilde g) & \\
        & \iff \tilde f / \tilde g \in \mathcal R_{\preceq'} \\
        & \iff \Phi_\preceq (f / g ) \in \mathcal R_{\preceq'} /\mathfrak m _\preceq
    \end{align*}
    where the last equivalence holds since $\mathfrak m _\preceq \subseteq \mathcal R_{\preceq'}$. The statement follows from equations \ref{eq:localization-is-valuation-ring2} and \ref{eq:refinement-intersection}.
\end{proof}
\begin{cor}\label{cor:dimension-quotient-by-prime}
    Let $\preceq\in\ZR(\widetilde\Gamma_K,\Lambda)$. Then
    \[
        \textup{dim}(A_\Lambda^\circ/\mathfrak p_\preceq)
        =m-d_\preceq+\textup{dim}(\mathcal R_{K_\preceq}).
    \]
    In particular, for nontrivially valued $K$ 
     \[
        \textup{dim}(A_\Lambda^\circ/\mathfrak p_\preceq)
        =
        \begin{cases}
            m-d_\preceq & \text{if } K_\preceq=\kappa,\\
            m+1-d_\preceq & \text{if } K_\preceq=K.
        \end{cases}
    \]
\end{cor}
\begin{proof}
    Consider the following sequence of groups
    \[
        0\longrightarrow\Lambda_\preceq
        \longrightarrow\Lambda
        \overset{\psi}{\longrightarrow}
        \kappa_\preceq^\times/\lambda_\preceq(\Gamma_K)
        \longrightarrow 0,
    \]
    where $\psi(u)$ is defined as the class of $\pi_\preceq(0t^u)$
    in $\kappa_\preceq^\times/\lambda_\preceq(\Gamma_K)$. The map
    $\psi$ is surjective because $\lambda_\preceq$ is surjective,
    and by definition of $\Lambda_\preceq$,
    \begin{align*}
        u\in\ker\psi
        &\iff \exists a\in\Gamma_K:\ \pi_\preceq(at^u)=0\\
        &\iff u\in\Lambda_\preceq.
    \end{align*}
    Thus the sequence is exact. Tensoring with $\Q$ gives
    $m=\textup{rk}_\Z(\Lambda_\preceq)+d_\preceq$.

    By Proposition \ref{prop:residue-iso-unit-ball} we know that
    $A_\Lambda^\circ/\mathfrak p_\preceq\simeq A_\preceq^\circ$.
    Finally, applying part (1) of Proposition \ref{prop:commutative-algebra}
    with the valued field $K_\preceq$ and the lattice $\Lambda_\preceq$ gives
    \[
        \textup{dim}(A_\preceq^\circ)
        =\textup{rk}_\Z(\Lambda_\preceq)+\textup{dim}(\mathcal R_{K_\preceq})
        =m-d_\preceq+\textup{dim}(\mathcal R_{K_\preceq}).
    \]
\end{proof}
\section{Congruences on \texorpdfstring{$\widetilde \Gamma_K[\Lambda]$}{Lg} and overrings of \texorpdfstring{$A_\Lambda^\circ$}{Lg}} \label{sec:5}
In this section we associate to every proper congruence
$E$ on $\widetilde\Gamma_K[\Lambda]$ a B\'ezout valuation
on $K(\Lambda)$ and study its unit ball $A_E^\circ$,
which is an overring of $A_\Lambda^\circ$. We prove a correspondence between radical congruences of $\widetilde\Gamma_K[\Lambda]$ and overrings of $A_\Lambda^\circ$.

We assume all along that all congruences we consider are proper. For every congruence $E$ on $\widetilde \Gamma_K[\Lambda]$, let us denote as $E^\times$ the subset $E \setminus \{(\infty, \infty)\}$ of $E$.
\begin{defin}
    Let $E$ be a proper congruence on $\widetilde\Gamma_K[\Lambda]$.
    By Lemma \ref{lem:radical-cancel}, we can consider the fraction semifield
    \[
        S_E:=\textup{Frac}
        (\widetilde\Gamma_K[\Lambda]/\sqrt E).
    \]
    Since $\sqrt\Delta\subseteq\sqrt E$ and both congruences have trivial ideal kernel, the natural quotient map
    \[
        \pi_E \co \widetilde\Gamma_K[\Lambda]/\sqrt\Delta
        \twoheadrightarrow
        \widetilde\Gamma_K[\Lambda]/\sqrt E
    \]
    extends to a surjective homomorphism $S_\Lambda\twoheadrightarrow S_E$ that we denote again by $\pi_E$. Finally, we let $v_E$ be the surjective valuation
    \[
        K(\Lambda)\stackrel{v}{\longrightarrow}
        S_\Lambda\stackrel{\pi_E}{\twoheadrightarrow}S_E,
    \]
    and denote by $A_E^\circ$ its unit ball and by $S_E^\circ$ the unit ball of $S_E$.
\end{defin}
\begin{oss}
     Notice that as $\pi_E$ is a homomorphism of semirings the inclusion $A_\Lambda^\circ \subseteq A_E^\circ$ holds. When $E=\Delta$ we have $A_\Lambda^\circ=A_E^\circ$.
\end{oss}

\begin{lem}\label{lem:valuation-congruence-is-bezout}
    The valuation $v_E$ is a surjective Bézout valuation and the following homeomorphism holds
    \[
        \Spec(A_E^\circ) \simeq \Spec_k(S_{E}^\circ).
    \]
\end{lem}
\begin{proof}
    As $v$ is a surjective Bézout valuation, for every $f,g \in K(\Lambda)$ there exist $x,y \in A_\Lambda^\circ$ such that $v(xf+yg) = v(f) + v(g)$. Since $A_\Lambda^\circ \subseteq A_E^\circ$, we have
    \begin{align*}
        v_E(xf+yg) & = \pi_E(v(xf+yg)) = \pi_E(v(f)+v(g)) \\
        & =\pi_E(v(f))+\pi_E(v(g)) = v_E(f) + v_E(g).
    \end{align*}
    Thus $v_E$ is Bézout. It follows from \cite[Theorem 2.12]{BFGN} that there is a bijection between $\Spec(A_E^\circ)$ and $\Spec_k(S_{E}^\circ)$. To conclude, the proof of the homeomorphism is similar to the proof of Proposition \ref{prop:correspondence-is-homeo}.
\end{proof}
\begin{prop}\label{prop:simultaneous-valuation}
    Let $E$ be a proper congruence on $\widetilde\Gamma_K[\Lambda]$.
    There is an injective homomorphism of semirings
    \[
        \iota_E\co S_E \hookrightarrow
        \prod_{\mathcal C\supseteq E}\kappa_\mathcal C.
    \]
    Furthermore, for every $h\in K(\Lambda)$ we have $\iota_E(v_E(h))= (v_{\preceq_\mathcal C}(h))_{\mathcal C\supseteq E}$.
    In particular,
    \[
        A_E^\circ =
        \bigcap_{\mathcal C\supseteq E}
        \mathcal R_{\preceq_\mathcal C}.
    \]
\end{prop}
\begin{proof}
    By definition of $\sqrt E$, the natural map
    \[
        \widetilde\Gamma_K[\Lambda]/\sqrt E
        \longrightarrow
        \prod_{\mathcal C\supseteq E}\kappa_\mathcal C
    \]
    is injective. Since every prime congruence has trivial ideal kernel by Remark \ref{oss:ideal-kernel}, every nonzero element of $\widetilde\Gamma_K[\Lambda]/\sqrt E$ maps to an invertible element of the product. Thus the map extends to an injective homomorphism
    \[
        \iota_E\co S_E\hookrightarrow
        \prod_{\mathcal C\supseteq E}\kappa_\mathcal C.
    \]
    By construction, the composition $\iota_E\circ v_E$ coincides with the map $(v_{\preceq_\mathcal C})_{\mathcal C\supseteq E}$.

    Since $f \le g$ in $S_E$ if and only if $\iota_E(f) \le \iota_E(g)$, we have
    \begin{align*}
        h\in A_E^\circ
        &\iff v_E(h)\geq 1_{S_E}\\
        &\iff v_{\preceq_\mathcal C}(h)
        \geq 1_{\kappa_\mathcal C}
        \quad\textup{for all }\mathcal C\supseteq E\\
        &\iff h\in
        \bigcap_{\mathcal C\supseteq E}
        \mathcal R_{\preceq_\mathcal C}.
    \end{align*}
\end{proof}
\begin{oss}
    The proposition above allows us to interpret $v_E$ as a simultaneous valuation with respect to the family of monomial valuations associated to the prime congruences containing $E$. In particular, when $E$ is prime, $v_E$ coincides with the monomial valuation $v_{\preceq_E}$ and $A_E^\circ=\mathcal R_{\preceq_E}$.
\end{oss}
\begin{defin}
Given two nonzero polynomials $f,g\in\widetilde\Gamma_K[\Lambda]$, denote by $\bar f,\bar g$ their images in $S_\Lambda$ and consider the element
\[
    \theta_{f,g}:=\frac{\bar f\bar g}{(\bar f+\bar g)^2}
    \in S_\Lambda^\circ.
\]
By surjectivity of $v$, we can choose a lift of $\theta_{f,g}$ to $A_\Lambda^\circ$, that we denote $\Theta_{f,g}$.

Given a proper congruence $E$ on $\widetilde\Gamma_K[\Lambda]$, we denote by $T_E$ the multiplicative subset of $A_\Lambda^\circ$ generated by the elements $\Theta_{f,g}$ for all pairs $(f,g)\in E^\times$.
\end{defin}
\begin{prop}\label{prop:general-localization}
    Let $E$ be a proper congruence on
    $\widetilde\Gamma_K[\Lambda]$. Then
    \[
        A_E^\circ=T_E^{-1}A_\Lambda^\circ.
    \]
\end{prop}
\begin{proof}
    Given a valuated preorder $\preceq$ and a pair $(f,g) \in E^\times$, we have
    \[
        v_\preceq(\Theta_{f,g})
        =\frac{\pi_\preceq(f)\pi_\preceq(g)}
        {(\pi_\preceq(f) +\pi_\preceq(g))^2}.
    \]
    It follows that
    \begin{align*}
        \Theta_{f,g}\notin\mathfrak p_\preceq
        &\iff v_\preceq(\Theta_{f,g})
        =1_{\kappa_\preceq}\\
        &\iff \pi_\preceq(f)=\pi_\preceq(g)\\
        &\iff (f,g)\in\mathcal C_\preceq.
    \end{align*}
    Consequently,
    \[
        T_E\cap\mathfrak p_\preceq=\emptyset
        \iff E\subseteq\mathcal C_\preceq.
    \]
    From Theorem
    \ref{theorem:correspondence-ideals-orders}
    and Proposition \ref{prop:simultaneous-valuation},
    it follows that
    \[
        T_E^{-1}A_\Lambda^\circ =\bigcap_{\substack{\mathfrak p\in\Spec(A_\Lambda^\circ) \\ \mathfrak p\cap T_E=\emptyset}}(A_\Lambda^\circ)_\mathfrak p=\bigcap_{\mathcal C_\preceq\supseteq E}
            \mathcal R_\preceq
        =A_E^\circ.
    \]
\end{proof}
\begin{cor}\label{prop:homeomorphism-after-congruence}
    Let $E$ be a proper congruence on
    $\widetilde\Gamma_K[\Lambda]$. The contraction
    map induces a homeomorphism between
    $\Spec(A_E^\circ)$ and the subset
    \[
        U_E:=\{\mathfrak p\in\Spec(A_\Lambda^\circ)
        \mid E\subseteq\mathcal C_\mathfrak p\}
    \]
    endowed with the subspace topology.
    Furthermore,
    \[
        U_E=\bigcap_{(f,g)\in E^\times}\mathcal D(\Theta_{f,g}).
    \]
\end{cor}
\begin{oss}
    Notice that different choices of a lift
    $\Theta_{f,g}$ of $\theta_{f,g}$ differ by
    multiplication by a unit of $A_\Lambda^\circ$.
    Hence the localization at $T_E$ does not
    depend on these choices.
\end{oss}

\begin{defin}
    Let $\Spec^{1}_{\mathfrak c}(\widetilde\Gamma_K[\Lambda])$ denote the subset of $\Spec_{\mathfrak c}(\widetilde\Gamma_K[\Lambda])$ defined as 
    \[
        \Spec^{1}_{\mathfrak c}(\widetilde\Gamma_K[\Lambda]) := \{\mathcal C \in \Spec_\mathfrak{c}(\widetilde\Gamma_K[\Lambda]) \mid k_{\mathcal C}=1\}
    \]
\end{defin}
\begin{defin}[{\cite[Definition 3.1]{geometricbend}}] 
    A congruence $E$ on $\widetilde\Gamma_K[\Lambda]$ has a \emph{finite tropical basis} if there exists a finite set $\{(f_i, g_i) \in E^\times \mid i \in [r]\}$ such that 
    \[
        \{\mathcal C \in \Spec^{1}_{\mathfrak c}(\widetilde\Gamma_K[\Lambda]) \mid  E \subseteq  \mathcal C\} = 
        \bigcap_{i=1}^r\{\mathcal C \in \Spec^{1}_{\mathfrak c}(\widetilde\Gamma_K[\Lambda]) \mid (f_i,g_i) \in \mathcal C\}.
    \]
\end{defin}
\begin{oss}[{\cite[Example 3.2]{geometricbend}}]
    Let $E=\textup{Bend}(I)$ be the bend congruence of a tropical ideal $I \subseteq \widetilde\Gamma_K[\Lambda]$, then $E$ has a finite tropical basis (see \cite[Definition 1.1]{tropicalideals} for the definition of tropical ideals).
\end{oss}
\begin{teorema}[{\cite[Corollary 4.2]{geometricbend}}] \label{th:finite-basis-radical}
    Let $E$ be a congruence on $\widetilde\Gamma_K[\Lambda]$ with a finite tropical basis $\mathcal B$. Denote as $B$ the finitely generated congruence $\langle \mathcal B \rangle$, then \[
        \sqrt{E}= \sqrt{B}.
    \] 
\end{teorema}
\begin{oss}
    In particular Theorem \ref{th:finite-basis-radical} applies when $E = \textup{Bend}(I)$ for  a tropical ideal $I$. 
\end{oss}
\begin{prop}\label{prop:principal-localization}
    Let $E$ be a proper congruence on
    $\widetilde\Gamma_K[\Lambda]$.
    The following conditions are equivalent:
    \begin{enumerate}
        \item $E$ admits a finite tropical basis;
        \item $A_E^\circ$ is a principal localization
        of $A_\Lambda^\circ$;
        \item $U_E$ is a Zariski open subset of
        $\Spec(A_\Lambda^\circ)$.
    \end{enumerate}
    Moreover, if $\mathcal B=\{(f_i,g_i)\mid i\in[r]\}$
    is a finite tropical basis for $E$, setting
    $\Theta_\mathcal B :=
        \prod_{i\in[r]}\Theta_{f_i,g_i}$,
    we have
    \[
        U_E=\mathcal D(\Theta_\mathcal B)
        \quad \quad \quad A_E^\circ=A_\Lambda^\circ
        [\Theta_\mathcal B^{-1}].
    \]
\end{prop}
\begin{proof}
    Suppose that (1) holds and let $\mathcal B$
    be a finite tropical basis for $E$.
    By Theorem \ref{th:finite-basis-radical}
    and Corollary \ref{prop:homeomorphism-after-congruence},
    we have
    \[
        U_E
        =\bigcap_{i\in[r]}\mathcal D(\Theta_{f_i,g_i})
        =\mathcal D(\Theta_\mathcal B).
    \]
    Since both $A_E^\circ$ and
    $A_\Lambda^\circ[\Theta_\mathcal B^{-1}]$
    are localizations of $A_\Lambda^\circ$
    corresponding to the same subset of its
    spectrum, they coincide. Thus (2) holds.

    Suppose now that (2) holds, i.e.\
    $A_E^\circ=A_\Lambda^\circ[\Theta^{-1}]$
    for some nonzero $\Theta\in A_\Lambda^\circ$.
    Since $A_E^\circ=T_E^{-1}A_\Lambda^\circ$,
    we can write $\Theta^{-1}=a/t$ for some
    $a\in A_\Lambda^\circ$ and $t\in T_E$.
    By definition of $T_E$, there exist finitely
    many pairs $(f_i,g_i)\in E^\times$ such that
    \[
        t=\prod_{i\in[r]}\Theta_{f_i,g_i}.
    \]
    Since $t=a\Theta$, we have
    \[
        U_E\subseteq\mathcal D(t)
        \subseteq\mathcal D(\Theta)=U_E.
    \]
    It follows that
    \[
        U_E=\mathcal D(t)
        =\bigcap_{i\in[r]}\mathcal D(\Theta_{f_i,g_i}),
    \]
    so $\{(f_i,g_i)\mid i\in[r]\}$ is a finite
    tropical basis for $E$.

    Finally, (2) clearly implies (3).
    Conversely, if $U_E$ is open, it is also
    quasi-compact, being homeomorphic to
    $\Spec(A_E^\circ)$.
    Since $A_\Lambda^\circ$ is a B\'ezout domain,
    every quasi-compact open subset of its spectrum
    is principal. Thus $U_E=\mathcal D(\Theta)$
    for some $\Theta\in A_\Lambda^\circ$, and
    $A_E^\circ=A_\Lambda^\circ[\Theta^{-1}]$.
\end{proof}
\begin{oss}
    Given two finite tropical bases $\mathcal B$
    and $\mathcal B'$ for $E$, the equality
    \[
        \mathcal D(\Theta_\mathcal B)
        =U_E
        =\mathcal D(\Theta_{\mathcal B'})
    \]
    implies $\sqrt{(\Theta_\mathcal B)} =\sqrt{(\Theta_{\mathcal B'})}$, thus the localizations coincide.
\end{oss}
The following corollary is a direct consequence of Corollary \ref{prop:homeomorphism-after-congruence} and Proposition \ref{prop:general-localization}.
\begin{cor}\label{cor:localization-quotient}
    Let $E$ be a proper congruence on
    $\widetilde\Gamma_K[\Lambda]$ and let
    $\mathfrak p\in U_E$.
    Denote by $\overline T_E$ the image of $T_E$
    in $A_\Lambda^\circ/\mathfrak p$ and set
    $\mathfrak q:=\mathfrak p A_E^\circ$.
    Then
    \[
        A_E^\circ/\mathfrak q
        \simeq
        \overline T_E^{-1}
        (A_\Lambda^\circ/\mathfrak p).
    \]
    Moreover, under the identification of
    Corollary \ref{prop:homeomorphism-after-congruence},
    we have $\Spec(A_E^\circ/\mathfrak q)
        \simeq U_E\cap V(\mathfrak p)$.
\end{cor}
\begin{teorema}\label{th:congruences-overrings}
    The assignment $E\mapsto A_E^\circ$ induces
    an inclusion-preserving bijection between
    proper radical congruences on
    $\widetilde\Gamma_K[\Lambda]$ and overrings
    of $A_\Lambda^\circ$ in $K(\Lambda)$.
\end{teorema}
\begin{proof}
    It is clear that if $E\subseteq D$ are proper congruences, then
    $A_E^\circ\subseteq A_D^\circ$. Given two nonzero polynomials $f,g\in\widetilde\Gamma_K[\Lambda]$, choose
    $h\in K(\Lambda)$ such that $v(h)=f/g$. We have
    \begin{align*}
        (f,g)\in\sqrt E
        &\iff v_E(h)=1_{S_E}\\
        &\iff h\in (A_E^\circ)^\times.
    \end{align*}
    Consequently, if
    $A_E^\circ\subseteq A_D^\circ$, then
    $\sqrt E\subseteq\sqrt D$.
    In particular, the assignment is injective
    on radical congruences.

    To prove surjectivity, let $A_\Lambda^\circ \subseteq B \subseteq K(\Lambda)$ be a ring. Since $A_\Lambda^\circ$ is a B\'ezout domain, there exists a multiplicative subset $T$ of $A_\Lambda^\circ$
    such that $B=T^{-1}A_\Lambda^\circ$. For every $h\in T$, choose nonzero polynomials $f_h,g_h\in\widetilde\Gamma_K[\Lambda]$ such that
    $v(h)=f_h/g_h$.
    Let $E$ be the congruence generated by the pairs
    $(f_h,g_h)$ for $h\in T$.
    Notice that $E$ is proper, since it is contained
    in $\mathcal C_\textup{max}$.

    Given a valuated preorder $\preceq$, we have
    \begin{align*}
        E\subseteq\mathcal C_\preceq
        &\iff v_\preceq(h)=1_{\kappa_\preceq}
            \quad\textup{for all }h\in T\\
        &\iff T\cap\mathfrak p_\preceq=\emptyset.
    \end{align*}
    By Proposition \ref{prop:simultaneous-valuation},
    it follows that
    \[
        A_E^\circ
        =\bigcap_{\mathfrak p_\preceq\cap T=\emptyset}
        \mathcal R_\preceq
        =T^{-1}A_\Lambda^\circ=B.
    \]
    Replacing $E$ by $\sqrt E$ concludes the proof.
\end{proof}
\section{Initials of congruences and the associated residue unit ball} \label{sec:6}

In this section we introduce a notion of initial for tropical polynomials and for proper congruences on $\widetilde\Gamma_K[\Lambda]$, inspired by the initial of an ideal over a nontrivially valued field.
We then investigate the associated residual unit balls, showing that taking initials of congruences corresponds to taking quotients by prime ideals of the associated Bézout domains. We conclude with an arithmetic enrichment of the usual correspondence between the star of a tropical variety and the tropical variety of the initial.

\begin{defin}\label{def:initial-of-poly}
    Let $f = \sum_u a_u t^u \in \widetilde\Gamma_K[\Lambda]$ be a nonzero polynomial, and $\preceq \in \ZR(\widetilde\Gamma_K, \Lambda)$ be a valuated preorder. Let $\tau:=bt^v \in \mathcal{T}(\widetilde\Gamma_K[\Lambda])^\times$ be a term such that $\pi_\preceq(\tau) = \pi_\preceq(f)$. The initial of $f$ with respect to $\preceq$ and $\tau$ is 
    \[
        \textup{in}_{\preceq,\tau}(f) :=  \sum_{\substack{u\in\Supp(f)\\ \pi_\preceq(a_ut^u)=\pi_\preceq(f)}}\sigma_\preceq(a_u-b)t^{u-v} \in \widetilde\Gamma_{K_\preceq}[\Lambda_\preceq].
    \]
    When $f=\infty$ we set $\textup{in}_{\preceq,\tau}(f) = \infty$ regardless of the choice of $\tau$.
\end{defin}
\begin{oss}\label{oss:diff-choice-mult-invertible}
    Notice that choosing another term $\tau':=b't^{v'} \in \mathcal{T}(\widetilde\Gamma_K[\Lambda])^\times$ such that $\pi_\preceq ( b't^{v'} ) = \pi_\preceq(f)$, the following equality holds
    \[
        \textup{in}_{\preceq,\tau}(f) = \sigma_\preceq(b'-b)t^{v'-v}\textup{in}_{\preceq,\tau'}(f).
    \]
    Thus a different choice of term changes the initial of $f$ by an invertible element in $\widetilde\Gamma_{K_\preceq}[\Lambda_\preceq]$, as $\pi_\preceq(b t^v) = \pi_\preceq(b't^{v'})$.
\end{oss}
\begin{defin}
    Let $E$ be a congruence on $\widetilde\Gamma_K[\Lambda]$ and $\preceq \in \ZR(\widetilde\Gamma_K, \Lambda)$ be a valuated preorder such that $E \subseteq \mathcal C_\preceq$. For every nonzero pair $(f,g) \in E$ choose a term $\tau \in \mathcal{T}(\widetilde\Gamma_K[\Lambda])^\times$ such that $\pi_\preceq(f) = \pi_\preceq(\tau) = \pi_\preceq(g)$. 
    
    The initial congruence of $E$ with respect to $\preceq$ is the congruence $\textup{in}_{\preceq}(E)$ on $\widetilde\Gamma_{K_\preceq}[\Lambda_\preceq]$ generated by the set
    \[
        \{(\textup{in}_{\preceq,\tau}(f),\textup{in}_{\preceq,\tau}(g)) \mid (f,g) \in E^\times\}.
    \]
\end{defin}
    Notice that while the initial of each pair depends on the choice of the term $\tau$, the congruence does not, thanks to Remark \ref{oss:diff-choice-mult-invertible}. Moreover, $\textup{in}_\preceq(E)$ is proper, since the initial of every nonzero polynomial is nonzero. Hence all generating pairs belong to $\mathcal C_\textup{max}$.
\begin{oss}
     The definition of initial introduced above adapts and generalizes \cite[Definition 3.1] {maccycles} to higher rank prime congruences and to the tropical polynomial semiring, and is similar to the notion of initial with respect to a prime congruence introduced in \cite[page 19]{geometricbend}. The latter, though, is defined only for single polynomials and produces an element of the same polynomial semiring.
\end{oss}
\begin{prop}\label{prop:E-in-C-then-inE-in-resC}
    Let $E$ be a congruence on $\widetilde\Gamma_K[\Lambda]$ and $\preceq \in \ZR(\widetilde\Gamma_K, \Lambda)$ be a valuated preorder such that $E \subseteq \mathcal C_\preceq$. Let $\preceq'\subseteq \preceq$ be a refinement of $\preceq$, then 
    \[
        E \subseteq \mathcal{C}_{\preceq'} \iff \textup{in}_\preceq(E) \subseteq \mathcal{C}_{\preceq'}^\textup{res}.
    \]
\end{prop}
\begin{proof}
    Consider a pair $(f,g) \in E^\times$, write $f=\sum_u a_u t^u$ and $g=\sum_v b_vt^v$ and choose $\tau :=ct^w \in \mathcal T(\widetilde\Gamma_K[\Lambda])^\times$ as in Definition \ref{def:initial-of-poly}. As $\preceq'$ refines $\preceq$, the following inclusion holds
    \[
        U_{f,\preceq}:=\{u \in \Supp(f) \mid \pi_\preceq(a_ut^u) = \pi_\preceq(f)\} \supseteq \{u \in \Supp(f) \mid \pi_{\preceq'}(a_ut^u) = \pi_{\preceq'}(f)\}.
    \]  
    Therefore
    \begin{align*}
        \pi_{\preceq'}(f/\tau) &= \min_{\Supp(f)}\{\pi_{\preceq'}((a_u-c)t^{u-w})\} \\
        & = \min_{U_{f,\preceq}}\{\pi_{\preceq'}((a_u-c)t^{u-w})\}
    \end{align*}
    and for every $u \in U_{f,\preceq}$ the term $(a_u-c)t^{u-w}$ belongs to $H_\preceq$. Via the isomorphism of Lemma \ref{lem:iso-terms-residue}, by definition of $\mathcal{C}_{\preceq'}^\textup{res}$, and identifying $(\kappa_{\preceq'_{\textup{res}}})^\times$ with its corresponding ordered subgroup of $\kappa_{\preceq'}^\times$ we have: 
    \begin{align*}
       \pi_{\preceq'}(f/\tau) & = \min_{U_{f,\preceq}}\{\pi_{\preceq'}^\textup{res}(\sigma_\preceq(a_u-c)t^{u-w})\} \\
       & =\pi_{\preceq'}^\textup{res}\left ( \sum_{U_{f,\preceq}}\sigma_\preceq(a_u-c)t^{u-w} \right ) \\
       & = \pi_{\preceq'}^\textup{res}(\textup{in}_{\preceq,\tau}(f)).
    \end{align*}
    With an analogous argument we obtain the same equality for $g$. It follows that 
    \begin{align*}
        (f,g) \in \mathcal{C}_{\preceq'}  & \iff \pi_{\preceq'}(f) = \pi_{\preceq'}(g) \\ 
        &\iff \pi_{\preceq'}(f/\tau) = \pi_{\preceq'}(g/\tau) \\ 
        &\iff 
        \pi_{\preceq'}^\textup{res}(\textup{in}_{\preceq,\tau}(f)) = \pi_{\preceq'}^\textup{res}(\textup{in}_{\preceq,\tau}(g))
        \iff (\textup{in}_{\preceq,\tau}(f), \textup{in}_{\preceq,\tau}(g)) \in \mathcal{C}_{\preceq'}^\textup{res}.
    \end{align*}
    Since the equivalence above holds for every  pair $(f,g)\in E^\times$, the statement follows from the definition of $\textup{in}_\preceq(E)$.
\end{proof}
\begin{cor}\label{cor:initial-radical}
    Let $E$ be a congruence on $\widetilde\Gamma_K[\Lambda]$ and let $\preceq$ be a valuated preorder such that
    $E\subseteq\mathcal C_\preceq$. Then
    \[
        \sqrt{\textup{in}_\preceq(E)}
        =\sqrt{\textup{in}_\preceq(\sqrt E)}.
    \]
\end{cor}
\begin{proof}
    Since $E$ and $\sqrt E$ are contained in exactly
    the same prime congruences, by Proposition
    \ref{prop:E-in-C-then-inE-in-resC} and the
    correspondence between residual valuated
    preorders and refinements of $\preceq$,
    the congruences $\textup{in}_\preceq(E)$ and
    $\textup{in}_\preceq(\sqrt E)$ are also contained
    in exactly the same prime congruences.
    Their radicals therefore coincide.
\end{proof}

\begin{cor}\label{cor:finite-basis-implies-initial-finite-basis}
    Let $E$ be a congruence on $\widetilde\Gamma_K[\Lambda]$ with a finite tropical basis $\mathcal B = \{(f_i,g_i)\mid i \in [r]\}$ and $\preceq \in \ZR(\widetilde\Gamma_K, \Lambda)$ be a valuated preorder such that $E \subseteq \mathcal C_\preceq$. For any choice of terms $\tau_1,\dots,\tau_r\in\mathcal T(\widetilde\Gamma_K[\Lambda])^\times$ such that $\pi_\preceq(f_i) = \pi_\preceq(\tau_i) = \pi_\preceq(g_i)$ for every $i \in [r]$, the set 
    \[
        \textup{in}_\preceq(\mathcal B) = \{(\textup{in}_{\preceq,\tau_i}(f_i),\textup{in}_{\preceq,\tau_i}(g_i)) \mid i \in [r] \}
    \]
    is a finite tropical basis for $\textup{in}_\preceq(E)$. 
\end{cor}
\begin{proof}
    By Proposition \ref{prop:E-in-C-then-inE-in-resC} and Theorem \ref{th:finite-basis-radical}, for every $\preceq'\subseteq\preceq$ we have 
    \[
        \textup{in}_\preceq(E) \subseteq \mathcal{C}_{\preceq'}^\textup{res}  \iff
         E \subseteq \mathcal C_{\preceq'} \iff \mathcal B \subseteq \mathcal C_{\preceq'} \iff \textup{in}_{\preceq}(\mathcal B ) \subseteq \mathcal{C}_{\preceq'}^\textup{res}   
    \]
    for any choice of terms $\tau_1, \dots , \tau_r$ as in the statement. Since every prime congruence on $\widetilde\Gamma_{K_\preceq}[\Lambda_\preceq]$ is of the form $\mathcal C_{\preceq'}^\textup{res}$ for a valuated preorder $\preceq' \subseteq \preceq$, the set $\textup{in}_{\preceq}(\mathcal B ) $ is a finite tropical basis for $\textup{in}_\preceq(E) $.
\end{proof}
    We introduce now the analogous construction to that of $A_E^\circ$ in this residual setting and prove that taking the quotient of $A_E^\circ$ by a prime ideal $\mathfrak p$ recovers the residue unit ball at the initial of $E$ with respect to $\preceq_\mathfrak{p}$.
    
\begin{defin}\label{def:residue-unit-ball-congruence}
    Let $E$ be a congruence on $\widetilde\Gamma_K[\Lambda]$ and let $\preceq\in\ZR(\widetilde\Gamma_K,\Lambda)$
    be such that $E\subseteq\mathcal C_\preceq$.
    By Lemma \ref{lem:radical-cancel} we can consider
    the fraction semifield
    \[
        S_{\preceq,\textup{in}_\preceq(E)}
        :=\textup{Frac}
        \left(
        \widetilde\Gamma_{K_\preceq}[\Lambda_\preceq]
        /\sqrt{\textup{in}_\preceq(E)}
        \right).
    \]
    Denote by $\pi_{\textup{in}_\preceq(E)}$
    the induced homomorphism
    $S_\preceq\twoheadrightarrow
    S_{\preceq,\textup{in}_\preceq(E)}$
    and let
    \[
        v_{\preceq,\textup{in}_\preceq(E)}^\textup{res}
        :=\pi_{\textup{in}_\preceq(E)}
        \circ v_\preceq^\textup{res}.
    \]
    Finally, denote by $A_{\preceq,\textup{in}_\preceq(E)}^\circ
    \subseteq K_\preceq(\Lambda_\preceq)$
    the unit ball of this valuation.
\end{defin}
\begin{oss}
    By Lemma \ref{lem:valuation-congruence-is-bezout}
    and Proposition \ref{prop:general-localization}, the ring $A_{\preceq,\textup{in}_\preceq(E)}^\circ$ is a Bézout domain and a localization of
    $A_\preceq^\circ$. Moreover, if $E$ admits a finite tropical basis, this localization is principal.
\end{oss}
\begin{teorema}\label{th:prime-quotient-in-congruence-ring}
    In the setting of Definition \ref{def:residue-unit-ball-congruence} the isomorphism of Proposition \ref{prop:residue-iso} induces an isomorphism
    \[
        A_E^\circ/\mathfrak p_\preceq A_E^\circ
        \simeq A^\circ_{\preceq,\operatorname{in}_\preceq(E)}.
    \]
\end{teorema}
\begin{proof}
    Let $\mathfrak p=\mathfrak p_\preceq \subseteq U_E$ be a prime ideal and set
    $\mathfrak q=\mathfrak p A_E^\circ$.
    By Proposition \ref{prop:general-localization},
    the prime ideals of $A_E^\circ/\mathfrak q$ correspond
    to the prime ideals $\mathfrak p'$ of $A_\Lambda^\circ$
    containing $\mathfrak p$ and belonging to $U_E$.
    Hence
    \begin{align*}
        A_E^\circ/\mathfrak q
        &=\bigcap_{\mathfrak p'\in U_E\cap V(\mathfrak p)}
        (A_E^\circ/\mathfrak q)_{\mathfrak p'A_E^\circ/\mathfrak q}\\
        &=\bigcap_{\mathfrak p'\in U_E\cap V(\mathfrak p)}
        (A_\Lambda^\circ)_{\mathfrak p'}/\mathfrak p (A_\Lambda^\circ)_{\mathfrak p'}.
    \end{align*}
    The intersections above take place in $\textup{Frac}(A_E^\circ/\mathfrak q)$, which
    identifies with
    $\mathcal R_\preceq/\mathfrak m_\preceq$.

    By Theorem \ref{theorem:correspondence-ideals-orders},
    the prime ideals $\mathfrak p'\in U_E\cap V(\mathfrak p)$
    correspond precisely to the refinements
    $\preceq'\subseteq\preceq$ such that
    $E\subseteq\mathcal C_{\preceq'}$.
    Moreover, since $(A_\Lambda^\circ)_{\mathfrak p'}=\mathcal R_{\preceq'}$
    is a valuation ring, we have
    \[
        \mathfrak p (A_\Lambda^\circ)_{\mathfrak p'}
        =\mathfrak p (A_\Lambda^\circ)_{\mathfrak p}
        =\mathfrak m_\preceq.
    \]
    Consequently,
    \[
        A_E^\circ/\mathfrak p_\preceq A_E^\circ
        =
        \bigcap_{\substack{\preceq'\subseteq\preceq\\
                E\subseteq\mathcal C_{\preceq'}}}
        \mathcal R_{\preceq'}/\mathfrak m_\preceq.
    \]

    On the other hand, by Propositions \ref{prop:simultaneous-valuation} and \ref{prop:E-in-C-then-inE-in-resC}, we have
    \[
        A_{\preceq,\textup{in}_\preceq(E)}^\circ
        =
        \bigcap_{\substack{\preceq'\subseteq\preceq\\
                E\subseteq\mathcal C_{\preceq'}}}
        \mathcal R_{\preceq'}^\textup{res}.
    \]
    As shown in the proof of Proposition
    \ref{prop:residue-iso-unit-ball}, the isomorphism $\Phi_\preceq$ maps $\mathcal R_{\preceq'}^\textup{res}$ onto $\mathcal R_{\preceq'}/\mathfrak m_\preceq$ for every refinement $\preceq'$ of $\preceq$. Thus $\Phi_\preceq$ restricts to the desired
    isomorphism.
\end{proof}

Let $E$ be a congruence with a finite tropical basis. We conclude the section with a corollary, geometric counterpart to Theorem \ref{th:prime-quotient-in-congruence-ring}, relating the tropical variety of the initial of $E$ at a point $\omega$ to the star of the tropical variety of $E$ at $\omega$. It is a residual lattice analogue of \cite[Proposition 2.10]{balanced} and the idea underlying its proof is similar to that of \cite[Lemma 5.4]{geometricbend}. While the relationship between initial degenerations and stars is well known (see for example \cite[Lemma 3.3.6]{macsturm}), the residual construction developed above makes our version of this correspondence sensitive to the arithmetic of the weight vector $\omega$, as we will see in a simple example.

Let us recall the definition of tropical variety of a congruence in our notation. 
\begin{defin}\label{def:tropical-variety}
    Let $L$ be a valued field of rank at most one,
    $\Lambda'$ a lattice, and $E$ a congruence on $\widetilde\Gamma_L[\Lambda']$.
    For every $\omega\in\textup{Hom}_\Z(\Lambda',\R)$, denote by
    $\mathcal C_\omega$ the prime congruence induced by the evaluation map
    \[
        \sum_u a_ut^u\longmapsto\min_{u\in\Supp(f)}\{a_u+\omega(u)\},
    \]
    where $f=\sum_u a_ut^u$ and $\infty$ maps to $\infty$.
    We denote its associated preorder by $\preceq_\omega$.

    The tropical variety of $E$ is defined as
    \[
        V(E):=\{\omega\in\textup{Hom}_\Z(\Lambda',\R)\mid E\subseteq\mathcal C_\omega\}.
    \]
    In particular, for $\Lambda'=\Lambda$, the variety $V(E)$ is a subset of $N_\R$.
\end{defin}
\begin{oss}
    When $L=K$ is nontrivially valued and $\Lambda'=\Lambda$,
    every rank one prime congruence $\mathcal C$ on $\widetilde\Gamma_K[\Lambda]$
    with $K_\mathcal C=\kappa$ is represented by a unique normalized
    functional $(1,\omega)\in\{1\}\times N_\R$ (see \cite{JooMincheva}).
    Hence the assignment $\omega\mapsto\mathcal C_\omega$ induces a bijection
    \[
        V(E)\simeq
        \{\mathcal C\in\Spec^1_\mathfrak{c}(\widetilde\Gamma_K[\Lambda])
        \mid E\subseteq\mathcal C,\ K_\mathcal C=\kappa\}.
    \]
    When $L$ is trivially valued instead, positive scalar multiples of
    any $\omega\in\textup{Hom}_\Z(\Lambda',\R)$ induce the same prime congruence.
\end{oss}
\begin{oss}
    If $E$ admits a finite tropical basis, since tropical Laurent polynomials define piecewise affine functions, $V(E)$ is the support of a $\Gamma_L$-admissible finite polyhedral complex. In particular, for every $\omega \in V(E)$, the star $\textup{Star}_\omega(V(E))$ is a well-defined polyhedral set.

    Notice that when $E = \textup{Bend}(\trop(I))$ for an ideal $I \subseteq L[\Lambda']$, the tropical variety $V(E)$ is exactly the tropical variety of $I$. 
\end{oss}
Given $\omega\in N_\R$, set
\[
    L_\omega:=\{\nu\in N_\R\mid\nu|_{\Lambda_{\preceq_\omega}}=0\} = \Lambda_{\preceq_\omega}^\perp.
\]
By the rank formula in the proof of Corollary \ref{cor:dimension-quotient-by-prime}, $\dim(L_\omega)=m-\textup{rk}_\Z(\Lambda_{\preceq_\omega})=d_{\preceq_\omega}$.
\begin{cor}\label{cor:star}
    Let $E$ be a congruence on $\widetilde\Gamma_K[\Lambda]$ with a finite tropical basis and let $\omega\in V(E)$. Then $L_\omega$ is contained in the lineality space of $\textup{Star}_\omega(V(E))$ and there is a canonical identification of polyhedral sets
    \[
        \textup{Star}_\omega(V(E))/L_\omega \simeq V(\textup{in}_{\preceq_\omega}(E)).
    \]
\end{cor}
\begin{proof}
    Let $\rho_\omega\co N_\R\rightarrow\textup{Hom}_\Z(\Lambda_{\preceq_\omega},\R)$ be the linear restriction map $\rho_\omega(\nu)=\nu|_{\Lambda_{\preceq_\omega}}$. It is surjective and its kernel is $L_\omega$. 

    Let $\mathcal B :=\{(f_i,g_i) \in E \mid i\in [r]\}$ be a finite tropical basis for $E$. For each $i \in [r]$, choose a term $\tau_i := c_it^{v_i} \in \mathcal T(\widetilde\Gamma_K[\Lambda])^\times$ such that $\pi_{\preceq_\omega}(f_i) = \pi_{\preceq_\omega}(\tau_i) = \pi_{\preceq_\omega}(g_i)$. Write $f_i=\sum_u a_u t^u$ and fix $\nu \in N_\R$. Since $K_{\preceq_\omega} = \kappa$ is trivially valued, by definition of initial at $\preceq_\omega$ we have
    \begin{equation}\label{eq:nu}
        \textup{in}_{\preceq_\omega,\tau_i}(f_i)(\rho_\omega(\nu)) = \min_{U_{f_i, \preceq_\omega}}\langle \nu, u-v_i \rangle = \min_{U_{f_i, \preceq_\omega}}\langle \nu, u \rangle - \langle \nu,v_i \rangle
    \end{equation}
    
    On the other hand, for sufficiently small $\varepsilon > 0$
    \begin{align}\label{eq:epsilon}
        f_i(\omega + \varepsilon \nu) & = \min_{u}\{a_u + \langle \omega,u\rangle + \varepsilon \langle \nu,u\rangle\}  \nonumber\\
        & = \min_{U_{f_i, \preceq_\omega}}\{a_u + \langle \omega, u \rangle\} + \varepsilon \min_{U_{f_i, \preceq_\omega}}\langle \nu, u \rangle \\
        & = f_i(\omega) + \varepsilon \min_{U_{f_i, \preceq_\omega}}\langle \nu, u \rangle \nonumber .
    \end{align}
    where the second equality is true because if a term is not in $U_{f_i, \preceq_\omega}$, i.e.\ it is not a minimizer for $\omega$, there exists a sufficiently small $\varepsilon >0$ so that it is not in $U_{f_i, \preceq_{\omega+\varepsilon \nu}}$, i.e.\ it is not a minimizer for $\omega+\varepsilon \nu$. So for $\varepsilon$ small enough $U_{f_i, \preceq_{\omega+\varepsilon \nu}} \subseteq U_{f_i, \preceq_\omega}$.

    Combining equations \ref{eq:nu} and \ref{eq:epsilon} we obtain
    \[
        f_i(\omega + \varepsilon \nu) = f_i(\omega) + \varepsilon \left ( \textup{in}_{\preceq_\omega,\tau_i}(f_i)(\rho_\omega(\nu)) + \langle \nu,v_i \rangle \right )
    \]
    and analogously for $g_i$. Since $f_i(\omega)=g_i(\omega)$ for all $i \in [r]$, 
    \[
        f_i(\omega + \varepsilon \nu) = g_i(\omega + \varepsilon \nu) \iff  \textup{in}_{\preceq_\omega,\tau_i}(f_i)(\rho_\omega(\nu)) =  \textup{in}_{\preceq_\omega,\tau_i}(g_i)(\rho_\omega(\nu))
    \]
    As $\mathcal B$ is finite, we can choose $\varepsilon_0 >0$ so that equation \ref{eq:epsilon} holds simultaneously for $f_1, \dots , f_r$ and $g_1, \dots , g_r$ for every $0 < \varepsilon < \varepsilon_0$. 
    
    Since $\textup{in}_{\preceq_\omega}(\mathcal B)$ is a tropical basis for $\textup{in}_{\preceq_\omega}(E)$ by Corollary \ref{cor:finite-basis-implies-initial-finite-basis}, we conclude that 
    \[
        \nu \in \textup{Star}_\omega(V(E)) \iff \rho_\omega(\nu) \in V(\textup{in}_{\preceq_\omega}(E))
    \]
    hence $\textup{Star}_\omega(V(E)) = \rho_\omega^{-1}(V(\textup{in}_{\preceq_\omega}(E)))$. By this equality and by definition of $L_\omega$, it follows that $L_\omega$ is contained in the lineality space of $\textup{Star}_\omega(V(E))$ and the isomorphism $N_\R/L_\omega \simeq \textup{Hom}_{\Z}(\Lambda_{\preceq_\omega},\R)$ induces the isomorphism 
    \[
        \textup{Star}_\omega(V(E)) /L_\omega
        \simeq V(\textup{in}_{\preceq_\omega}(E)).   
    \]
\end{proof}
\begin{ex}
    Set $\Lambda=\Z^2$ with its standard basis, $\Gamma_K=\Z$ and write $x=t^{(1,0)}$ and $y=t^{(0,1)}$. Consider the tropical polynomial $f:=x+y+0 \in \widetilde\Gamma_K[\Z^2]$ and let $E = \textup{Bend}(f)$ i.e.\ the congruence generated by $\mathcal B := \{(f,x+y), (f, x+0), (f,y+0)\}$. The tropical variety $V(E)$ is the standard tropical line in $\R^2$.

    For every point $\omega := (a,0)$ with $a>0$ we have $\textup{Star}_\omega(V(E)) = \R \times \{0\}$, moreover choosing $\tau:=0t^0$ we obtain $\textup{in}_{\preceq_\omega}(\mathcal B)=\{(0+y,y),(0+y,0),(0+y,0+y)\}$. 
    
    However, the lattice $\Lambda_{\preceq_\omega}$ depends on the arithmetic of $\omega$. Indeed 
    \[
        \Lambda_{\preceq_\omega}=\{(p,q) \in \Z^2 \mid ap \in \Z\}.
    \]
    Let for example $\omega=(1/2,0)$, then $\Lambda_{\preceq_\omega} = 2 \Z \times \Z$ and $L_{\omega} = \{0\}$. The residue semiring is $\widetilde\Gamma_{K_{\preceq_\omega}}[\Lambda_{\preceq_\omega}] = \B[x^{\pm 2}, y^{\pm 1}]$ so in the coordinates given by the basis $\{(2,0),(0,1)\}$ we have
    \[  
        V(\textup{in}_{\preceq_\omega}(E)) = \{(\alpha,\beta) \in \R^2 \mid \beta = 0\}.
    \]

    On the other hand, take instead $\omega = (\sqrt 2,0)$. In this case $\Lambda_{\preceq_\omega} = \{0\} \times \Z$ and $L_{\omega} = \R \times \{0\}$, thus $\widetilde\Gamma_{K_{\preceq_\omega}}[\Lambda_{\preceq_\omega}] = \B[y^{\pm 1}]$ and 
    \[
        V(\textup{in}_{\preceq_\omega}(E)) = \{\beta \in \R \mid \beta = 0\} = \{0\}.
    \]

    Thus, although the stars at $(1/2,0)$ and at $(\sqrt 2,0)$ coincide, their residual initial varieties have different dimensions.
\end{ex}
\begin{oss}
    The arithmetic phenomenon illustrated in the previous example has a natural interpretation in Berkovich geometry. Assume $K$ to be complete. Every weight $\omega\in N_\R$ determines an Abhyankar point $x_\omega$ in the analytification of the $m$-dimensional torus $\Spec(K[\Lambda])^{\textup{an}}$ whose associated valuation is $v_{\preceq_\omega}$ (see for example \cite[Section 3.3]{gublertrop}, \cite[Remark 4.7]{gubler}). As completion preserves the residue field and the value group, Proposition \ref{prop:residue-iso} gives
    \[
        \widetilde{\mathscr H(x_\omega)} \simeq \mathcal R_{\preceq_\omega}/\mathfrak m _{\preceq_\omega} \simeq \kappa(\Lambda_{\preceq_\omega})
    \]
    where we denote as $\mathscr H(x_\omega)$ the completion of $K(\Lambda)$ with respect to $v_{\preceq_\omega}$, and as $\widetilde{\mathscr H(x_\omega)}$ its residue field, following the notation of \cite{gubler}. 

    Moreover, for the two Abhyankar invariants of $x_\omega$ the following equalities follow from Corollary \ref{cor:dimension-quotient-by-prime} and Corollary \ref{cor:star}:
    \begin{align*}
        s(x_\omega) & := \textup{trdeg}_\kappa(\widetilde{\mathscr H(x_\omega)}) = \textup{rk}_\Z (\Lambda_{\preceq_\omega}) = m-d_{\preceq_\omega} = \textup{dim}(A_\Lambda^\circ/\mathfrak p_{\preceq_\omega})\\
        t(x_\omega) & := \textup{rk}_\Z(\kappa_{\preceq_\omega}^\times/\lambda_{\preceq_\omega}(\Gamma_K)) =  d_{\preceq_\omega} = \textup{dim}(L_\omega) .
    \end{align*}
    Furthermore, when $E$ admits a finite tropical basis and $\omega\in V(E)$, we also have
    \[
        t(x_\omega)= \textup{dim}\left ( \textup{Star}_\omega(V(E)) \right ) - \textup{dim}\left ( V(\textup{in}_{\preceq_\omega}(E))\right ).
    \]
        The rank identity underlying these equalities also appears in \cite[Lemma 8.10]{FM22}. Moreover, since $\mathcal C_{\preceq_\omega}$ is maximal among continuous prime congruences, \cite[Proposition 8.9]{FM22} yields the further equality
        \[
            s(x_\omega)
        = 
        \dim_{\mathrm{top}}\textup{Cnvg}(\mathcal C_{\preceq_\omega})
        =\dim(A_\Lambda^\circ/\mathfrak p_{\preceq_\omega})
        ,
    \]
    where $\textup{Cnvg}(\mathcal C_{\preceq_\omega})$ denotes the semiring of tropical power series converging at $\mathcal C_{\preceq_\omega}$.
    Hence our construction relates the Abhyankar invariants of $x_\omega$ and the topological dimension of the semiring of convergent tropical power series to the Krull dimension of the associated prime quotient and the geometry of residual initial degenerations.

    From the perspective of the universal tropicalization of \cite{GG22}, the points of the canonical skeleton of the analytic torus identify with the $\widetilde\Gamma_K$-algebra homomorphisms $S_\Lambda\rightarrow\T$. In this sense, the prime spectrum of $A_\Lambda^\circ$ provides a higher-rank spectral enhancement of the canonical skeleton of the torus, although the induced topology on the latter differs in general from the Berkovich topology.
\end{oss}

\section{Dimension and Noetherianity of \texorpdfstring{$A_E^\circ$}{Lg}}\label{sec:7}
In this section we relate algebraic properties and invariants of the ring $A_E^\circ$ to the geometry of the extended tropical variety of $E$.

Fixing a basis for $\Lambda$, every prime congruence $\mathcal C$
on $\widetilde\Gamma_K[\Lambda]$ can be represented by a real matrix with
$m+1$ columns and lexicographically nonnegative first column
(see \cite{JooMincheva}). Intrinsically, the rows are elements
$w=(r,\omega)\in\R\times N_\R$, acting on $\R\times\Lambda_\R$
by the pairing
\[
    \langle w,(a,u)\rangle:=ra+\omega(u).
\]
In particular, each rank one prime congruence is represented by
an element of $\R_{\geq 0}\times N_\R$.
For $(r,\omega)\in\R_{\geq 0}\times N_\R$, denote by
$\mathcal C_{(r,\omega)}$ the prime congruence defined by the evaluation map
\[
    f=\sum_u a_ut^u\longmapsto
    \min_{u\in\Supp(f)}\{ra_u+\omega(u)\},
\]
with $\infty$ mapping to $\infty$. The origin defines the rank zero congruence $\mathcal C_\textup{max}$. 

Notice that $\mathcal C_{(1,\omega)}=\mathcal C_\omega$
in the notation of Definition \ref{def:tropical-variety}.
More generally, for $r>0$ we have
$\mathcal C_{(r,\omega)}=\mathcal C_{\omega/r}$.

\begin{defin}[\cite{geometricbend}]
    Let $E$ be a congruence on $\widetilde\Gamma_K[\Lambda]$.
    The \emph{extended tropical variety} of $E$ is
    \[
        \widetilde V(E):=\{(r,\omega)\in\R_{\geq 0}\times N_\R
        \mid E\subseteq\mathcal C_{(r,\omega)}\}.
    \]
\end{defin}
\begin{oss}
    As observed in \cite{geometricbend}, when $E$ admits a finite tropical
    basis, $\widetilde V(E)$ is a finite union of $\Gamma_K$-admissible
    polyhedral cones, thus it makes sense to talk about its dimension.
\end{oss}
Let us denote by $E_\B$ the congruence on $\B[\Lambda]$ generated by the
image of $E$ under the coefficientwise canonical morphism induced by
$\sigma\co\widetilde\Gamma_K\rightarrow\B$.
\begin{prop}\label{prop:general-dimension}
    Let $E$ be a proper congruence on
    $\widetilde\Gamma_K[\Lambda]$. Then
    \[
        \dim(A_E^\circ)=
        \sup_{E\subseteq\mathcal C}
        k_\mathcal{C}.
    \]
\end{prop}
\begin{proof}
    By Proposition \ref{prop:general-localization}
    and Corollary \ref{prop:homeomorphism-after-congruence},
    every prime ideal of $A_E^\circ$ is of the form
    $\mathfrak q_\mathcal{C}:=\mathfrak p_\mathcal{C} A_E^\circ$
    for some prime congruence
    $E\subseteq\mathcal C$. Moreover,
    \[
        (A_E^\circ)_{\mathfrak q_\mathcal{C}}
        =(A_\Lambda^\circ)_{\mathfrak p_\mathcal{C}}
        =\mathcal R_{\preceq_{\mathcal C}}.
    \]
    As $\dim(\mathcal R_{\preceq_\mathcal{C}})=\mathcal{C}$,
    the statement follows.
\end{proof}
The following theorem provides a ring-theoretic counterpart of the dimension formula established in \cite[Theorem 3.3]{songnaka}. Our proof relies on the geometric classification of prime congruences containing 
a congruence $E$ obtained in \cite[Theorem 3.3]{geometricbend}.
\begin{teorema}\label{th:dimension-of-ball-and-variety}
    Let $E$ be a congruence on $\widetilde\Gamma_K[\Lambda]$ with a finite tropical basis. Then 
    \[
        \textup{dim}(A_E^\circ) = \textup{dim}(\widetilde V(E)).
    \]
    In particular when $V(E) \neq \emptyset$ we have 
    \[
        \textup{dim}(A_E^\circ) = \max\{\textup{dim}(V(E)) +1, \textup{dim}(V(E_\B))\}.
    \]
\end{teorema}
\begin{proof}
    From Proposition \ref{prop:general-dimension} we have 
    \[
        \textup{dim}(A_E^\circ) = \sup_{E \subseteq \mathcal C} k_\mathcal{C}.
    \]

Set $d := \textup{dim}(\widetilde V(E))$. We start by proving that $\textup{dim}(A_E^\circ) \le d$. Let $\preceq$ be a valuated preorder such that $E\subseteq \mathcal C_\preceq$. By \cite[Theorem 3.3]{geometricbend}, for the congruence $\mathcal C_\preceq$ there exists a flag of simplicial cones 
\[
    \{0\} = C_0 \subsetneq C_1 \subsetneq \dots \subsetneq C_\ell \subseteq \widetilde V(E)
\]
with $\textup{dim}(C_i)=i$ such that $\mathcal C_\preceq$ is represented by the matrix $(w_1,\dots,w_\ell)^\intercal$ for vectors $w_i \in C_i \setminus C_{i-1}$. It follows that $\kappa_\preceq^\times$ embeds in $\T^{(\ell)}$, hence $k_\preceq \le \ell = \textup{dim}(C_\ell) \le d$. Taking the supremum yields $\textup{dim}(A_E^\circ) \le d$.

For the opposite inequality, choose a $\Gamma_K$-admissible cone of dimension $d$ contained in $\widetilde V(E)$. Intersecting it with a suitable coordinate orthant, we obtain a strongly convex $\Gamma_K$-admissible cone $C\subseteq\widetilde V(E)$ of dimension $d$. Choose a complete flag of faces for $C$
\[
     \{0\}= F_0 \subsetneq F_1 \subsetneq \dots \subsetneq F_d =C
\]
with $\textup{dim}(F_i)=i$, and choose vectors $w_i\in\textup{relint}(F_i)$ for all $i \in [d]$. As $C$ is $\Gamma_K$-admissible, there exists an element $\nu_i \in \Gamma_K\times \Lambda$ for each $i \in [d]$ such that 
$\langle w_j,\nu_i\rangle = 0 $ for $j < i$ and $\langle w_i,\nu_i\rangle > 0 $. Thus
the vectors $w_i$ are linearly independent and the cones $C_i:= \textup{cone}(w_1,\dots,w_i)$ define a simplicial flag contained in $C$. By \cite[Theorem 3.3]{geometricbend} the prime congruence $\mathcal C$ defined by the matrix $U:=(w_1,\dots,w_d)^\intercal$ contains $E$. We are just left with checking that $k_{\mathcal C} = d$.

The linear map $U\co\R\times\Lambda_\R\to\R^d$ has components $x\mapsto\langle w_i,x\rangle$. Under the resulting ordered group identification, $\kappa_\mathcal C^\times=U(\Gamma_K\times\Lambda)\subseteq\R^d_{\textup{lex}}$. Consider the convex subgroup $G_0 := \kappa_\mathcal{C}^\times$ and $G_i :=\{x \in \kappa_\mathcal{C}^\times \mid x_1=\dots=x_i=0\}$ for $i \in [d]$. By definition of the $\nu_i$'s it is straightforward to check that $U(\nu_i) \in G_{i-1} \setminus G_{i}$. Thus we have a strictly decreasing chain of convex subgroups of length $d$ in $\kappa_\mathcal{C}^\times$, proving that $k_\mathcal C=d$. Thus  $\textup{dim}(A_E^\circ) \ge d$, which concludes this part of the proof.

Lastly, let us prove the second equality in the statement. Notice that the following equalities hold 
\begin{align*}
    \widetilde V(E) \cap (\{1\} \times N_\R)  &  = \{1\} \times V(E) \\
    \widetilde V(E) \cap (\{0\} \times N_\R ) &  = \{0\} \times V(E_\B), 
\end{align*}
and that $\widetilde V(E) \cap (\R_{>0} \times N_\R) = \R_{>0} ( \{1\} \times V(E)) $. Thus the second equality of the statement follows.
\end{proof}

\begin{ex}
    Assume $\Gamma_K=\Z$ and $\Lambda=\Z$. Consider the prime congruence $E=\mathcal C_\preceq$ associated to the monomial valuation
    \[
        v_\preceq(at^u)=(v_K(a),u)
    \]
    with values in $\widetilde{\Z^2} \subseteq \T^{(2)}$. By Proposition \ref{prop:simultaneous-valuation}, we have $A_E^\circ=\mathcal R_\preceq$, hence $\dim(A_E^\circ)=2$.

    On the other hand, the only rank one prime congruence containing $E$ is the one associated to the projection of $v_\preceq$ onto its first coordinate. Consequently,
    \[
        V(E)=\{0\},\qquad
        \widetilde V(E)=\R_{\geq 0}\times\{0\}.
    \]
    In particular,
    \[
        \dim(\widetilde V(E))=1<\dim(A_E^\circ).
    \]
    Thus the finite tropical basis hypothesis in Theorem \ref{th:dimension-of-ball-and-variety} cannot be omitted, even when $\widetilde V(E)$ is polyhedral.
\end{ex}
\begin{ex}
    Assume $\Gamma_K=\Z$ and $\Lambda=\Z^2$. For every nonzero $u\in\Z^2$, set
    $c_u:=\lceil\|u\|\rceil$, where $\|\cdot\|$ denotes the Euclidean norm. Consider the congruence
    \[
        E:=\left\langle
        (0+c_ut^{-u},0)
        \mid u\in\Z^2\setminus\{0\}
        \right\rangle.
    \]
    By construction,
    \[
        V(E)=\{\omega\in\R^2\mid
        \langle\omega,u\rangle\leq c_u
        \text{ for all }u\in\Z^2\setminus\{0\}\}.
    \]
    Applying these inequalities to $nu$ for every $n\geq 1$ and letting $n\to\infty$, we see that they are equivalent to $\langle\omega,u\rangle\leq\|u\|$ for all $u\in\Z^2$. Consequently,
    \[
        V(E)=\{\omega\in\R^2\mid\|\omega\|\leq 1\},
        \qquad
        \widetilde V(E)=
        \{(r,\omega)\mid\|\omega\|\leq r\}.
    \]
    In particular, $E$ does not admit a finite tropical basis and, by Proposition \ref{prop:principal-localization}, $A_E^\circ$ is a localization of $A_\Lambda^\circ$ which is not principal.

    Lastly, the prime congruence associated to the lexicographic order on $\Gamma_K\times\Lambda$ contains $E$, since $c_u>0$ for every nonzero $u$. Thus Proposition \ref{prop:general-dimension}, together with the bound $k_\preceq\leq 3$, yields $\dim(A_E^\circ)=3$. In this case, the dimension formula
\[
    \dim(A_E^\circ)=\dim(\widetilde V(E))
    =\dim(V(E))+1=3
\]
still holds (considering the topological dimension), despite $E$ not admitting a finite tropical basis and $V(E)$ not being polyhedral.
\end{ex}
We record the following lemma that we will be using later. 

\begin{lem}\label{lem:dimension-ball-and-variety-trivial}
    Let $L$ be a trivially valued field, $\Lambda'$ a lattice, and $E$ a congruence on $\B[\Lambda']$ that admits a finite tropical basis. Then 
    \[
        \textup{dim}(A_E^\circ) = \textup{dim}(V(E)).
    \]
\end{lem}
\begin{proof}
    The proof is analogous to that of Theorem \ref{th:dimension-of-ball-and-variety}, working in $\textup{Hom}_\Z(\Lambda',\R)$ with integral normals in $\Lambda'$ instead of $\R_{\geq 0}\times N_\R$.
\end{proof}
\begin{prop}\label{prop:generic-fiber}
    Let $E$ be a proper congruence on $\widetilde\Gamma_K[\Lambda]$. Denote by $A_{E_\B,K_{\textup{triv}}}^\circ$ the unit ball associated to $E_\B$ over the valued field $K_{\textup{triv}}:=(K,v_{\textup{triv}})$. The following equality of subrings of $K(\Lambda)$ holds
    \[
        A_E^\circ\otimes_{\mathcal R_K}K
        =A_{E_\B,K_{\textup{triv}}}^\circ.
    \]
\end{prop}
\begin{proof}

    Set $W:=\mathcal R_K\setminus\{0\}$.
    By Proposition \ref{prop:general-localization},
    the prime ideals of $A_E^\circ$ are of the form
    $\mathfrak q_\preceq:=\mathfrak p_\preceq A_E^\circ$
    for valuated preorders $\preceq$ such that
    $E\subseteq\mathcal C_\preceq$.
    Moreover, $(A_E^\circ)_{\mathfrak q_\preceq}
        =\mathcal R_\preceq$.
    Since $K=\textup{Frac}(\mathcal R_K)$, we have
    $\mathfrak q_\preceq\cap W=\emptyset$ if and only
    if $v_\preceq|_K$ is trivial. Consequently,
    \[
        A_E^\circ\otimes_{\mathcal R_K}K
        =W^{-1}A_E^\circ
        =\bigcap_{\substack{
                E\subseteq\mathcal C_\preceq\\
                v_\preceq|_K\textup{ trivial}}}
        \mathcal R_\preceq.
    \]
    
    The prime congruences on $\widetilde\Gamma_K[\Lambda]$ for which $v_\preceq|_K$ is trivial are precisely those obtained by pulling back prime congruences on $\B[\Lambda]$ along the coefficientwise canonical morphism
    \[
        \sigma\co\widetilde\Gamma_K[\Lambda]
        \longrightarrow\B[\Lambda].
    \]
    Under this correspondence, prime congruences containing $E$ correspond to prime congruences containing $E_\B$, and the associated monomial valuations on $K(\Lambda)$ coincide.

    Hence the statement follows from Proposition \ref{prop:simultaneous-valuation}, applied to $E_\B$ over the trivially valued field $K$.
\end{proof}
For every congruence $E$ on $\widetilde\Gamma_K[\Lambda]$, the ring $A_E^\circ$ is a $\mathcal R_K$-algebra. In the next result we interpret the dimension of $V(E_\B)$ and of $V(E)$ appearing in Theorem \ref{th:dimension-of-ball-and-variety} as the dimensions of the generic and special fiber over $\Spec(\mathcal R_K)$, respectively.

\begin{prop}
     Let $E$ be a congruence on $\widetilde\Gamma_K[\Lambda]$ with a finite tropical basis. Then 
     \[
        \textup{dim}(A_E^\circ \otimes_{\mathcal R_K} K) = \textup{dim}(V(E_\B)).
     \]
     Furthermore $\Spec(A_E^\circ /\mathfrak m _K A_E^\circ)$ is not empty if and only if $V(E)$ is not empty, in which case
     \[
        \textup{dim}(A_E^\circ /\mathfrak m _K A_E^\circ)=
        \textup{dim}(V(E)).
     \]
\end{prop}
\begin{proof}
    As seen in the proof of Proposition \ref{prop:generic-fiber}, the generic fiber corresponds to valuated preorders $\preceq$ such that $E\subseteq\mathcal C_\preceq$ and $K_\preceq=K$. Consequently, the special fiber corresponds to those for which $K_\preceq=\kappa$.

    Let us focus on the first case. Notice that if $\mathcal B$ is a finite tropical basis for $E$, its image under $\sigma$ is a finite tropical basis for $E_\B$. Hence, by Proposition \ref{prop:generic-fiber} and Lemma \ref{lem:dimension-ball-and-variety-trivial},
    we have
    \[
        \dim(A_E^\circ\otimes_{\mathcal R_K}K)
        =\dim(A_{E_\B,K_{\textup{triv}}}^\circ)
        =\dim(V(E_\B)).
    \]
    
    For what concerns the other two statements, let us notice first that if $V(E) \neq \emptyset$, any vector $\omega \in V(E)$ determines a prime ideal $\mathfrak q_{\preceq_\omega}$ that contains $\mathfrak m _K A_E^\circ$, thus $\Spec(A_E^\circ/\mathfrak m _K A_E^\circ)$ is not empty. Conversely, let $\mathfrak q_\preceq$ be a prime ideal containing $\mathfrak m _K A_E^\circ$. Any defining matrix of the associated congruence $\mathcal C_\preceq$ must have nonzero first column. It follows that the associated flag of cones must contain a vector with nonzero first coordinate, which implies that $V(E)$ is nonempty.

    For the last equality, set $d:= \textup{dim}(V(E))$. We proceed with a similar argument as in the proof of Theorem \ref{th:dimension-of-ball-and-variety}. Given a prime ideal $\mathfrak q_\preceq$ of $A_E^\circ$ containing $\mathfrak m_K A_E^\circ$, a simplicial flag 
    \[
        \{0\} = C_0 \subsetneq C_1 \subsetneq \dots \subsetneq C_\ell \subseteq \widetilde V(E)
    \]
    associated to $\mathcal C_\preceq$ satisfies $C_\ell \cap (\R_{>0} \times N_\R) \neq \emptyset$. Thus $k_\preceq \le \textup{dim}(C_\ell) \le d+1$. As the zero prime of $A_E^\circ$ does not contain $\mathfrak m_K A_E^\circ$, every chain of primes in $A_E^\circ/\mathfrak m _K A_E^\circ$ has length at most $d$, thus $\textup{dim}(A_E^\circ/\mathfrak m _K A_E^\circ) \le d$.

    Let us prove the opposite inequality. Since $V(E) \neq \emptyset$, we can choose a strongly convex $\Gamma_K$-admissible cone $C \subseteq \widetilde V(E)$ of dimension $d+1$ such that $C \cap (\R_{>0} \times N_\R) \neq \emptyset$. Hence at least one of its extremal rays contains a vector $w_1$ with a nonzero first coordinate. Choosing a complete flag of faces of $C$ starting with this ray, with an analogous flag of faces construction as in the proof of Theorem \ref{th:dimension-of-ball-and-variety}, we obtain a defining matrix $U=(w_1,\dots,w_{d+1})^\intercal$ whose successive truncations define a descending chain of prime congruences. This corresponds to an ascending chain of prime ideals
    \[
        (0) \subsetneq \mathfrak p_1  \subsetneq \dots \subsetneq \mathfrak p_{d+1}
    \]
    of $A_E^\circ$. Since the first coordinate of $w_1$ is nonzero, $\mathfrak p_i\supseteq\mathfrak m_K A_E^\circ$ for all $i \in [d+1]$. Passing to the quotient $A_E^\circ/ \mathfrak m_K A_E^\circ$ gives a chain of length $d$, thus $\textup{dim}(A_E^\circ/ \mathfrak m_K A_E^\circ) \ge \textup{dim}(V(E))$.
\end{proof}

Combining Theorem \ref{th:prime-quotient-in-congruence-ring} and Lemma \ref{lem:dimension-ball-and-variety-trivial} we obtain the following ring-theoretic counterpart to Corollary \ref{cor:star}.
\begin{prop}\label{prop:krull-dim-star}
    Let $E$ be a congruence on $\widetilde\Gamma_K[\Lambda]$ with a finite tropical basis. For every $\omega \in V(E)$ the following equality holds: 
    \[
        \textup{dim} ( A_E^\circ/ \mathfrak p_{\preceq_\omega} A_E^\circ ) =
        \textup{dim}(\textup{Star}_\omega(V(E))) - d_{\preceq_\omega}.
    \]
\end{prop}
\begin{proof}
    By Theorem \ref{th:prime-quotient-in-congruence-ring} the isomorphism $A_E^\circ/ \mathfrak p_{\preceq_\omega} A_E^\circ  \simeq A^\circ_{\preceq_\omega, \textup{in}_{\preceq_\omega}(E)}$ holds. Since $\omega \in V(E)$, $K_{\preceq_\omega}=\kappa$, which is trivially valued. By Corollary \ref{cor:finite-basis-implies-initial-finite-basis}, $\textup{in}_{\preceq_\omega}(E)$ admits a finite tropical basis, hence Lemma \ref{lem:dimension-ball-and-variety-trivial} and Corollary \ref{cor:star} yield
    \begin{align*}
        \textup{dim}(A_E^\circ/ \mathfrak p_{\preceq_\omega} A_E^\circ) &= \textup{dim}(A^\circ_{\preceq_\omega, \textup{in}_{\preceq_\omega}(E)}) \\
        &= \textup{dim}(V(\textup{in}_{\preceq_\omega}(E))) \\
        & = \textup{dim}(\textup{Star}_\omega(V(E))) - \textup{dim}(L_\omega)\\
        &= \textup{dim}(\textup{Star}_\omega(V(E))) - d_{\preceq_\omega}
    \end{align*}
\end{proof}
\begin{oss}
    Denote by $\Gamma_K^\Q$ the divisible hull of $\Gamma_K$, i.e.\ 
    \[
        \Gamma_K^\Q:=\{\gamma \in \R \mid \exists n \in \Z_{>0} \textup{ such that } n\gamma \in \Gamma_K\}.
    \]
    Given a weight $\omega\in N_\R$, we have $d_{\preceq_\omega} = 0$ if and only if $\omega \in \textup{Hom}_\Z(\Lambda,\Gamma_K^\Q)$.
\end{oss}
From Proposition \ref{prop:krull-dim-star} and since $V(E)\cap\textup{Hom}_\Z(\Lambda,\Gamma_K^\Q)$ meets each cell of $V(E)$ in a dense subset, we obtain the following criterion for pure dimensionality of the tropical variety of a congruence with a finite tropical basis.
\begin{cor}\label{cor:purity}
   Let $E$ be a congruence on $\widetilde\Gamma_K[\Lambda]$ with a finite tropical basis and assume $V(E) \neq \emptyset$. Then $V(E)$ is pure-dimensional if and only if $\textup{dim} ( A_E^\circ/ \mathfrak p_{\preceq_\omega} A_E^\circ)$ is constant over $V(E) \cap \textup{Hom}_\Z(\Lambda,\Gamma_K^\Q)$.
\end{cor}
\begin{proof}
    By Proposition \ref{prop:krull-dim-star} for any $\omega \in V(E) \cap \textup{Hom}_\Z(\Lambda,\Gamma_K^\Q)$ the following equality holds
    \[
        \textup{dim} ( A_E^\circ/ \mathfrak p_{\preceq_\omega} A_E^\circ) = \textup{dim}(\textup{Star}_\omega(V(E))).
    \]
    
    Choose a basis for $\Lambda$ and use the induced identifications $N_\R\simeq\R^m$ and $\textup{Hom}_\Z(\Lambda,\Gamma_K^\Q)\simeq(\Gamma_K^\Q)^m$. As $V(E)$ is the support of a $\Gamma_K$-admissible polyhedral complex, given a cell $P$ we can write its affine hull (i.e.\ the smallest affine space containing $P$) as $\{x\in\R^m\mid Qx=b\}$ for a matrix $Q$ with integer coefficients and $b\in\Gamma_K^s$, where $s$ is the number of rows of $Q$. By Gaussian elimination we can write the affine hull of $P$ as 
    \[
        \left \{x_0 + \sum_{i=1}^k t_i v_i \mid t_i \in \R \right \}
    \]
    for a particular solution $x_0\in(\Gamma_K^\Q)^m$ and a basis $v_1, \dots , v_k \in \Q^m$ of $\ker(Q)$. By choosing all the parameters $t_i$ in $\Gamma_K^\Q$ we obtain points of the affine hull of $P$ in $(\Gamma_K^\Q)^m$.

    For every $\gamma \in \Gamma_K$, $\gamma > 0$, we have $\gamma \Q \subseteq \Gamma_K^\Q$, so $\Gamma_K^\Q$ is dense in $\R$. As a consequence, varying the parameters $t_i$ in $\Gamma_K^\Q$ we obtain a dense subset of the affine hull of $P$. This in particular implies that $\textup{relint}(P) \cap \textup{Hom}_\Z(\Lambda,\Gamma_K^\Q) \neq \emptyset$. When $P$ is a maximal cell and $\omega \in \textup{relint}(P)\cap\textup{Hom}_\Z(\Lambda,\Gamma_K^\Q)$, then $\textup{dim}(\textup{Star}_\omega(V(E)))=\textup{dim}(P)$, thus $\textup{dim}(\textup{Star}_\omega(V(E)))$ being constant on every vector $\omega \in V(E) \cap \textup{Hom}_\Z(\Lambda,\Gamma_K^\Q)$ is equivalent to all maximal cells being of the same dimension.
\end{proof}
In the following example we illustrate a concrete instance of the mechanism behind Corollary \ref{cor:purity}.
\begin{ex}
    Let $\Lambda=\Z^3$ with standard basis $e_1,e_2,e_3$ and write $t_i=t^{e_i}$. Let $f:=(0+t_1)(0+t_3)$ and $g:=(0+t_2)(0+t_3)$ be polynomials in $\widetilde\Gamma_K[\Z^3]$ and $E$ be the congruence generated by their bend relations. Thus $E$ has a finite tropical basis given by its generators. 

    As we have 
    \begin{align*}
        V(f)=\{\omega_1=0\}\cup\{\omega_3=0\} 
        \quad \quad \quad \quad 
        V(g)=\{\omega_2=0\}\cup\{\omega_3=0\},
    \end{align*}
    the tropical variety of $E$ is $V(E)=\{\omega_1=\omega_2=0\}\cup\{\omega_3=0\}$. Choose any strictly positive element $\gamma \in \Gamma_K$ and consider the points $\omega = (\gamma, \gamma, 0)$ and $\nu=(0,0,\gamma)$. Both $\omega$ and  $\nu$ belong to $\Gamma_K^3$, so $d_{\preceq_\omega} = d_{\preceq_\nu}= 0$. Clearly 
    \begin{align*}
        \textup{dim}(\textup{Star}_{\omega}(V(E)))  = 2  \quad \quad \quad \quad 
        \textup{dim}(\textup{Star}_{\nu}(V(E)) ) = 1.
    \end{align*}

    In the following computations we fix the normalizing term to be $\tau:=0t^0$. At $\omega$, one can check that $\Lambda_{\preceq_\omega} = \Z^3$ and $K_{\preceq_\omega} = \kappa$. Furthermore 
    \[
        \textup{in}_{\preceq_\omega,\tau}(f) = 0+t_3 = \textup{in}_{\preceq_\omega,\tau}(g) 
    \]
    thus the prime congruences containing $\textup{in}_{\preceq_\omega}(E)$ are exactly those containing the relation $0\sim t_3$. By Theorem \ref{th:prime-quotient-in-congruence-ring} we know that $A_E^\circ/ \mathfrak p_{\preceq_\omega} A_E^\circ  \simeq A^\circ_{{\preceq_\omega}, \textup{in}_{\preceq_\omega}(E)}$ and every valuation $v$ associated to a prime ideal of $A^\circ_{{\preceq_\omega}, \textup{in}_{\preceq_\omega}(E)}$ has value group generated by $v(t_1)$ and $v(t_2)$, as the valuation on $\kappa$ is trivial and $v(t_3)=0$. It follows that every such valuation has rank at most 2 and, as the valuation $t_1^{u_1}t_2^{u_2}t_3^{u_3} \mapsto (u_1,u_2) \in \T^{(2)}$ has rank 2, we have 
    \[
        \textup{dim}(A_E^\circ/ \mathfrak p_{\preceq_\omega} A_E^\circ ) = 2 = \textup{dim}(\textup{Star}_{\omega}(V(E)))
    \]
    as predicted by Proposition \ref{prop:krull-dim-star}.

    At $\nu$ we have again $\Lambda_{\preceq_\nu} = \Z^3$ and $K_{\preceq_\nu} = \kappa$. This time we have
    \[
        \textup{in}_{\preceq_\nu,\tau}(f) = 0+t_1  \quad\quad\quad\quad  \textup{in}_{\preceq_\nu,\tau}(g) =0+t_2 
    \]
    thus the prime congruences containing $\textup{in}_{\preceq_\nu}(E)$ contain the relations $0\sim t_1$ and $0\sim t_2$. It follows that every valuation associated to a prime ideal of $A^\circ_{{\preceq_\nu}, \textup{in}_{\preceq_\nu}(E)}$ has rank at most 1 and since the valuation $t_1^{u_1}t_2^{u_2}t_3^{u_3} \mapsto u_3\in \Z$ has rank 1, we have 
    \[
        \textup{dim}(A_E^\circ/ \mathfrak p_{\preceq_\nu} A_E^\circ ) = 1 = \textup{dim}(\textup{Star}_{\nu}(V(E))).
    \]
\end{ex}
We move now onto investigating the Noetherianity of $A_E^\circ$. We start with the following lemma.
\begin{lem}\label{lem:discrete-finite-basis}
    Let $\preceq\in\ZR(\widetilde\Gamma_K,\Lambda)$ be a valuated preorder. If $\mathcal R_\preceq$ is a field or a DVR, then
    $\mathcal C_\preceq$ admits a finite tropical basis.
\end{lem}
\begin{proof}
    Let $\preceq$ be a valuated preorder. We observe that, since $\Gamma_K$ is Archimedean, if $\gamma t^0\asymp 0t^0$ for some strictly positive $\gamma\in\Gamma_K$ then $\preceq$ is trivial on $\Gamma_K$. Indeed, for every $a\in\Gamma_K$ there exists $n\in\Z_{>0}$ such that
    \[
        -n\gamma\leq a\leq n\gamma.
    \]
    By compatibility of the preorder with the order on $\Gamma_K$ and its invariance under translation, it follows that
    \[
        0t^0\asymp(-n\gamma)t^0
        \preceq at^0
        \preceq(n\gamma)t^0\asymp 0t^0,
    \]
    hence $at^0\asymp 0t^0$.

    Suppose first that $\mathcal R_\preceq$ is a field, so that $\preceq$ is the trivial preorder. Choose a basis $e_1,\dots,e_m$ of $\Lambda$ and consider the finite set of pairs
    \[
        \mathcal B=\{(t^{e_i},0t^0)\mid i\in[m]\} \cup \{(\gamma t^0,0t^0)\},
    \]
    for some strictly positive $\gamma\in\Gamma_K$. Every valuated preorder whose associated prime congruence contains $\mathcal B$ is trivial on $\Lambda$ and, by the observation above, on $\Gamma_K$. Thus it is trivial on $\Gamma_K\times\Lambda$.
    Consequently, $\mathcal C_\preceq$ is the only prime congruence containing $\mathcal B$, and $\mathcal B$ is a finite tropical basis for $\mathcal C_\preceq$.

    Suppose now that $\mathcal R_\preceq$ is a DVR. Identifying its ordered value group $\kappa_\preceq^\times$ with $\Z$, we have a surjective group homomorphism
    \[
        \lambda_\preceq\co
        \Gamma_K\times\Lambda\longrightarrow\Z.
    \]
    Recall that $H_\preceq=\ker(\lambda_\preceq)$. We first construct a finite set of pairs $\mathcal B_0\subseteq\mathcal C_\preceq$ such that, for every valuated preorder $\preceq'$ satisfying $\mathcal B_0\subseteq\mathcal C_{\preceq'}$, we have $H_\preceq\subseteq H_{\preceq'}$.

    If the restriction of $\lambda_\preceq$ to $\Gamma_K$ is nontrivial, it is injective as  $\Gamma_K$ is Archimedean. Thus $\Gamma_K$ embeds into $\Z$, so it is cyclic. In particular, $\Gamma_K\times\Lambda$ is a finitely generated abelian group, and so is its subgroup $H_\preceq$. Choose generators $h_1,\dots,h_s$ of $H_\preceq$, regarded as invertible terms, and set
    \[
        \mathcal B_0
        :=\{(h_i,0t^0)\mid i\in[s]\}.
    \]
    If $\mathcal B_0\subseteq\mathcal C_{\preceq'}$, then $\lambda_{\preceq'}(h_i)=0$ for every $i\in[s]$, hence $H_\preceq\subseteq H_{\preceq'}$.

    If instead the restriction of $\lambda_\preceq$ to $\Gamma_K$ is trivial, then $H_\preceq =\Gamma_K\times\ker(\lambda_\preceq|_\Lambda)$.
    Since $\ker(\lambda_\preceq|_\Lambda)$ is a subgroup of a lattice, it is finitely generated. Choose generators $u_1,\dots,u_s$ and set
    \[
        \mathcal B_0
        :=\{(t^{u_i},0t^0)\mid i\in[s]\} \cup \{(\gamma t^0,0t^0)\}
    \]
    for some strictly positive $\gamma\in\Gamma_K$. By the observation at the beginning of the proof, every valuated preorder $\preceq'$ such that $\mathcal B_0\subseteq\mathcal C_{\preceq'}$ is trivial on $\Gamma_K$ and on $\ker(\lambda_\preceq|_\Lambda)$. Thus also in this case $H_\preceq\subseteq H_{\preceq'}$.

    In both cases, choose an invertible term $\tau$ such that $\lambda_\preceq(\tau)=1$ and set
    \[
        \mathcal B
        :=\mathcal B_0\cup
        \{(\tau+0t^0,0t^0)\}.
    \]
    By construction, $\mathcal B$ is a finite subset of $\mathcal C_\preceq$.

    Let $\preceq'$ be a valuated preorder such that $\mathcal B\subseteq\mathcal C_{\preceq'}$. Since $H_\preceq\subseteq H_{\preceq'}$, the group homomorphism $\lambda_{\preceq'}$ factors through $\lambda_\preceq$, yielding a surjective group homomorphism
    \[
        \psi\co\Z\longrightarrow\kappa_{\preceq'}^\times
    \]
    such that $\lambda_{\preceq'}=\psi\circ\lambda_\preceq$. Moreover, since $(\tau+0t^0,0t^0)\in\mathcal C_{\preceq'}$, we have
    \[
        \psi(1)
        =\lambda_{\preceq'}(\tau)\geq 0.
    \]
    If $\psi(1)=0$, then $\psi$ is trivial and $\preceq'$ is the trivial preorder. Otherwise $\psi(1)>0$, so $\psi$ is an order-preserving embedding. Consequently, for any two invertible terms $\alpha,\beta$, we have
    \begin{align*}
        \alpha\preceq'\beta
        &\iff
        \lambda_{\preceq'}(\alpha)
        \leq\lambda_{\preceq'}(\beta)\\
        &\iff
        \psi(\lambda_\preceq(\alpha))
        \leq\psi(\lambda_\preceq(\beta))\\
        &\iff
        \lambda_\preceq(\alpha)
        \leq\lambda_\preceq(\beta)\\
        &\iff \alpha\preceq\beta.
    \end{align*}
    Thus $\preceq'=\preceq$.

    In either case, $\mathcal C_\preceq\subseteq\mathcal C_{\preceq'}$. Since $\mathcal B\subseteq\mathcal C_\preceq$, we conclude that the prime congruences containing $\mathcal B$ are precisely those containing $\mathcal C_\preceq$. In particular, $\mathcal B$ is a finite tropical basis for $\mathcal C_\preceq$.
\end{proof}
We can now characterize the Noetherianity of $A_E^\circ$ in terms of the existence of a finite tropical basis, the dimension of $\widetilde V(E)$ and the discreteness of $v_K$.
\begin{teorema}\label{th:noetherianity}
    Let $E$ be a proper congruence on $\widetilde\Gamma_K[\Lambda]$. The following conditions are equivalent:
    \begin{enumerate}
        \item $A_E^\circ$ is Noetherian;
        \item $A_E^\circ$ is a PID with finitely many maximal ideals;
        \item $E$ admits a finite tropical basis, $\textup{dim}(\widetilde V(E))\leq 1$ and either $v_K$ is discrete or $V(E)=\emptyset$.
    \end{enumerate}
    In particular, when $V(E)\neq\emptyset$,
    the ring $A_E^\circ$ is Noetherian if and
    only if $E$ admits a finite tropical basis,
    $v_K$ is discrete,
    $\textup{dim}(V(E))=0$ and
    $\textup{dim}(V(E_\B))\leq 1$.
\end{teorema}
\begin{proof}
    Suppose that (1) holds. Since $A_E^\circ$ is a Noetherian Bézout domain, it is a PID. Hence $\textup{dim}(A_E^\circ)\leq 1$. For every $\mathfrak p\in U_E$, the valuation ring
    \[
        \mathcal R_{\preceq_\mathfrak p}
        =(A_\Lambda^\circ)_\mathfrak p
        =(A_E^\circ)_{\mathfrak p A_E^\circ}
    \]
    is Noetherian, thus either a field or a discrete valuation ring. By Lemma \ref{lem:discrete-finite-basis}, $\mathcal C_\mathfrak p$ admits a finite tropical basis, so by Proposition \ref{prop:principal-localization}, $U_{\mathcal C_\mathfrak p}$ is open in $\Spec(A_\Lambda^\circ)$.

    Since $\mathfrak p\in U_{\mathcal C_\mathfrak p}$ and $E\subseteq\mathcal C_\mathfrak p$, we have
    \[
        U_E=\bigcup_{\mathfrak p\in U_E}
        U_{\mathcal C_\mathfrak p}.
    \]
    Thus $U_E$ is open and, again by Proposition \ref{prop:principal-localization}, $E$ admits a finite tropical basis. By Theorem \ref{th:dimension-of-ball-and-variety} we obtain
    \[
        \textup{dim}(\widetilde V(E))
        =\textup{dim}(A_E^\circ)\leq 1.
    \]

    If $V(E)=\emptyset$ we are done. Otherwise, choose $\omega\in V(E)$. The valuation ring $\mathcal R_{\preceq_\omega}$ is a localization of $A_E^\circ$, hence is Noetherian and therefore a DVR. Since its value group identifies with $\Gamma_K+\omega(\Lambda)\subseteq\R$, the discreteness of this group implies that $\Gamma_K$ is discrete. Thus (3) holds.

    Suppose now that (3) holds. If $\textup{dim}(\widetilde V(E))=0$, then by Theorem \ref{th:dimension-of-ball-and-variety} the ring $A_E^\circ$ is a field, hence (2) holds. Assume therefore that $\textup{dim}(\widetilde V(E))=1$. Since $E$ admits a finite tropical basis, $\widetilde V(E)$ is a union of finitely many rays and the origin. Moreover, by Proposition \ref{prop:general-dimension} and Theorem \ref{th:dimension-of-ball-and-variety}, every nonzero prime ideal of $A_E^\circ$ corresponds to a rank one prime congruence containing $E$, hence to one of these rays. Consequently, $A_E^\circ$ has finitely many maximal ideals.

    We claim that its localization at each maximal ideal is a DVR. Every ray contained in $\{0\}\times N_\R$ admits a generator of the form $(0,\omega)$ with $\omega\in N$, since $V(E_\B)$ is a rational polyhedral fan. Its associated value group is therefore discrete.
    If a ray intersects $\R_{>0}\times N_\R$ instead, then $V(E)\neq\emptyset$ and by assumption $v_K$ is discrete. After rescaling we may assume $\Gamma_K=\Z$. Thus the ray admits a representative $(1,\omega)$ with $\omega\in N_\Q$ and its associated value group $\Gamma_K+\omega(\Lambda)$ is discrete as well.

    It remains to show that a B\'ezout domain with finitely many maximal ideals whose localizations at maximal ideals are DVRs is a PID. Let $I\subseteq A_E^\circ$ be an ideal and denote by $\mathfrak m_1,\dots,\mathfrak m_r$ the maximal ideals of $A_E^\circ$. For each $i\in[r]$, choose $a_i\in I$ such that
    \[
        I(A_E^\circ)_{\mathfrak m_i}
        =a_i(A_E^\circ)_{\mathfrak m_i}.
    \]
    Setting $J=(a_1,\dots,a_r)$, we have
    \[
        I(A_E^\circ)_{\mathfrak m_i}
        =J(A_E^\circ)_{\mathfrak m_i}
    \]
    for every $i\in[r]$. Therefore $I=J$ and, since $A_E^\circ$ is B\'ezout, $I$ is principal. This proves (2).

    Finally, (2) clearly implies (1). The last assertion follows from Theorem \ref{th:dimension-of-ball-and-variety}.
\end{proof}
We close this section with a corollary obtained by applying the results above to the bend congruence of a tropical ideal.
\begin{cor}
    Let $I \subseteq \widetilde\Gamma_K[\Lambda]$ be a proper tropical ideal and let $E := \textup{Bend}(I)$ be its bend congruence. Then 
    \[
        \textup{dim}(A_E^\circ) = \textup{dim}(V(I)) + 1.
    \]
    Furthermore the following conditions are equivalent:
    \begin{enumerate}
        \item $A_E^\circ$ is Noetherian;
        \item $A_E^\circ$ is a PID with finitely many maximal ideals;
        \item $v_K$ is discrete and $\textup{dim}(V(I)) = 0$.
    \end{enumerate}
\end{cor}
\begin{proof}
    Let us denote again by $\sigma$ the morphism $\widetilde\Gamma_K[\Lambda] \rightarrow \B[\Lambda]$ induced by $\sigma \co \widetilde\Gamma_K \rightarrow \B$ and set $I_\B:=\sigma(I)$. By construction $E_\B = \textup{Bend}(I_\B)$, moreover $I_\B$ is itself a tropical ideal (called the trivialization of $I$ in \cite{balanced}). We want to prove that $\textup{dim}(V(I_\B)) = \textup{dim}(V(I))$. Let $J\subseteq \T[\Lambda]$ be the ideal generated by $I$ and $J'\subseteq \T[\Lambda]$ the ideal generated by $I_\B$. On every finite collection of monomials, scalar extension amounts to taking the span over $\T$ of the circuits of the corresponding valuated matroid. Hence both $J$ and $J'$ are tropical ideals. Moreover, scalar extension preserves the variety and the collection of supports, since every element of $J$ is a tropical linear combination of elements of $I$. Choose a basis $e_1,\dots,e_m$ for $\Lambda$ and write $x_j=t^{e_j}$. From \cite[Theorem 4.3, equation (4.1)]{balanced}, for the dimension of the variety of the tropical ideal $J$ the following equality holds 
    \[
        \textup{dim}(V(J)) = \max\{|S| \mid S \subseteq [m], \, J \cap \T[x_j^{\pm 1} \mid j \in S] = \{\infty\}\}.
    \]
    Notice that the right hand side depends only on the support of the polynomials in $J$ and not on their coefficients. Thus, since the collections of supports of elements in $J$ and $J'$ coincide, their respective varieties have the same dimension.  Consequently 
    \[
        \textup{dim}(V(E_\B)) =\textup{dim}(V(I_\B)) = \textup{dim}(V(I)).
    \]

    To conclude, since $I$ is proper, also $J$ is a proper ideal and by \cite[Theorem 5.16]{tropicalideals} the variety $V(J)=V(I)$ is nonempty. From Theorem \ref{th:dimension-of-ball-and-variety} we have
    \begin{align*}
        \textup{dim} A_E^\circ
        &=\max\{\textup{dim} (V(E))+1,\textup{dim} (V(E_\B))\}\\
        &=\max\{\textup{dim} (V(I))+1,\textup{dim} (V(I))\}\\
        &=\textup{dim} (V(I))+1.
    \end{align*}
    The characterization of Noetherianity follows from Theorem \ref{th:noetherianity}.
\end{proof}

\section{The prime congruence spectrum of a toric monoid}\label{sec:8}
In this section we first notice that each stratum of the prime congruence spectrum of a toric semiring can be realized as the spectrum of a Bézout domain. This is a straightforward consequence of our previous results and of work by Friedenberg and Mincheva. We later prove it is not possible to realize the whole congruence spectrum with the techniques developed in Section \ref{sec:4} and we pass onto investigating how the incidence relations between these strata can be described in terms of the associated Bézout domains.

Let $M$ be a toric monoid, i.e.\ a finitely generated, saturated, torsion-free, cancellative commutative monoid, with no non-trivial units. Set $\Lambda:=M^{\textup{gp}}$, a lattice of rank $m$, and regard $M$ as a submonoid of $\Lambda$. Then $M=\sigma\cap\Lambda$ for the unique full-dimensional strongly convex rational polyhedral cone $\sigma\subseteq\Lambda_\R$ generated by $M$. A \emph{face} $F$ of a toric monoid $M$ is a submonoid such that whenever $a+b \in F$ for $a,b \in M$, then $a,b \in F$. Let us denote as $\mathcal F(M)$ the set of faces of $M$. Faces of $M$ correspond to faces of the associated cone $\sigma$: for every face $F$ of $M$ there exists a face $\tau$ of the cone $\sigma$ such that $F=\tau\cap\Lambda$. For every face $F$ of $M$, we set $\Lambda_F:=F^{\textup{gp}}$and denote by $A_F^\circ:=A_{\Lambda_F}^\circ$ the Bézout domain associated to the lattice $\Lambda_F$ by the construction of Section \ref{sec:3}. In particular $A_{\{0\}}^\circ=\mathcal R_K$.

\begin{prop}\label{prop:ZR-stratum-by-stratum}
    Let $M$ be a toric monoid. The following set-theoretic decomposition holds
    \[
        \Spec_\mathfrak{c}(\widetilde\Gamma_K[M]) \simeq \coprod_{F \subseteq M \textup{ face}} \ZR(\widetilde\Gamma_K, \Lambda_F).
    \]
    Moreover for each face $F \subseteq M$, the corresponding stratum endowed with the subspace topology is homeomorphic to $\Spec(A_F^\circ)$.
\end{prop}
\begin{proof}
    Following \cite[Section 2.4]{geometricbend}, the prime congruence spectrum of $\widetilde\Gamma_K[M]$ admits a stratification according to the ideal-kernels of its prime congruences. More precisely, every prime congruence $\mathcal C$ determines a unique face
\[
    F_{\mathcal C}=\{u \in M \mid t^u \not\sim_{\mathcal C}\infty\}.
\]
For a face $F$ of $M$, let $X_F :=\{\mathcal C \in \Spec_\mathfrak{c}(\widetilde\Gamma_K[M]) \mid F_\mathcal{C}=F\}$ be the corresponding stratum. By \cite[Example 2.16 and Proposition 2.17]{FM22}, the morphism
\[
    \rho_F \co \widetilde\Gamma_K[M]
    \longrightarrow \widetilde\Gamma_K[\Lambda_F],
\]
obtained by mapping terms supported outside $F$ to $\infty$ and inverting the terms in $F$, induces a bijection
\[
    \rho_F^*:
    \Spec_\mathfrak{c}
    (\widetilde\Gamma_K[\Lambda_F])
    \longrightarrow X_F.
\]

This bijection is continuous for the inverse topologies, since pullback of congruences pulls each open set $\mathcal U(f,g)$ back to $\mathcal U(\rho_F(f),\rho_F(g))$. Conversely, comparisons between terms in $\widetilde\Gamma_K[\Lambda_F]$ can be reduced, by multiplication by a common term $t^w$ with $w\in F$, to comparisons between terms in $\widetilde\Gamma_K[F]$. Thus the subbasic opens of $\Spec_\mathfrak{c}(\widetilde\Gamma_K[\Lambda_F])$ correspond to subbasic opens in the subspace topology of $X_F$. The last statement follows from Theorem \ref{theorem:homeomorphism-ZR-cong} and Proposition \ref{prop:homeomorphism-spec-ZR}.
\end{proof}
\begin{lem}\label{lem:max-primes-faces}
    Let $M$ be a toric monoid. The set of maximal elements of $\Spec_\mathfrak{c}(\widetilde\Gamma_K[M])$ is in bijection with the set of faces of $M$.
\end{lem}
\begin{proof}
    For each face $F$ of $M$ let $\mathcal C_F$ be the congruence kernel of the semiring homomorphism $\pi_F \co \widetilde\Gamma_K[M] \rightarrow \B$ defined on terms by 
    \[
        \pi_F(a_ut^u) = 
        \begin{cases}
            0 & u \in F,\\
            \infty & u \notin F.
        \end{cases}
    \]
    As the quotient by $\mathcal C_F$ is isomorphic to $\B$, the congruence $\mathcal C_F$ is maximal for each $F \in \mathcal F(M)$. Furthermore the assignment $F \mapsto \mathcal C_F$ is injective as $F=F_{\mathcal C_F}$ holds for each $F \in \mathcal F(M)$.
    
    Since two congruent elements either both belong to the ideal kernel or both lie outside it, every prime congruence $\mathcal C$ satisfies $\mathcal C\subseteq\mathcal C_{F_\mathcal C}$. Hence, it follows that when $\mathcal C$ is maximal equality holds, proving the surjectivity of $F \mapsto \mathcal C_F$.
\end{proof}
\begin{lem}\label{lem:congruence-spec-not-spec-domain}
    Let $M$ be a nonzero toric monoid. Then $\Spec_\mathfrak{c}(\widetilde\Gamma_K[M])$ endowed with the inverse topology is not homeomorphic to $\Spec(A)$ for any integral domain $A$.
\end{lem}
\begin{proof}
    As $M$ is nonzero, the set of maximal elements of $\Spec_\mathfrak{c}(\widetilde\Gamma_K[M])$ consists of at least two maximal prime congruences from Lemma \ref{lem:max-primes-faces}. Since any homeomorphism with the spectrum of a ring $A$ reverses the containment order, these two congruences would correspond to two distinct minimal prime ideals in $\Spec(A)$. This is impossible for an integral domain.
\end{proof}

In the following we focus on proving that, even though Lemma \ref{lem:congruence-spec-not-spec-domain} above rules out a realization of the congruence spectrum of a toric monoid as the spectrum of a domain, we can still reconstruct its topology and the incidence relations between the strata in purely ring-theoretic terms with the tools from Section \ref{sec:4}.
\begin{lem}\label{lem:faces-inclusions-rings}
    Let $G \subseteq F$ be faces of $M$. The inclusion $K(\Lambda_G) \hookrightarrow K(\Lambda_F)$ induces an inclusion $A_G^\circ \hookrightarrow A_F^\circ$. Moreover, the contraction morphism $\Spec(A_F^\circ) \rightarrow \Spec(A_G^\circ)$ corresponds to restriction of valuated preorders from $\Lambda_F$ to $\Lambda_G$.
\end{lem}
\begin{proof}
    For every $\preceq \in \ZR(\widetilde\Gamma_K,\Lambda_F)$ the restriction of the valuation $v_\preceq$ to $K(\Lambda_G)$ is equivalent to the valuation associated to the restriction of $\preceq$ to $\Lambda_G$. The inclusion follows from Corollary \ref{cor:unit-ball-intersection-val-rings}.

    The second statement follows by noticing that for every $\mathfrak q \in \Spec(A_F^\circ)$ associated to a preorder $\preceq$ we have 
    \[
        \mathfrak q \cap A_G^\circ = \{h \in A_G^\circ \mid v_\preceq(h) >0\} = \mathfrak p_{\preceq'}
    \]
    where $\preceq'$ is the restriction of $\preceq$ to $\Lambda_G$.
\end{proof}
\begin{oss}
    Let $\textup{Face}(M)$ be the poset category of faces of $M$. The assignment
    \[
        \mathcal A_M \co \textup{Face}(M) \rightarrow \textup{Alg}_{\mathcal R_K}
    \]
    mapping a face $F$ to $A_F^\circ$ and an inclusion $G \subseteq F$ into the corresponding inclusion $A_G^\circ \hookrightarrow A_F^\circ$ defines a covariant functor. Composing $\mathcal A_M$ with Spec yields a contravariant functor 
    \[
        \textup{Face}(M) \rightarrow \textup{Top}
    \]
    whose morphisms are contraction maps.
\end{oss}
\begin{defin}
    Let $G \subseteq F$ be faces of $M$. Define the incidence ideal $J_{F,G}$ to be the following ideal of $A_F^\circ$
    \[
        J_{F,G}:=\left ( \left \{ \frac{bt^v}{at^u+bt^v} \mid u \in G, \, v \in F \setminus G, \, a,b \in K^\times \right \} \right )
    \]
\end{defin}
\begin{oss}
    For $\preceq \in \ZR(\widetilde\Gamma_K,\Lambda_F)$, let $\mathfrak q_\preceq:=\mathfrak m_\preceq\cap A_F^\circ$. Then
    \[
        \frac{bt^v}{at^u+bt^v} \in \mathfrak q_\preceq \iff v_\preceq(at^u) < v_\preceq(bt^v)
    \]
    thus $J_{F,G} \subseteq \mathfrak q_\preceq$ is equivalent to saying that every term supported on $G$ has strictly smaller valuation, with respect to $\preceq$, than every term supported in $F \setminus G$.
\end{oss}
From now on, we identify each stratum $X_F$ with $\Spec(A_F^\circ)$ via the homeomorphism of Proposition \ref{prop:ZR-stratum-by-stratum}. For $\mathfrak p\in\Spec(A_F^\circ)$, in this section $\mathcal C_\mathfrak p$ denotes the corresponding prime congruence on $\widetilde\Gamma_K[M]$ (the pullback along $\rho_F$ of the prime congruence on $\widetilde\Gamma_K[\Lambda_F]$), and $\pi_\mathfrak p$ its quotient map. All closures are taken in the ambient prime congruence spectrum endowed with the inverse topology, unless specified otherwise.
\begin{prop}\label{prop:incidence-as-quotient}
    Let $F,G  \in \mathcal F(M)$ be faces of $M$ and $\mathfrak p \in \Spec(A_G^\circ)$ a prime ideal. If $G \nsubseteq F$ then $\overline{\{\mathfrak p\}} \cap X_F = \emptyset$. Otherwise there is a canonical homeomorphism
    \[
        \overline{\{\mathfrak p\}} \cap X_F \simeq \Spec \left ( \frac{A_F^\circ}{J_{F,G} + \mathfrak p A_F^\circ} \right ).
    \]
\end{prop}
\begin{proof}
    Let $\mathfrak q \in \Spec(A_F^\circ)$. As the congruence spectrum is endowed with the inverse topology we have 
    \[
        \mathfrak q \in \overline {\{\mathfrak p\}} \iff \mathcal C_{\mathfrak q} \subseteq  \mathcal C_{\mathfrak p}
    \]

    Let us start by assuming $\mathcal C_{\mathfrak q} \subseteq  \mathcal C_{\mathfrak p}$ holds. Then $\ker(\mathcal C_{\mathfrak q}) \subseteq \ker(\mathcal C_{\mathfrak p})$, which implies $G \subseteq F$. Restricting both congruences to $\widetilde\Gamma_K[G]$ and extending them to $\widetilde\Gamma_K[\Lambda_G]$, by Lemma \ref{lem:faces-inclusions-rings} we obtain $\mathfrak p \subseteq \mathfrak q \cap A_G^\circ$. 
    
    Now let $u \in G$, $v \in F \setminus G$ and $a,b \in K^\times$ and set $\alpha:=v_K(a)t^u$ and $\beta:=v_K(b)t^v$. If $v_\mathfrak{q}(at^u) \ge v_\mathfrak{q}(bt^v)$ then $(\alpha + \beta, \beta) \in \mathcal C_{\mathfrak q}$ but $(\alpha + \beta, \beta) \notin \mathcal C_{\mathfrak p}$ because $\beta \in \ker(\mathcal C_{\mathfrak p})$ but $\alpha \notin \ker(\mathcal C_{\mathfrak p})$. This contradicts the inclusion $\mathcal C_{\mathfrak q} \subseteq \mathcal C_{\mathfrak p}$, thus $v_\mathfrak{q}(at^u) < v_\mathfrak{q}(bt^v)$ must hold. Therefore $J_{F,G} \subseteq \mathfrak q$, so $J_{F,G} + \mathfrak p A_F^\circ \subseteq \mathfrak q$ holds.

    Conversely, assume that the inclusion $J_{F,G} + \mathfrak p A_F^\circ \subseteq \mathfrak q$ holds. We want to prove that $\mathcal C_\mathfrak{q} \subseteq \mathcal C_\mathfrak{p}$. As every prime congruence is determined by the weak inequalities it induces on $\mathcal T(\widetilde\Gamma_K[M])$, it is enough to prove that for any two terms $\alpha, \beta \in \mathcal T(\widetilde\Gamma_K[M])$ 
    \[
        (\alpha + \beta, \alpha) \in \mathcal C_\mathfrak{q} \implies (\alpha + \beta, \alpha) \in \mathcal C_\mathfrak{p}.
    \]
    This is equivalent to proving 
    \[
        \pi_\mathfrak{q}(\alpha ) \le \pi_\mathfrak{q}(\beta ) 
        \implies 
        \pi_\mathfrak{p}(\alpha ) \le
        \pi_\mathfrak{p}(\beta ).
    \]
    We distinguish three cases, regarding $\infty$ as a term not supported in any face: 
    \begin{itemize}
    \item Both $\alpha$ and $\beta$ are supported in $G$: since $\mathfrak p \subseteq \mathfrak q \cap A_G^\circ$, by Lemma \ref{lem:faces-inclusions-rings}, the valuated preorder associated to $\mathfrak q$, restricted to $\Lambda_G$, refines the valuated preorder associated to $\mathfrak p$, hence $\pi_\mathfrak{q}(\alpha ) \le \pi_\mathfrak{q}(\beta )$ implies $\pi_\mathfrak{p}(\alpha ) \le \pi_\mathfrak{p}(\beta )$;
    \item Exactly one term is supported in $G$: suppose that $\pi_\mathfrak{q}(\alpha) \le \pi_\mathfrak{q}(\beta)$. Since $J_{F,G}\subseteq\mathfrak q$, every term supported in $G$ has strictly smaller value modulo $\mathcal C_\mathfrak{q}$ than every term supported outside $G$. Therefore, necessarily $\alpha$ is supported in $G$ and $\beta$ is not. It follows that $\pi_\mathfrak{p}(\alpha) \le \pi_\mathfrak{p}(\beta)=\infty$;
    \item Neither term is supported in $G$: in this case $\pi_\mathfrak{p}(\alpha) = \pi_\mathfrak{p}(\beta) = \infty$ thus the implication is trivially true
    \end{itemize}
    This proves $\mathcal C_\mathfrak{q} \subseteq \mathcal C_\mathfrak{p}$. 
    
    The statement follows from the correspondence between closed subsets of the prime spectrum of a ring and prime spectra of its quotients. 
\end{proof}
\begin{cor}
    Let $F,G \in \mathcal F(M)$ be faces of $M$. If $G \subseteq F$ then 
    \[
        \overline{X_G} \cap X_F \simeq \Spec(A_F^\circ/J_{F,G}).
    \]
    Otherwise, the intersection is empty.
\end{cor}
\begin{proof}
    The statement follows from Proposition \ref{prop:incidence-as-quotient} applied to the prime ideal $\mathfrak p = (0) \in \Spec(A_G^\circ)$.
\end{proof}
\begin{teorema}\label{th:global-reconstruction}
    Let $M$ be a toric monoid. There is an inclusion-reversing bijection 
    \[
    \left\{
        (I_F)_{F \in \mathcal F(M)} \;\middle|\;
        \begin{aligned}
        &  I_F \subseteq A_F^\circ \text{ radical ideal}\\
        & I_F\subseteq\sqrt{J_{F,G}+I_GA_F^\circ}\,  \text{ for all }G \in \mathcal F(F)
        \end{aligned}
    \right\}
    \simeq
    \left\{
        Z \subseteq \Spec_\mathfrak{c}(\widetilde\Gamma_K[M])  \;\middle|\;
        \begin{aligned}
        &  Z \text{ is closed in the}\\
        & \text{ inverse topology}
        \end{aligned}
    \right\}
    \]
    which, under the identification of Proposition \ref{prop:ZR-stratum-by-stratum}, is defined by 
    \[
        (I_F)_{F \in \mathcal F(M)} \longmapsto \coprod_{F \in \mathcal F(M)} V_{A_F^\circ}(I_F).
    \]
\end{teorema}
\begin{proof}
    Let us set $X:=\Spec_\mathfrak{c}(\widetilde\Gamma_K[M])$. As recalled in Section \ref{sec:1}, the congruence spectrum $X$ endowed with the inverse topology is a spectral space. Furthermore a subset of $X$ is closed if and only if it is closed in the constructible topology and it contains the closure of each of its points.

    Let $u_1, \dots , u_r \in M$ be generators of $M$ and define
    \[ 
        U_i := \{\mathcal C \in X \mid (t^{u_i},\infty) \in \mathcal C\}.
    \]
    The set $U_i$ is quasi-compact and open for every $i \in [r]$. For each $F \in \mathcal F(M)$ we have 
    \[
        X_F =  \bigcap_{u_i \notin F} U_i  \cap  \bigcap_{u_i \in F} (X \setminus U_i),
    \]
    thus each stratum $X_F$ is constructible.

    Let $Z \subseteq X$ be a closed subset, then $X_F \cap Z$ is closed in each stratum $X_F$. Conversely suppose that $X_F \cap Z$ is closed in each stratum $X_F$. As the constructible topology is finer than the inverse topology, and $X_F$ is constructibly closed for each $F \in\mathcal F(M)$, the set $X_F \cap Z$ is constructibly closed. As $\mathcal F(M)$ is finite, by the equality 
    \[
        Z= \bigcup_{F \in \mathcal F(M)}(X_F \cap Z)
    \]
    we obtain that $Z$ is closed in the constructible topology of $X$. Thus from the criterion for closedness recalled at the beginning of this proof, $Z \subseteq X$ is closed if and only if 
    \begin{itemize}
        \item $Z \cap X_F$ is closed in $X_F$ for all $F \in \mathcal F(M)$;
        \item  $\overline{\{\mathfrak p\}} \subseteq Z$ for all $\mathfrak p \in Z$.
    \end{itemize}

    By the first condition, under the identification of Proposition \ref{prop:ZR-stratum-by-stratum}, for every $F \in \mathcal F(M)$ there exists a unique radical ideal $I_F \subseteq A_F^\circ$ such that $Z \cap X_F = V_{ A_F^\circ}(I_F)$.
    By Proposition \ref{prop:incidence-as-quotient} instead, the second condition is equivalent to 
    \begin{equation}\label{eq:catatroio}
        \bigcup_{\mathfrak p \in V_{ A_G^\circ}(I_G)}
        V_{A_F^\circ}(J_{F,G} + \mathfrak p A_F^\circ) \subseteq 
        V_{ A_F^\circ}(I_F)
    \end{equation}
    for every inclusion of faces $G \subseteq F$. We claim the following equality holds: 
    \[
        \bigcup_{\mathfrak p \in V_{ A_G^\circ}(I_G)}
        V_{ A_F^\circ}(J_{F,G} + \mathfrak p A_F^\circ) = V_{ A_F^\circ}(J_{F,G} + I_G A_F^\circ).
    \]
    Indeed, the $\subseteq $ inclusion holds as $I_G \subseteq \mathfrak p$. For what concerns the converse, let $\mathfrak q \in V_{ A_F^\circ}(J_{F,G} + I_G A_F^\circ)$ be a prime ideal and set $\mathfrak p = \mathfrak q \cap A_G^\circ$. Then $\mathfrak p \in V_{ A_G^\circ}(I_G)$ and $J_{F,G} + \mathfrak p A_F^\circ \subseteq \mathfrak q$.

    Thus equation \ref{eq:catatroio} is equivalent to 
    \[
        V_{ A_F^\circ}(J_{F,G} + I_G A_F^\circ) \subseteq  
        V_{ A_F^\circ}(I_F)
    \]
    i.e., 
    \[
        I_F \subseteq \sqrt{J_{F,G} + I_G A_F^\circ}
    \]
    for every inclusion of faces $G \subseteq F$. 

    The chain of equivalences above induces a bijective correspondence. It is inclusion-reversing by the usual bijection between radical ideals and closed subsets of the ring spectrum.
\end{proof}
\begin{oss}
    Theorem \ref{th:global-reconstruction} above shows that the topological space $\Spec_\mathfrak{c}(\widetilde\Gamma_K[M])$ with the inverse topology is completely determined by the functor $\mathcal A_M$ and the family $\{J_{F,G} \mid G \subseteq F\}$ of incidence ideals.
\end{oss}
\stoptoc
\subsection*{AI disclosure}
Even though this project started before AI reached the capability to contribute to research-level mathematics, in its last stages ChatGPT 6.2 was used for discussing mathematical arguments,
reference search, streamlining of several proofs, and proofreading.
All mathematical statements, proofs, references, and the final form of the manuscript were checked
by the author, who takes full responsibility for their correctness.
\resumetoc

\end{document}